\documentclass[a4paper]{amsart}

\usepackage[english]{babel}
\usepackage[T1]{fontenc}

\usepackage[a4paper,top=3cm,bottom=2cm,left=3cm,right=3cm,marginparwidth=1.75cm]{geometry}

\usepackage{amsmath}
\usepackage{amssymb}
\usepackage{amsthm}
\usepackage{tikz-cd}
\usepackage{graphicx}
\usepackage[colorinlistoftodos]{todonotes}
\usepackage[colorlinks=true, allcolors=blue]{hyperref}
\usepackage{mathrsfs}
\usepackage{stmaryrd} 
\usepackage{pdfpages}

\newcommand{\Z}{\mathbb{Z}}
\newcommand{\Q}{\mathbb{Q}}
\newcommand{\C}{\mathbb{C}}
\renewcommand{\P}{\mathbb{P}}
\newcommand{\R}{\mathbb{R}}

\newcommand{\E}{\mathcal{E}}
\renewcommand{\H}{\mathcal{H}}
\renewcommand{\O}{\mathcal{O}}

\newcommand{\iso}{\cong}

\newcommand{\darg}{\operatorname{darg}}
\newcommand{\dlog}{\operatorname{dlog}}
\newcommand{\ord}{\operatorname{ord}}
\renewcommand{\div}{\operatorname{div}}
\newcommand{\Div}{\operatorname{Div}}
\newcommand{\Nm}{\operatorname{Nm}}

\newcommand{\SL}{\operatorname{SL}}

\renewcommand{\Re}{\operatorname{Re}}
\renewcommand{\Im}{\operatorname{Im}}

\newcommand{\mbf}[1]{\mathbf{#1}}
\newcommand{\mbb}[1]{\mathbb{#1}}
\newcommand{\opn}[1]{\operatorname{#1}}

\usepackage{tikz}
\usepackage{adjustbox,import}
\usetikzlibrary{arrows.meta,decorations.markings,calc}
\definecolor{branchblue}{HTML}{205C9C}
\definecolor{branchorange}{HTML}{BA5A24}
\definecolor{domaingreen}{HTML}{627F70}
\definecolor{pairpurple}{HTML}{8C6196}
\definecolor{ink}{HTML}{26333C}
\newcommand{\hexagonpath}{%
 (0,1.56) -- (0,0)
 arc[start angle=180,end angle=0,radius=1/6]
 arc[start angle=180,end angle=0,radius=1/12]
 arc[start angle=180,end angle=0,radius=1/12]
 arc[start angle=180,end angle=0,radius=1/6]
 -- (1,1.56) -- cycle}
\newcommand{\hexagonboundary}{%
 \draw[domaingreen,line width=.6pt] (0,1.56) -- (0,0)
 arc[start angle=180,end angle=0,radius=1/6]
 arc[start angle=180,end angle=0,radius=1/12]
 arc[start angle=180,end angle=0,radius=1/12]
 arc[start angle=180,end angle=0,radius=1/6] -- (1,1.56);}
\newcommand{\levelFourDomain}[1]{%
 (0,#1) -- (0,0)
 arc[start angle=180,end angle=0,radius=1/4]
 arc[start angle=180,end angle=0,radius=1/4]
 -- (1,#1)}
\theoremstyle{plain}
\newtheorem{theorem}{Theorem}[section]
\newtheorem{lemma}[theorem]{Lemma}
\newtheorem{corollary}[theorem]{Corollary}
\newtheorem{proposition}[theorem]{Proposition}
\newtheorem{conjecture}[theorem]{Conjecture}

\theoremstyle{definition}
\newtheorem{definition}[theorem]{Definition}
\newtheorem{example}[theorem]{Example}

\theoremstyle{remark}
\newtheorem{remark}[theorem]{Remark}

\title{Classes in $K_2$ of universal elliptic curves}
\author{Andrew Graham, Aleksander Horawa, Pedro Lack, Zhiyi Luo}

\begin{document}

\begin{abstract}
    We construct classes in $K_2$ of the universal elliptic curve over $Y(N)$ and express their regulators as Eichler-style integrals of Eisenstein series of weight 3. We show that the constant terms of these Eisenstein series at cusps determine the integrality of the classes in $K_2(E)$ for rational fibers $E$ of the universal elliptic curve. We apply this criterion and the formulae for the regulators to CM points and to the universal families over $Y(3)$ and $Y_1(4)$, obtaining explicit identities (theoretical and numerical) relating the Eisenstein integrals to special values $L(E, 2)$.
\end{abstract}

\maketitle

\setcounter{tocdepth}{1}
\tableofcontents

\section{Introduction}

A celebrated result of Bloch~\cite{bloch_algebraic_cycles} relates the $L$-value at $s = 2$ of an CM elliptic curve to the regulator of a class in its $K_2$-group. Inspired by this result, Beilinson~\cite{Beilinson} proved that $L$-values of weight two modular forms at $s = 2$ are related to regulators of classes in $K_2$ of modular curves constructed from Siegel units (see also~\cite{Brunault-explicit_Beilinson}). Kato~\cite{Kato} reinterpreted Siegel units using the universal elliptic curve $\mathcal E$ over the modular curve $Y(N) = \Gamma(N) \backslash \H$ in order to construct an Euler system and prove cases of the rank 0 Birch--Swinnerton-Dyer conjecture.

In this paper, we study Bloch's original construction applied to $\mathcal E$ over $Y(N)$. We define classes $\alpha \in K_2(\mathcal E)$ and prove that their regulators, as functions of $\tau \in \mathcal H$, are Eichler-type integrals of weight 3 Eisenstein series $\mu$ of level $N$.
 
\begin{theorem}[Theorem~\ref{thm:nemoto_explicit} for $N = 3$;           Theorem~\ref{thm:regulator_with_mu} in general]\label{thm:intro_reg}
    Suppose $N = 3$ for simplicity. There is a class $\alpha \in K_2(\mathcal E)_\Q$ whose regulator evaluated at an appropriate homology class is:
    $$-2\pi\Im\int_{\frac12+\frac{i}{2\sqrt3}}^\tau E_3^{1, \chi_{-3}}(z) \,dz,$$
    where $E_{3}^{1, \chi_{-3}}$ is the Eisenstein series of weight $3$ associated with the primitive quadratic Dirichlet character $\chi_{-3}$ modulo $3$, and the integral is taken in a fundamental domain of $\Gamma(3) \backslash \H$. 
\end{theorem}

The appearance of a weight 3 modular form as an {\em infinitesimal invariant} of a motivic class was already observed by Collino~\cite{Collino} for $N = 4$. We first learned about it in more generality from a paper of Ma~\cite{Ma}.

Applying Bloch's result on CM elliptic curves, we can prove that integrals of such Eisenstein series at CM points are explicitly related to $L$-values.

\begin{theorem}[Theorem~\ref{thm:CM}; rough form]\label{thm:intro_CM}
Let $E/\Q$ be an elliptic curve with complex multiplication by the ring of integers of an imaginary quadratic field. For a suitable uniformization\footnote{Note that Theorem~\ref{thm:CM} is stated with a uniformization where complex conjugation corresponds to $z \mapsto\overline z$; we instead use a uniformization where complex conjugation is $z \mapsto \frac{\overline{\tau}}{\tau} \overline z$ in order to streamline the introduction.} $E(\C) \iso \C/\Z + \Z\tau$, there exists an explicit Eisenstein series $\mu \in M_3(\Gamma(N))_{\mathrm{Eis}}$ and a rational number $q \in \Q$ such that:
$$L(E, 2) = q \cdot \pi \cdot  \Im\left( a_0(\mu) \tau + \int_{\tau}^{i\infty} (\mu(z) - a_0(\mu)) \, dz\right)$$
where $a_0(\mu)$ is the constant term of $\mu$ at infinity.
\end{theorem}

The RHS is a regularized version of the integral in Theorem~\ref{thm:intro_reg}. In the special case $N = 3$ above, we avoided the need for regularization by choosing the point $\frac{1}{2} + \frac{i}{2 \sqrt{3}}$ instead of the cusp~$i\infty$. 

For Beilinson's conjecture, relating $K_2(E)_\Q$ to $L(E, 2)$, it is important to understand when the class in $K_2(E)_\Q$ is {\em integral}, i.e.\ admits an extension to a regular semistable model of $E$. It suffices to check this at primes of split multiplicative reduction, where a criterion was given by Schappacher--Scholl~\cite{schappacher1990boundary}. Using this, we prove that the integrality of $\alpha$ specialized to rational fibers is controlled by the constant terms of the Eisenstein series $\mu$.

\begin{theorem}[Proposition~\ref{prop:integrality_constant_terms}]
Let $E = \mathcal{E}_{\tau}$ be a fiber of $\mathcal{E} \to Y(N)$ defined over $\mathbb{Q}$, and let $p$ be a prime of split multiplicative reduction of $E$. Then there is a cusp such that the class $\alpha_{\tau}$ is integral at $p$ if and only if $\mu$ vanishes at that cusp.
\end{theorem}

With the integrality criterion in hand, we give further results towards the relationship of integrals of Eisenstein series to $L$-values in the special cases $N = 3$ (\S\ref{subsec:Y(3)}) and $N = 4$ (\S\ref{subsec:Y_1(4)}). For example, for $N = 3$, we prove the following result.

\begin{figure}[h]
    \centering
    \begin{tikzpicture}[x=3cm,y=3cm,font=\small,text=ink,
        path arrow/.style={line width=1.05pt,postaction={decorate},
          decoration={markings,mark=at position .65 with
            {\arrow{Stealth[length=3.6pt,width=3.5pt]}}}}]
      \coordinate (O) at (0,0);
      \coordinate (A) at (.136674399714,.236727004399);
      \coordinate (B) at (.548016309805,.218123214069);
      \draw[ink!27,line width=.35pt] (O) circle[radius=1];
      \path[fill=domaingreen!9,draw=domaingreen!90,line width=.55pt]
        (0:1) \foreach \a in {0,60,...,300}{
          arc[start angle=\a-90,delta angle=-120,radius=.57735027]} -- cycle;
      \draw[branchorange,path arrow] (O) -- (B);
      \draw[branchblue,path arrow] (O) -- (A);
      \fill[branchblue] (A) circle[radius=1.55pt] node[above left=0pt,xshift=2.5pt,yshift=1pt] {$\tau(E_{19})$};
      \fill[branchorange] (B) circle[radius=1.55pt] node[below=4.2pt,xshift=-4.8pt] {$\tau(E_{14})$};
      \fill[ink] (O) circle[radius=1.55pt] node[left=1pt,font=\footnotesize] {$\frac12+\frac{i}{2\sqrt3}$};
      \foreach \a/\cusp in {0/\infty,60/0,120/{\frac13},180/{\frac12},240/{\frac23},300/1}
        \node[font=\footnotesize,text=ink!80] at (\a:1.14) {$\cusp$};
    \end{tikzpicture}%
    
    \caption{A fundamental domain for $\Gamma(3)\backslash \H^\ast$, within the unit circle centered at $\frac{1}{2} + \frac{i}{2\sqrt{3}}$. The six vertices on the boundary represent the cusps, with $\infty$, $\frac{1}{3}$, and $\frac{2}{3}$ identified in the quotient. The two integration paths in Theorem~\ref{thm:intro_Y(3)} are indicated in red and blue. See also Figure~\ref{fig:hesse-tau-portrait} to see the paths on the usual picture of the fundamental domain.}
    \label{fig:intro_Y(3)}
\end{figure}
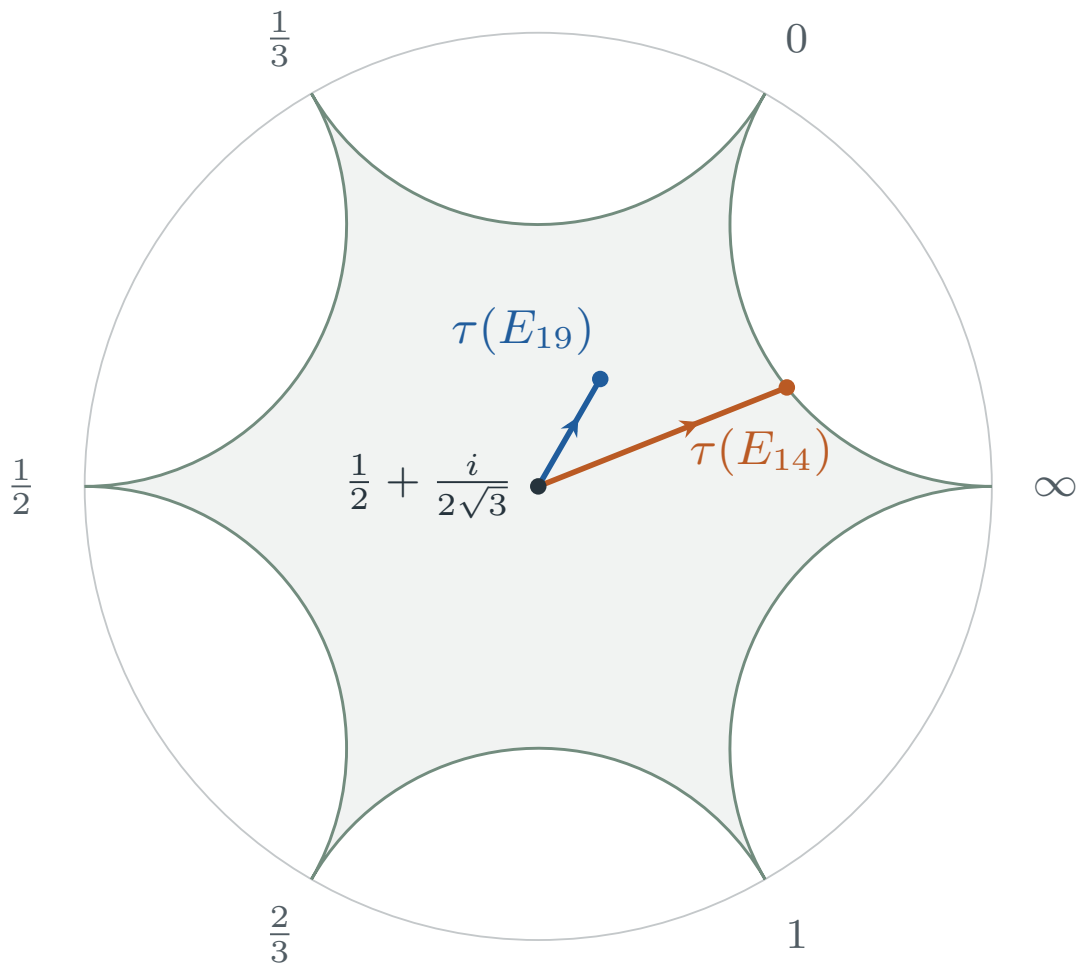

\begin{theorem}[Theorem~\ref{thm:nemoto_explicit}]\label{thm:intro_Y(3)}
We have that:
\begin{align*}
    \Im\int_{\frac12+\frac{i}{2\sqrt3}}^{\tau(E_{14})} E_3^{1,\chi_{-3}}(z)\,dz & = \frac{147}{4\pi^3}\,L(E_{14},2), & E_{14}: y^2+xy+y = x^3-36x-70 \quad \textnormal{(\href{https://www.lmfdb.org/EllipticCurve/Q/14a2/}{14.a3})},   \\
    \Im\int_{\frac12+\frac{i}{2\sqrt3}}^{\tau(E_{19})} E_3^{1,\chi_{-3}}(z)\,dz & =\frac{171}{16\pi^3}\,L(E_{19},2), & E_{19} : y^2+y=x^3+x^2-9x-15 \quad \textnormal{(\href{https://www.lmfdb.org/EllipticCurve/Q/19/a/2}{19.a2})},
\end{align*}
where the limits of integration are appropriately chosen periods of the elliptic curves; numerically:
\[
\tau(E_{19}) \approx 0.329449232003+0.333310703200i,
\qquad
\tau(E_{14}) \approx 0.747399113909i.
\] 
See Figure~\ref{fig:intro_Y(3)} for an illustration of the integration paths in a fundamental domain. Moreover, similar results hold theoretically for four other values of $\tau$, and numerically for a selection of a further 33 values: see Table~\ref{tab:nemoto_explicit} and Figure~\ref{fig:hesse-tau-portrait}.
\end{theorem}

We found this result quite surprising. The usual way to obtain the $L$-values at $s = 2$ for $E_{14}$ and $E_{19}$ is to find the appropriate modular forms $f_{14}$ and $f_{19}$ and integrate them on their respective modular curves $Y_0(14)$ and $Y_0(19)$. Instead, we have a single Eisenstein series for $\Gamma(3)$ whose integrals until the {\em moduli} of $E_{14}$ and $E_{19}$ give the $L$-values. 

These results are explicitly related to work of Nemoto~\cite{Nemoto} who studied the family $\mathcal E \to Y(3)$ in an explicit model given by the Hesse pencil of cubics. Both the theoretical and numerical evidence presented here agrees with his.

We end the paper by studying another example in detail for $N = 4$. In this case, the motivic cohomology classes and weight 3 modular forms have been studied in the above-mentioned paper of Collino~\cite{Collino}, but the evidence for the relationship to $L$-values is new.

\subsection*{AI Methodology}

While the results, proofs, and exposition in the paper are our own, we used AI tools to check correctness, generalize some theorems which were originally proven in special cases, and specialize some theorems in the explicit examples. For example, we originally proved Theorem~\ref{thm:mu_N_explicit} for $a = (1,0)$ and $b = (0,1)$, but we later realized it would be useful to have the statement for general $a$, $b$, so we asked Claude to make this change (which we then checked by hand). We also interacted with ChatGPT when specializing our results to CM points and to the cases $N = 3, 4$. The figures and tables were also created with the help of ChatGPT.

This work was supported in part by a grant of access to OpenAI models to AH through the ChatGPT for Academic Researchers program.

\subsection*{Acknowledgements}

This project started as a summer research project at the University of Oxford about $K_2$ of the universal elliptic curve over $Y(4)$. We would like to express our deepest gratitude to Lambert A'Campo, whose collaboration with AH led to this idea. The expansion of the project to any $Y(N)$ was inspired by a talk by Shouhei Ma on the paper~\cite{Ma}. AH would also like to thank Sarah Zerbes and Samuel Huber for interesting discussions related to generalizations of Siegel units. AG and AH were partially supported by UK Research and Innovation grant MR/V021931/1. 

For the purpose of Open Access, the authors have applied a CC BY public copyright licence to any Author Accepted Manuscript (AAM) version arising from this submission.

\section{Preliminaries: Motivic cohomology and Beilinson's  conjecture}

We begin with a brief recap of motivic cohomology, regulators, and Beilinson's conjecture. Instead of explaining everything in the most general terms, we move quickly to the cases most relevant to the present paper. For a more general introduction, we recommend the excellent surveys~\cite{nekovar_survey, Deninger-Scholl}.
 
\subsection{Motivic cohomology and $K$-theory}

For a Noetherian scheme $X$, let $K_i(X)$ be the algebraic $K$-group of $X$ and $K_i(X)^{(r)}$ be the Adams eigenspace of weight~$r$. We then define the {\em motivic cohomology group} as
$$H^n_{\mathcal M}(X, \Q(r)) := K_{2r - n}(X)_\Q^{(r)}.$$
For a quasi-projective variety over a number field $k$, Scholl~\cite{Scholl} found a functorial way to associate a subspace of integral elements 
$$H^n_{\mathcal M}(X, \Q(r))_\Z \subseteq H^n_{\mathcal M}(X, \Q(r)).$$
While the whole motivic cohomology group is usually infinite-dimensional, the subspace of integral classes is conjecturally finite-dimensional (although we have no effective ways to bound it). When $X$ has a proper flat regular model $\mathcal X$ over $\O_k$, Scholl's definition recovers the na\"ive definition of Beilinson:
$$H^n_{\mathcal M}(X, \Q(r))_\Z = \Im(K_{2r - n}(\mathcal X)_\Q^{(r)} \to K_{2r - n}(X)_\Q^{(r)}),$$
and Scholl also proved that this definition is independent of the choice of $\mathcal X$. 

\subsection{The case of $H^2_{\mathcal M}(X, \Q(2))$}

We will be particularly interested in the case $n = 2$ and $r = 2$, where the motivic cohomology group has a particularly simple description. Let $X$ be a regular integral variety over $\Q$. The weight-two part of the Gersten sequence gives an exact sequence~\cite[Prop 5.6]{quillen73}
\begin{equation}\label{eqn:K2_sequence_para}
    0
    \to H^2_{\mathcal M}(X,\Q(2))
    \to K_2(\Q(X))\otimes\Q
    \to
    \bigoplus_{\substack{p\in X\\\operatorname{codim}(p)=1}}
    k(p)^\times\otimes\Q.
\end{equation}
Thus $H^2_{\mathcal M}(X,\Q(2))$ is identified with the subspace
of $K_2^M(\Q(X))\otimes\Q$ whose tame symbols vanish in
$k(p)^\times\otimes\Q$ at every codimension-one point $p$.

Matsumoto~\cite{Matsumoto1969} proved that for a field $F$, $K_2(F)$ is isomorphic to the Milnor $K$-group:
$$K_2^M(F) := \frac{F^\ast \otimes F^\ast}{\{ a \otimes (1-a) : a, 1-a \in F^\ast\}}.$$
For $a, b \in F$, we denote by $\{a, b\}$ the associated element of $K_2^M(F) \iso K_2(F)$. The last map in~\eqref{eqn:K2_sequence_para} is induced by
the tame symbols:
\begin{align*}
    T_p:K_2(\Q(X))&\to k(p)^\times,\\
    \{f,g\}&\mapsto
    (-1)^{\ord_p(f)\ord_p(g)}
    \left(\frac{f^{\ord_p(g)}}{g^{\ord_p(f)}}\right)(p).
\end{align*}

When $X$ has a proper regular model over $\Z$, integrality may also be understood in terms of the localization sequence~\eqref{eqn:K2_sequence_para}. An explicit formula for the boundary at the special fibers was given by Schappacher--Scholl~\cite{schappacher1990boundary}, which we will recall and use later on.

\subsection{Regulators}

In this section, assume moreover that $X$ is smooth and proper. Beilinson~\cite{Beilinson} defined a regulator map valued in Deligne cohomology
$$H^n_{\mathcal M}(X, \Q(r)) \to H^n_{\mathcal D}(X, \Q(r));$$
see~\cite{nekovar_survey} for details. In the case $n = r$, the Deligne cohomology group has the simple description~\cite[7.3.1]{nekovar_survey}
\[
\frac{\{ \varphi \in H^0(X(\C), \mathcal{A}^{n-1} \otimes \R(n-1)) \mid d \varphi = \pi_{n-1}(\delta), \delta \in H^0(X(\C), \Omega^n_{X}) \}}{d H^0(X(\C), \mathcal{A}^{n-2} \otimes \R(n-1))} \cong H^n_{\mathcal{D}}(X, \R(n)).
\]
For any $f, g \in \Q(X)^\times$, write
$$\eta(f, g) := \log|f| \darg(g) - \log|g| \darg(f).$$
Then the regulator map in the above identification becomes
\begin{align*}
    r_{\mathcal D} \colon H^2_{\mathcal M}(X, \Q(2)) & \to H^2_{\mathcal D}(X_\R, \R(2)) \\
    \{f, g\} & \mapsto i \eta(f,g),
\end{align*}
(see \cite[\S7.5]{nekovar_survey}), with corresponding $\delta$ equal to $\dlog f \wedge \dlog g$. The image of this class under the isomorphism
\begin{align*}
    H^2_{\mathcal{D}}(X_\R, \R(2)) & \iso H^1(X(\C), \R(1))^{F_\infty \otimes c_B = +1}
\end{align*}
is represented by the same differential form $i\eta(f,g)$, and multiplication by $(2 \pi i)^{-1}$ identifies the final space with $H^1(X(\C), \R)^-$, where the representative is $\frac{1}{2\pi} \eta(f,g)$.

For Beilinson's conjecture about special values of $L$-functions, we will need to produce a number out of the regulator. In order to do this, we identify Deligne cohomology with Betti cohomology as above and consider the natural integration pairing
$$\langle -, - \rangle \colon H^1(X(\C), \R(1)) \times H_1(X(\C), \R) \to \R,$$
given explicitly by the formula
$$\langle \omega,\gamma\rangle := \frac{1}{2\pi i}\int_\gamma\omega.$$

\subsection{Families and Griffiths' infinitesimal invariant}

Suppose now that $\mathcal E$ above is the total space of a smooth proper family of varieties $\mathcal E \to T$ over a smooth curve $T$. The construction explained in \cite[\S 1.11]{esnault_viehweg} yields for every $t \in T(\C)$, a commutative diagram 
\[
    \begin{tikzcd}
        K_2(\mathcal{E}) \otimes \Q \arrow{d} \arrow["r_{\mathcal D, \Q}"]{r} & H^2_{\mathcal{D}}(\mathcal{E}_{\C}, \Q(2)) \arrow{d} \arrow{r} & H^2_{\mathcal{D}}(\mathcal{E}_{\C}, \R(2)) \arrow{d} \\
        K_2(\mathcal{E}_{t}) \otimes \Q \arrow["r_{\mathcal D, \Q}"]{r} & H^2_{\mathcal{D}}(\mathcal{E}_{t,\C}, \Q(2)) \arrow{r} &H^2_{\mathcal{D}}(\mathcal{E}_{t,\C}, \R(2))
    \end{tikzcd}
\]
where the first horizontal arrows are regulators $r_{\mathcal D, \Q}$, valued in rational Deligne cohomology, and the vertical maps are given by specialization (or, in other words, restriction to the fiber).

Composing the regulator map with the map $H^2_{\mathcal D}(\mathcal E, \Q(2)) \to H^0(\mathcal E, \Omega_{\mathcal E}^2)$ which sends $\varphi$ to $\delta$ such that $d\varphi = \pi_{n-1}(\delta)$, we obtain a map
\begin{align*}
    \delta \colon H^2_{\mathcal M}(\mathcal E, \Q(2)) & \to H^0(\mathcal{E}, \Omega_{\mathcal E}^2) \\
    \{f, g\} & \mapsto \frac{df}{f} \wedge \frac{dg}{g}.
\end{align*} 
Collino~\cite[Prop.\ 7.5]{Collino} proves that this is \textit{Griffiths' infinitesimal invariant} of the regulator map $H^2_{\mathcal M}(\mathcal E, \Q(2)) \to H^1(\mathcal E, \C^\ast)$.

The following lemma shows how to recover the whole regulator of a motivic cohomology class from $\delta$ for a family of curves $\mathcal E \to T$. 

\begin{lemma}[{\cite[Proposition 3.1]{Asakura}}]\label{lem:asakura}
    Suppose that $\alpha \in H^2_\mathcal{M}(\mathcal E, \Q(2))$ and let $\gamma_t \in H_1(\mathcal E_t(\C), \Q)$ be a family of homology classes which vary locally constantly in $t$. Then the regulator evaluated at $\gamma_t$ is given by a multivalued, holomorphic function in $t \in T$:
    $$F(t) = \langle \gamma_t, r_{\mathcal D, \Q}(\alpha)|_{\mathcal E_t} \rangle \in \C/\Q(2).$$
    (Here the brackets denote the unnormalized integration pairing in rational Deligne cohomology.) If $\delta \alpha = dt \wedge \omega$ for $\omega \in \Omega^1_{\mathcal E/T}$, then a local holomorphic lift of $F$ satisfies 
    \[ \frac{dF}{dt} = \int_{\gamma_t} \omega. \]
\end{lemma}

Therefore, we may recover the regulator $F$ as an integral of the infinitesimal invariant. 

\subsection{Beilinson's conjecture}

Finally, we explain the statement of Beilinson's conjecture, restricting to the case $n = r = 2$.

There is an action of complex conjugation on Deligne cohomology: under the isomorphism $H^2_{\mathcal{D}}(X, \R(2)) \iso H^1(X(\C), \R(1))$, we denote by $F_\infty$ the action given by complex conjugation of the points $X(\C)$ and by $c_B$ the action given by conjugating the coefficients. The composition of these two actions is denoted $F_\infty \otimes c_B$ and we denote by $H^2_{\mathcal{D}}(X_\R, \R(2))$ the $+$-eigenspace of this composition. Under the above isomorphism, this is identified with $H^1(X(\C), \R(1))^{+}$, the $+$-eigenspace of $F_\infty \otimes c_B$. Multiplying by $(2\pi i)^{-1}$ identifies this space simply with $H^1(X(\C), \R)^{-}$; on this space, $c_B$ clearly acts trivially, so this is really the $-$-eigenspace of $F_\infty$.

Given a smooth proper variety $X$ over $\Q$, we consider the $L$-function $L(X, s)$ associated with the Galois representation given by the \'etale cohomology group $H^1_{\mathrm{\acute{e}t}}(X_{\overline \Q}, \Q_\ell)$. For example, when $X$ is an elliptic curve, this agrees with the usual $L$-function.

\begin{conjecture}[{Beilinson~\cite{Beilinson}}]\label{conj:Beilinson}
    \leavevmode
    \begin{enumerate}
        \item The regulator map tensored with $\R$ gives an isomorphism
        $$r_{\mathcal D} \otimes_\Q \R \colon H^2_{\mathcal M}(X, \Q(2))_\Z \otimes_\Q \R \xrightarrow{\sim} H^{2}_{\mathcal D}(X_\R, \R(2)).$$
        \item Consider a basis $\alpha_i$ of $H^2_{\mathcal M}(X, \Q(2))_\Z$ and $\gamma_i$ of $H_1(X(\C), \Q)^-$. Then
        $$L^\ast(X, 0) = q \cdot \det(\langle r_{\mathcal D}(\alpha_i), \gamma_j \rangle)$$
        for some $q \in \Q^\times$, where $L^\ast(X, 0)$ denotes the leading term of the Taylor expansion of $L(X, s)$ at $s=0$.
    \end{enumerate}
\end{conjecture}

The upper bound for the motivic cohomology group in part (1) of this conjecture (i.e., proving $r_{\mathcal{D}} \otimes_{\mbb{Q}} \mbb{R}$ is injective) is currently completely intractable: we do not even know that the motivic cohomology groups are finite-dimensional! Therefore, we usually study {\em weak Beilinson's conjecture}, i.e., the lower bound in (1) (the surjectivity of $r_{\mathcal D} \otimes_\Q \R$), together with part (2), for the subspace which conjecturally should be the whole motivic cohomology group.

This (weak) conjecture for elliptic curves goes back to Bloch~\cite{bloch_algebraic_cycles}, who proved it for CM elliptic curves using classes constructed from Siegel units. Beilinson~\cite{Beilinson} stated a vast generalization, to all smooth proper varieties, and proved it for modular forms of weight two also using Siegel units. Extensive evidence for this case of the conjecture was given in~\cite{DokchitserDeJeuZagier2006}. More recently, this conjecture was studied for Fermat curves in~\cite{otsubo2011regulator} and for the Hesse pencil of cubics in~\cite{Nemoto}.

Since the upper bound in (1) is not known, it is hard to compare different constructions of motivic cohomology classes. For example, we explain in~\ref{subsec:Blochs_trick} below a construction of a class $\alpha_E$ in $K_2(E)$ for an elliptic curve $E$ over $\Q$. Since we know $E$ has an associated weight two modular form $f$, one would think that weak Beilinson's conjecture for $\alpha_E$ follows from Beilinson's result about the class $\alpha_f$ for $f$. However, in practice, it seems difficult to compare the classes in the potentially infinite-dimensional motivic cohomology group.

\section{The classes: universal Bloch's trick}

In this section, we explain the construction of classes in the universal families of elliptic curves. For completeness, we also offer a brief comparison with Siegel units and Kato's construction.

\subsection{Bloch's trick in families}\label{subsec:Blochs_trick}

Bloch gave the following construction of classes in $K_2(E)$ for an elliptic curve $E$ over $\Q$. Let $P, Q$ be non-trivial, distinct $N$-torsion points and suppose that $f$ and $g$ are functions that exhibit this, i.e.\ 
\begin{align*}
    \div(f) & = N[P] - N[O], \\
    \div(g) & = N[Q] - N[O].
\end{align*}
Normalize $f$ and $g$ so that $f(Q) = 1$ and $g(P) = 1$. We then have a class 
$$\alpha_{P,Q} := \{f, g\} \in H^2_{\mathcal M}(E, \Q(2)).$$ 
Indeed, one only has to check that the tame symbol vanishes at $P, Q$, and $O$. The vanishing of the tame symbol at $P$ and $Q$ is guaranteed by the normalization of $f$ and $g$. The vanishing at $O$ is then automatic by the product formula for the tame symbol: for any $\alpha \in K_2(\Q(E))$,
$$\prod_{x \in E(\overline \Q)} T_x(\alpha) = 1.$$

This construction generalizes to families of elliptic curves.

\begin{proposition}\label{prop:univ_Bloch}
    Suppose that $\pi \colon \mathcal E\to S$ is an elliptic curve over a smooth integral $\Q$-scheme $S$, and that $P,Q$ are $N$-torsion sections such that $P,Q,O$ are pairwise distinct. Then there is a class $\alpha_{P,Q} \in H^2_{\mathcal M}(\mathcal E, \Q(2))$ such that for any $t \in S$, 
    $$\alpha_{P,Q}|_{\mathcal E_t} = \alpha_{P(t), Q(t)}.$$
\end{proposition}
\begin{proof}
    Let $\eta$ be the generic point of $S$. The map $\mathcal{E}_\eta(\eta) \to \operatorname{Pic}^0(\mathcal{E}_\eta) \colon R \mapsto [R] - [O]$ is an isomorphism of groups. Hence, there are meromorphic functions $\tilde{f}$ and $\tilde{g}$ on $\mathcal{E}_\eta$ with divisors $N[P(\eta)] - N[O(\eta)]$ and $N[Q(\eta)] - N[O(\eta)]$, respectively. 
    The fibers of $\pi$ are one-dimensional, hence any divisor on $\mathcal{E}$ is a sum of horizontal and vertical divisors and the horizontal divisors are in bijection with closed points of $\mathcal{E}_\eta$.
    Thus, if we view $\tilde{f}, \tilde{g}$ as meromorphic functions on $\mathcal{E}$, then the divisors are of the form 
    \[
        \div(\tilde{f}) = N[P(S)] - N[O(S)] + \pi^* D_1, \qquad \div(\tilde{g}) = N[Q(S)] - N[O(S)] + \pi^* D_2,
    \]
    for some divisors $D_1,D_2$ on $S$. 
    
    Since $P,Q,O$ are pairwise distinct, they define pairwise distinct prime divisors on $\mathcal{E}$ and we find that
    \[
    Q^* \div(\tilde{f}) = D_1, \qquad P^* \div(\tilde{g}) = D_2.
    \]
    Let $f = \tilde{f} / \tilde{f} \circ Q \circ \pi$ and $g = \tilde{g} / \tilde{g} \circ P \circ \pi$. Then we have
    \[
        \div(f) = N[P(S)] - N[O(S)], \qquad \div(g) = N[Q(S)] - N[O(S)]
    \]
    and the tame symbols of $\{f,g\}$ vanish at every codimension one point of $\mathcal{E}$. Therefore, $\alpha_{P,Q} := \{f, g\}$ defines a class in $H^2_{\mathcal M}(\mathcal E, \Q(2))$. It follows from the construction that the restrictions of $f$ and $g$ to each fiber $\mathcal{E}_t$ are precisely the functions used in the definition of $\alpha_{P(t),Q(t)}$.
\end{proof}

Let $\pi \colon \mathcal E \to Y(N)$ be the universal family of elliptic curves over $Y(N)$. Fix once and for all a primitive $N$th root of unity $\zeta_N$. Recall that $Y(N)$ for $N \geq 4$, is a curve over $\Q(\mu_N)$ which represents the functor:
$$S \mapsto \left\{ (E, e_1, e_2) \middle| \substack{\text{$E$ is an elliptic curve over $S$} \\
\text{$e_1, e_2$ is a basis for $E[N]$ over $S$} \\ 
\text{such that $e_N(e_1, e_2) = \zeta_N$}} \right\}/\iso,$$
where $e_N$ denotes the Weil pairing. Without the final condition $e_N(e_1, e_2) = \zeta_N$, this defines a curve over $\Q$ which is geometrically disconnected (c.f.~\cite[1.1]{Kato}); this is one of its connected components over $\Q(\mu_N)$.

Therefore, the universal family $\mathcal E \to Y(N)$ is equipped with two $N$-torsion sections $e_1, e_2 \colon Y(N) \to E$. For any $a \in (\Z/N\Z)^2$, write $P_a := a_1 e_1 + a_2 e_2$ which is again an $N$-torsion section.

\begin{definition}\label{def:class}
    Given distinct, non-zero $a, b \in (\Z/N\Z)^2$, let 
    $$\alpha_{a, b} := \alpha_{P_a, P_b} \in H^2_{\mathcal M}(\mathcal E,\Q(2))$$
    be the class obtained by applying Proposition~\ref{prop:univ_Bloch} to $\pi \colon \mathcal E \to Y(N)$, $P = P_a$, and $Q = P_b$.
\end{definition}

Since $\mathcal E \to Y(N)$ is only defined over $\Q(\mu_N)$, the class is also defined over $\Q(\mu_N)$. However, there is a further quotient
$$Y(N) \twoheadrightarrow Y_1(N)_{\Q(\mu_N)},$$
where $Y_1(N)$ is a curve over $\Q$ which represents the functor
$$S \mapsto \left\{ (E, e) \middle| \substack{\text{$E$ is an elliptic curve over $S$} \\
\text{$e$ is an $N$-torsion section over $S$}} \right\}/\iso,$$
and the map is given by
$$(E, e_1, e_2) \mapsto (E, e_1).$$
Moreover, the universal elliptic curve over $Y(N)$ is the pullback of the universal elliptic curve over $Y_1(N)$. Therefore, the class $\alpha_{(a,0), (b,0)} \in K_2(\mathcal E/Y(N))$ descends to a class in $K_2(\mathcal E/Y_1(N))$. This class is clearly defined over $\Q$. More generally, one can sometimes arrange some linear combinations of the classes $\alpha_{a,b}|_{\mathcal E_t}$ to be defined over $\Q$.

\subsection{Explicit formula in terms of elliptic functions}

In this section, we compute the functions which define the class $\alpha$ from Definition~\ref{def:class} explicitly. 

The universal elliptic curve has the Jacobi uniformization by $\H \times \C$:
$$\mathcal E(\C) = \SL_2(\Z) \backslash \H \times \C/ \Z^2,$$
where $(n,m) \in \Z^2$ acts on $\H \times \C$ by $(\tau, z) \cdot (n,m)  = (\tau, z + n\tau + m) $ and $\gamma = \begin{pmatrix}
    a & b \\ c & d
\end{pmatrix}\in\SL_2(\Z)$ acts on $\H \times \C$ by
$\gamma (\tau, z) = \left(\frac{a\tau + b}{c\tau + d}, \frac{z}{c\tau + d}\right)$.
These actions are compatible, and there is a natural map:
$$\pi \colon \SL_2(\Z) \backslash \H \times \C/ \Z^2 \to \SL_2(\Z) \backslash \H$$
whose fiber over $\tau \in \H$ is the elliptic curve $E_\tau := \C/(\Z + \Z \tau)$.

Similarly, over $Y(N)(\C)$, we have
$$\pi \colon \mathcal E(\C) = \Gamma(N) \backslash \H \times \C /\Z^2 \to \Gamma(N) \backslash \H.$$
Fix $a=(a_1,a_2), b=(b_1,b_2) \in (\Z/N\Z)^2$ such that $a,b,a-b$ are non-zero, together with integer representatives. We consider the two $N$-torsion sections
\begin{align*}
    P \colon \tau & \mapsto z_a := (a_1+a_2\tau)/N \in E_\tau, \\
    Q \colon \tau & \mapsto z_b := (b_1+b_2\tau)/N \in E_\tau.
\end{align*}

Recall the following renormalization of the Weierstrass $\sigma$-function from~\cite[\S18.2]{Lang_Elliptic_functions}
$$\varphi(\tau, z) := e^{-\frac{1}{2} \eta_1(\tau) z^2 + \pi i z} \sigma(\tau, z).$$
It has the properties:
$$\varphi(\tau, z+1) = \varphi(\tau, z); \qquad \varphi(\tau, z + \tau) = -\frac{1}{t} \varphi(\tau, z)$$
and a product expansion in terms of $q = e^{2 \pi i \tau}$ and $t = e^{2 \pi i z}$:
\begin{equation}\label{eqn:varphi_product}
    \varphi(\tau, z) = (2 \pi i)^{-1} (t - 1) \prod_{n=1}^\infty \frac{(1 - q^n t)(1 - q^n t^{-1})}{(1 - q^n)^2}.
\end{equation}
For fixed $\tau$, the function $\varphi$ of $z$ is entire, with simple zeros at the lattice point $z \in \Z + \Z\tau$. 

As above, we have the $N$-torsion point $z_{a_1,a_2} := a_1/N + a_2\tau/N \in E_\tau[N]$ for $(a_1,a_2) \in (\Z/N\Z)^2$. There is an associated function:
$$F_{a_1,a_2}(\tau, z) := t^{-a_2} \left(\frac{\varphi(\tau, z - z_{a_1,a_2})}{\varphi(\tau, z)}\right)^N.$$
Note that $F_{a_1,a_2}$ clearly does not depend on the choice of representative of $a_1$ modulo $N$. For $a_2$, we check that:
$$F_{a_1,a_2+N}(\tau,z)
=(-1)^Nq^{-a_2-N}F_{a_1,a_2}(\tau,z).$$
Therefore, changing the representative of $a_2$ changes $F_{a_1,a_2}$ by a factor independent of $z$.

Note that for fixed $\tau$ (omitting it from notation):
\begin{align}
    F_{a_1,a_2}(z + 1) & = F_{a_1,a_2}(z) \label{eqn:lattice_inv_1} \\
    F_{a_1,a_2}(z+\tau) & = (qt)^{-a_2}
    \left(
        \frac{-t^{-1}\zeta_N^{a_1} q^{a_2/N}\varphi(z-z_{a_1,a_2})}
             {-t^{-1}\varphi(z)}
    \right)^N
    =
    F_{a_1,a_2}(z).
    \label{eqn:lattice_inv_2}
\end{align}
Hence the function $F_{a_1,a_2}(z)$ descends to $E_\tau = \C/\Z + \Z\tau$, and is meromorphic with:
$$\mathrm{div}(F_{a_1,a_2}) = N(z_{a_1,a_2}) - N(0) \in E_\tau.$$

Finally, we need to study modularity of the function $F_{a_1,a_2}$. Recall that $\sigma$ transforms like a weight~$-1$ modular form:
$$\sigma\!\left(\frac{a\tau + b}{c \tau + d}, \frac{z}{c \tau + d} \right) = (c\tau + d)^{-1} \sigma(\tau, z), \qquad \gamma = \begin{pmatrix}
    a & b \\
    c & d
\end{pmatrix} \in \SL_2(\Z).$$
One uses this to deduce the transformation property for $\varphi$:
\begin{equation}\label{eqn:phi_trans}
    \varphi\!\left(\frac{a\tau+b}{c\tau+d},\,\frac{z}{c\tau+d}\right)
    = (c\tau+d)^{-1}\,
    e^{\tfrac{\pi i c z^{2}}{c\tau+d}
    + \pi i z\left(\tfrac{1}{c\tau+d} - 1\right)}
    \varphi(\tau,z).
\end{equation}
Finally, this gives the following transformation property for $F_{a_1,a_2}$:
\begin{equation}\label{eqn:trans_of_F_a,b}
F_{a_1,a_2}\!\left(
    \frac{a\tau+b}{c\tau+d},
    \frac{z}{c\tau+d}
\right)
=
e^{\pi i N z_{a_1',a_2'}
\left(
    \frac{c z_{a_1',a_2'}}{c\tau+d}
    +1-\frac{1}{c\tau+d}
\right)}
F_{a_1',a_2'}(\tau,z),
\qquad
(a_2',a_1')=(a_2,a_1)\gamma.
\end{equation}

We use these functions to write down a formula for the functions from Definition~\ref{def:class}.

\begin{proposition}
    For distinct $a, b \in (\Z/N\Z)^2$, the class $\alpha_{a,b}$ in Definition~\ref{def:class} is given explicitly by the two functions
    \begin{align*}
        f(\tau, z) & = \frac{F_{a_1,a_2}(\tau, z)}{F_{a_1,a_2}(\tau, z_b)}, \\
        g(\tau, z) & = \frac{F_{b_1,b_2}(\tau, z)}{F_{b_1,b_2}(\tau, z_a)}.
    \end{align*}
\end{proposition}
\begin{proof}
    We note that the constant in equation~\eqref{eqn:trans_of_F_a,b} is independent of $z$, and hence both quotients are $\Gamma(N)$-invariant. The invariance under $\Z^2$ follows from~\eqref{eqn:lattice_inv_1}, \eqref{eqn:lattice_inv_2}.

    For fixed $\tau$, the divisors of the two functions are $N(P) - N(O)$ and $N(Q) - N(O)$ respectively. Moreover, the quotients guarantee the value 1 at $Q$ and $P$, respectively.
\end{proof}
\subsection{Comparison with Kato's Siegel units}

Kato~\cite{Kato} uses Siegel units on modular curves to construct
classes in $K_2$ underlying his Euler system. We briefly compare
his construction with ours.

Throughout this subsection, $[a]_\ast$ denotes the norm on
meromorphic functions induced by multiplication by $a$.
Proposition~1.3 in loc.\ cit.\ gives, for any positive integer $c$
prime to $6$, a unique element
${}_c\theta \in \O(\E\setminus\E[c])^\times$ such that:
\begin{enumerate}
    \item ${}_c\theta$ has Cartier divisor $c^2[O]-\E[c]$;
    \item $[a]_\ast({}_c\theta)={}_c\theta$ for every integer $a$
    prime to $c$.
\end{enumerate}
For $c$ prime to $6N$, pulling this function back along a non-zero
$N$-torsion section $\iota_{\alpha,\beta}$ gives a Siegel unit
\[
    {}_c g_{\alpha,\beta}
    :=\iota_{\alpha,\beta}^\ast({}_c\theta)
    \in\O(Y(N))^\times.
\]

Our construction uses functions on the universal elliptic curve
itself and then specializes the resulting $K_2$-classes to its
fibers. The following proposition gives a comparison with Kato's
theta functions.

\begin{proposition}\label{prop:_Ntheta_P}
    Let $N\geq3$ be invertible on $S$, and let $E$ be an elliptic
    curve over $S$ with a full level $N$ structure. There is a
    canonically defined collection of functions
    \[
        \left\{
            {}_N\theta_P\in\O(E\setminus E[N])^\times
            \ \middle|\ P\in E[N]\setminus\{O\}
        \right\}
    \]
    satisfying:
    \begin{enumerate}
        \item ${}_N\theta_P$ has divisor
        $N^2(N+2)([P]-[O])$;
        \item $[a]_\ast({}_N\theta_P)={}_N\theta_{aP}$ for every
        integer $a$ prime to $N$.
    \end{enumerate}
    If $N$ is prime to $6$, these functions satisfy
    \[
        \prod_{P\in E[N]\setminus\{O\}}{}_N\theta_P
        =({}_N\theta)^{-N^2(N+2)},
    \]
    where ${}_N\theta$ is Kato's theta function.

    For distinct non-zero $N$-torsion sections $P,Q$, the class
    $\alpha_{P,Q}$ of Proposition~\ref{prop:univ_Bloch} is
    \[
        \alpha_{P,Q}
        =\frac{1}{N^2(N+2)^2}
        \left\{
            \frac{{}_N\theta_P}{{}_N\theta_P(Q)},
            \frac{{}_N\theta_Q}{{}_N\theta_Q(P)}
        \right\}
        \quad\text{in }K_2(E)\otimes\Q.
    \]
\end{proposition}

\begin{proof}
    Since $P$ is an $N$-torsion section, locally on $S$ we may
    choose a meromorphic function $f_P$ satisfying
    \[
        \div(f_P)=N([P]-[O]).
    \]
    Set $b=N+1$, so that $bP=P$, and define
    \begin{equation}\label{eqn:theta_P_construction}
        {}_N\theta_P
        :=\frac{f_P^{b^2}}{[b]_\ast f_P}.
    \end{equation}
    Replacing $f_P$ by $v_Pf_P$, with
    $v_P\in\O(S)^\times$, does not change this expression:
    \[
        \frac{(v_Pf_P)^{b^2}}{[b]_\ast(v_Pf_P)}
        =\frac{v_P^{b^2}f_P^{b^2}}
        {v_P^{b^2}[b]_\ast f_P}
        ={}_N\theta_P.
    \]
    Thus the locally defined functions glue, and the construction
    is independent of the choices of $f_P$.

    Since $bP=P$, the norm $[b]_\ast f_P$ has the same divisor
    as $f_P$. Consequently,
    \[
        \div({}_N\theta_P)
        =N(b^2-1)([P]-[O])
        =N^2(N+2)([P]-[O]).
    \]
    In particular, ${}_N\theta_P$ is a unit on
    $E\setminus E[N]$.

    For any integer $a$ prime to $N$, the functions
    $[a]_\ast f_P$ and $f_{aP}$ have the same divisor, so locally
    on $S$ we have
    \[
        [a]_\ast f_P=u_{a,P}f_{aP}
        \qquad\text{for some }u_{a,P}\in\O(S)^\times.
    \]
    Norms along multiplication maps commute. Applying
    $[a]_\ast$ to~\eqref{eqn:theta_P_construction} therefore gives
    \begin{align*}
        [a]_\ast({}_N\theta_P)
        &=\frac{([a]_\ast f_P)^{b^2}}
        {[b]_\ast([a]_\ast f_P)}\\
        &=\frac{(u_{a,P}f_{aP})^{b^2}}
        {[b]_\ast(u_{a,P}f_{aP})}\\
        &=\frac{u_{a,P}^{b^2}f_{aP}^{b^2}}
        {u_{a,P}^{b^2}[b]_\ast f_{aP}}\\
        &={}_N\theta_{aP}.
    \end{align*}

    Now suppose that $N$ is prime to $6$, and write
    \[
        G:=\prod_{P\in E[N]\setminus\{O\}}{}_N\theta_P.
    \]
    Its divisor is
    \[
        \div(G)
        =N^2(N+2)\bigl(E[N]-N^2[O]\bigr),
    \]
    which is also the divisor of
    $({}_N\theta)^{-N^2(N+2)}$. Their ratio is therefore a unit
    $u\in\O(S)^\times$.

    For every $a$ prime to $N$, multiplication by $a$ permutes
    the non-zero $N$-torsion sections, so $[a]_\ast G=G$.
    Kato's norm relation gives the same equality for
    $({}_N\theta)^{-N^2(N+2)}$. Hence $u^{a^2-1}=1$.
    Taking $a=2$ and $a=3$ gives $u^3=u^8=1$, and thus $u=1$.
    This proves the product formula.

    Finally, let $f$ and $g$ be the normalized functions defining
    $\alpha_{P,Q}$, so that
    \[
        \div(f)=N([P]-[O]),\qquad f(Q)=1,
        \qquad
        \div(g)=N([Q]-[O]),\qquad g(P)=1.
    \]
    Comparing divisors and values at the normalizing sections gives
    \[
        \frac{{}_N\theta_P}{{}_N\theta_P(Q)}
        =f^{N(N+2)},
        \qquad
        \frac{{}_N\theta_Q}{{}_N\theta_Q(P)}
        =g^{N(N+2)}.
    \]
    Bilinearity of the symbol now gives
    \[
        \left\{
            \frac{{}_N\theta_P}{{}_N\theta_P(Q)},
            \frac{{}_N\theta_Q}{{}_N\theta_Q(P)}
        \right\}
        =N^2(N+2)^2\{f,g\},
    \]
    proving the formula for $\alpha_{P,Q}$.
\end{proof}

\begin{remark}
    The divisor and norm conditions in
    Proposition~\ref{prop:_Ntheta_P} do not, in general,
    characterize the collection uniquely. For example, if $N$
    is even, replacing every ${}_N\theta_P$ by
    $-{}_N\theta_P$ preserves both conditions.
    The collection used here is specified by the
    choice-independent construction~\eqref{eqn:theta_P_construction}.
\end{remark}

\begin{remark}
    For distinct non-zero $P,Q$, the normalized function
    ${}_N\theta_P/{}_N\theta_P(Q)$ is uniquely determined by its
    divisor and its value $1$ at $Q$. However, this normalization modifies
    the norm relation by a unit on the base:
    \[
        [a]_\ast\left(
            \frac{{}_N\theta_P}{{}_N\theta_P(Q)}
        \right)
        =
        \frac{{}_N\theta_{aP}}{{}_N\theta_{aP}(aQ)}
        \cdot
        \frac{{}_N\theta_{aP}(aQ)}
        {({}_N\theta_P(Q))^{a^2}},
        \qquad (a,N)=1.
    \]
\end{remark}

\section{Regulators and weight 3 modular forms}

In this section, we study the regulator of the class
$\alpha_{a,b}=\{f,g\}$, represented by $i\eta(f,g)$.
For $n,m\in\Z$, let $\gamma_{n,m}$ be the homology class on
$\E_\tau=\C/(\Z+\Z\tau)$ represented by the path from $0$ to
$n+m\tau$. We also use the simplified notation $\gamma_1=\gamma_{1,0},
 \gamma_\tau=\gamma_{0,1}$, and extend this notation $\Q$-linearly when needed. Put
\[
 R^{n,m}_{a,b}(\tau)
 :=\frac1{2\pi}\int_{\gamma_{n,m}}\eta(f,g)
 =\frac1{2\pi}\Im F^{n,m}_{a,b}(\tau).
\]
Here $F^{n,m}_{a,b}$ is the unnormalized rational Deligne regulator
period, as in Lemma~\ref{lem:asakura}. In particular,
\[
 R^{n,m}_{a,b}=nR^{1,0}_{a,b}+mR^{0,1}_{a,b}.
\]
We sometimes use the shorthand $R_{a,b}=R^{0,1}_{a,b}$. When the class is defined over $\R$, its real regulator
depends only on the projection of $\gamma_{n,m}$ to the
$(-1)$-eigenspace of complex conjugation; this projection need not
be non-zero for every choice of $(n,m)$. This is why we need to consider general pairs $(n,m)$ and not just $(n,m) = (0,1)$, for example.

Before we state the main result, let us introduce some notation. For each divisor $d\mid N$ and character $\chi\bmod d$, define the Gauss sum
\[
G_d(\overline{\chi};r)
=\sum_{u\in(\mathbb Z/d\mathbb Z)^\times}
\overline{\chi}(u)e^{2\pi iru/d},
\]
and set
\[
\begin{aligned}
C_{a,b;d}(\chi)
={}&\mathbf{1}_{a_2=0}\,G_d(\overline{\chi};a_1)
-\mathbf{1}_{b_2=0}\,G_d(\overline{\chi};b_1) -\mathbf{1}_{a_2=b_2}\,G_d(\overline{\chi};a_1-b_1).
\end{aligned}
\]
The goal of this section is to prove the following result.

\begin{theorem}\label{thm:regulator_with_mu}
For every $\tau\in\H$ and $n,m\in\Z$, one has
\begin{align*}
R^{n,m}_{a,b}(\tau)
&= mC_{a,b} +\frac1{2\pi}\Im\left[
 a_0(\mu_{a,b})\left(n\tau+\tfrac m2\tau^2\right)
 -\int_\tau^{i\infty}(n+mt)(\mu_{a,b}(t)-a_0(\mu_{a,b}))\,dt
 \right],
\end{align*}
where
\begin{enumerate}
        \item $\mu_{a, b}$ is the following linear combination of weight 3 Eisenstein series:
        $$-\frac{(2\pi i)^2}{2N} \sum_{\substack{r,s\in\Z/N\Z\\(r,s)\ne(0,0)}} \zeta_N^{-((a_1-b_1)r+(b_2-a_2)s)} \left(1-\zeta_N^{a_1r-a_2s}\right) \left(1-\zeta_N^{b_2s-b_1r}\right)
        \left(1-\zeta_N^{(a_1-b_1)r+(b_2-a_2)s}\right)
        E^{(3)}_{\frac rN,\frac sN},$$
        \item its constant term at infinity is:
        $$a_0(\mu_{a,b}) := \frac{4\pi^2N^2}{3}
 \left(
 \mbf B_3\left(\left\langle\frac{a_2-b_2}{N}\right\rangle\right)
 -\mbf B_3\left(\left\langle\frac{a_2}{N}\right\rangle\right)
 +\mbf B_3\left(\left\langle\frac{b_2}{N}\right\rangle\right)
 \right),$$
 where $\mbf B_3(X)=X^3-\tfrac32X^2+\tfrac12X$,
        \item the constant $C_{a,b}$ is the following linear combination of Dirichlet $L$-values:
        $$
        \frac{1}{2\pi i}\sum_{d\mid N}\frac{d^2}{\varphi(d)}
        \sum_{\substack{\chi\bmod d\\ \chi(-1)=-1}}
        C_{a,b;d}(\chi)\,L(2,\chi).$$
    \end{enumerate}
\end{theorem}

\begin{remark}
One should think of the expression in square brackets as the regularization of the integral, i.e.\ the formula reads:
\[
 R^{n,m}_{a,b}(\tau)
 =mC_{a,b}-\frac1{2\pi}\Im
 \int_\tau^{i\infty,\mathrm{reg}}(n+mt)\mu_{a,b}(t)\,dt.
\]
When $n=0$, no linear subtraction is needed; the imaginary part is
still taken before the limit at $i\infty$.
\end{remark}

\begin{remark} \label{rmk:regulator_q_expansion}
    Note that if $\mu_{a,b}(\tau) = \sum\limits_{k=0}^\infty a_k q^k$, then the expression in the square brackets is simply:
    $$a_0 \left(n\tau+\tfrac{m}{2}\tau^2\right)
    +\sum_{k=1}^{\infty}a_k
    \left(
    \tfrac{n+m\tau}{2\pi i k}
    -\tfrac{m}{(2\pi i k)^2}
    \right)q^k.$$
    This allows for very efficient computations of the regulator.
\end{remark}

\begin{remark}
    While the formulas look quite complicated, because of the full level of generality we discuss them in, they simplify a lot in special situations. See Lemma~\ref{lemma:mu_Hes} for a nice example with $N = 3$.
\end{remark}

The proof of this theorem will occupy the rest of this section. After reviewing a regulator formula of Bloch, we will proceed in the following steps:
\begin{enumerate}
    \item abstractly prove the existence of a modular form $\mu_{a,b}$ related to Griffiths' infinitesimal invariant,
    \item compute $\mu_{a,b}$ explicitly,
    \item compute the constant term $C_{a,b}$.
\end{enumerate}

\subsection{Bloch's formula for the regulator}

We start by recalling a classical formula of Bloch for the regulator of $\alpha_{a,b}$, following~\cite{Brunault-On_Zagiers_conj}. For $q = e^{2 \pi i \tau}$ and $t = e^{2 \pi i z}$, consider the following two functions on $E_\tau \iso \C^\times/q^\Z$:
\begin{itemize}
    \item $D_q \colon E_\tau \to \R$, the Bloch elliptic dilogarithm, defined by 
    \begin{align*}
        D_q([t]) & = \sum\limits_{n=-\infty}^\infty D(t q^n),
    \end{align*}
    where $D$ is the Bloch--Wigner dilogarithm which is the analytic continuation of:
    \begin{align*}
        D(x) & = \begin{cases}
           \Im(\mathrm{Li}_2(x)) + \mathrm{arg}(1-x) \log|x| & x \in \C^\ast, |x| \leq 1, x \neq 1, \\
            0 & x = 1;
        \end{cases}
    \end{align*}
    \item $J_q \colon E_\tau \to \R$, the function 
    \begin{align*}
        J_q([t]) & = \sum_{n=0}^\infty J(tq^n) - \sum_{n=1}^\infty J(t^{-1} q^n) + \frac{1}{3} \log^2|q| \cdot B_3\left( \frac{\log|t|}{\log|q|} \right) \\
        J(x) & = \begin{cases}
            \log|x| \log|1-x| & x \in \C^\ast, x \neq 1, \\
            0 & x = 1.
        \end{cases}
    \end{align*}
\end{itemize}
Both of these functions extend linearly to $\Z[E_\tau]$. 

\begin{definition}
    Define a binary operation $\diamond \colon \Div^0(E) \times \Div^0(E) \to \Div^0(E)$ by
    $$
\sum_i m_i(P_i)\diamond\sum_j n_j(Q_j)
=
\sum_{i,j}m_i n_j[P_i-Q_j].
$$
\end{definition}

\begin{proposition}[{\cite[Prop.\ 6]{Brunault-On_Zagiers_conj}}]\label{prop:reg_Bloch}
    For any $f, g \in \C(E_\tau)^\times$, write
    $$\eta(f, g) := \log|f| \darg(g) - \log|g| \darg(f).$$
    Then:
    $$\int_{E_\tau} \eta(f, g) \wedge dz
      = (D_q + i J_q)( \div f \diamond \div g).$$
\end{proposition}

\medskip
\noindent\emph{Sign convention.}
The cited Proposition~6 prints $D_q-iJ_q$. With the displayed
definition of $J_q$ and our $d\log$ convention, the horizontal period
instead requires the sign $+iJ_q$ above. One may equivalently replace
$J_q$ by $-J_q$ throughout and retain $D_q-iJ_q$.
For example, for $N=3$, $a=(0,1)$, $b=(0,2)$, the normalized products
give $a_0(\mu_{a,b})=-4\pi^2/3$ and
$R^{1,0}(iy)\sim-2\pi y/3$, while their diamond divisor has
$J_q$-value asymptotic to $-4\pi^2y^2/3$. Thus its horizontal period
is $+J_q(\div f\diamond\div g)/(2\pi y)$.
The imaginary-axis $D_q$ formula is unaffected.
\medskip

\begin{corollary}\label{cor:Bloch_regulator}
For $\tau=x+iy$, put
\begin{align*}
 \mathcal D_{a,b}(q)&=D_q(P_a)-D_q(P_b)-D_q(P_{a-b}),\\
 \mathcal J_{a,b}(q)&=J_q(P_a)-J_q(P_b)-J_q(P_{a-b}).
\end{align*}
Then for every $n,m\in\Z$,
\[
 R^{n,m}_{a,b}(\tau)
 =\frac{N^2}{2\pi}
 \left(m\mathcal D_{a,b}(q)
       -\frac{n+mx}{y}\mathcal J_{a,b}(q)\right).
\]
In particular,
\[
 R_{a,b}(iy)
 =\frac{N^2}{2\pi}
 \left(D_q(P_a)-D_q(P_b)-D_q(P_{a-b})\right).
\]
\end{corollary}
\begin{proof}
The Riemann bilinear relation gives
\[
 \frac1{2\pi}\int_{E_\tau}\eta(f,g)\wedge dz
 =\tau R^{1,0}_{a,b}-R^{0,1}_{a,b}.
\]
The diamond divisor is
$N^2([P_{a-b}]-[P_a]-[P_{-b}]+[O])$.
Both $D_q$ and $J_q$ are odd, so taking real and imaginary parts gives
\[
 xR^{1,0}_{a,b}-R^{0,1}_{a,b}
 =-\frac{N^2}{2\pi}\mathcal D_{a,b}(q),
 \qquad
 yR^{1,0}_{a,b}
 =-\frac{N^2}{2\pi}\mathcal J_{a,b}(q).
\]
Use $R^{n,m}=nR^{1,0}+mR^{0,1}$.
\end{proof}

Thus Bloch's formula determines both basic periods, and hence every
evaluated regulator. We next express these periods as integrals of a
weight-three modular form and determine their cusp asymptotics.

\subsection{Infinitesimal invariant and the modular form $\mu_{a,b}$}

The infinitesimal invariant $\delta\alpha_{a,b}$ of the class from Definition~\ref{def:class} can be encoded in terms of a weight $3$ modular form.

\begin{theorem}\label{thm:mu(tau)}
    There is a modular form $\mu_{a,b}$ of weight $3$ and level $N$ such that
    $$\delta \alpha_{a,b} = \mu_{a,b}(\tau) \, d\tau \wedge dz.$$
\end{theorem}
\begin{proof}
    Write $\pi \colon \E \to Y$ for the universal elliptic curve over $Y = Y(N)$. Since $\dim(Y) = 1$, we have an isomorphism
    $$\Omega^2_\E \iso \pi^\ast \Omega^1_Y \otimes \Omega^1_{\E/Y},$$
    and hence by the projection formula:
    $$\pi_\ast \Omega^2_\E \iso \Omega^1_Y \otimes \pi_\ast(\Omega^1_{\E/Y}).$$
    Recalling that $\omega := \pi_\ast(\Omega^1_{\E/Y})$ is the Hodge bundle on $Y$, and the Kodaira--Spencer isomorphism $\Omega^1_Y \iso \omega^{\otimes 2}$, we obtain
    $$H^0(\E, \Omega^2_\E) \iso H^0(Y, \omega^3).$$
    Tracing through these isomorphisms gives a function $\mu_{a,b}$ holomorphic on $\H$ and transforming with weight $3$ under $\Gamma(N)$. 
    
    It remains to prove that $\mu_{a,b}$ is holomorphic at cusps. This follows from the explicit Eisenstein-series expression in Proposition~\ref{prop:mu_N_eisenstein} below, or abstractly from the main theorem of~\cite{Ma}.
\end{proof}

\begin{remark}
    This result was first observed by Collino~\cite{Collino} in the special case $N = 4$. An abstract version of it (without the construction of motivic classes) was later proved by Ma~\cite{Ma}. They both also studied higher-genus cases and other motivic cohomology groups. Since the proof in this case is elementary, we decided to include it here.
\end{remark}

\begin{corollary}
For fixed $n,m\in\Z$, any local holomorphic lift
$F^{n,m}_{a,b}$ of the unnormalized rational Deligne regulator
evaluated at $\gamma_{n,m}$ satisfies
\[
 \frac{dF^{n,m}_{a,b}}{d\tau}
 =(n+m\tau)\mu_{a,b}(\tau).
\]
Consequently, for any $\tau_0,\tau\in\H$,
\[
 F^{n,m}_{a,b}(\tau)
 =F^{n,m}_{a,b}(\tau_0)
 -\int_\tau^{\tau_0}(n+mt)\mu_{a,b}(t)\,dt,
\]
where the integral is independent of the path in $\H$.
\end{corollary}
\begin{proof}
Lemma~\ref{lem:asakura} and Theorem~\ref{thm:mu(tau)} give
\[
 \frac{dF^{n,m}_{a,b}}{d\tau}
 =\mu_{a,b}(\tau)\int_{\gamma_{n,m}}dz
 =(n+m\tau)\mu_{a,b}(\tau).
\]
The second assertion follows by integration.
\end{proof}

\begin{corollary}\label{cor:real_regulator_integral}
For every $\tau_0,\tau\in\H$ and fixed $n,m\in\Z$,
\[
 R^{n,m}_{a,b}(\tau)
 =R^{n,m}_{a,b}(\tau_0)
 -\frac1{2\pi}\Im
  \int_\tau^{\tau_0}(n+mt)\mu_{a,b}(t)\,dt.
\]
\end{corollary}

\subsection{Explicit formula for the modular form $\mu_{a,b}$}

For any $N \geq 3$, we compute the modular form $\mu_{a,b}$ of level $N$ associated with $P = z_a$ and $Q = z_b$ from Theorem~\ref{thm:mu(tau)}. In order to do that, we recall the definition of some Eisenstein series.

Write $M_k(N)_{\mathrm{Eis}}$ for the Eisenstein subspace of the space of modular forms of weight $k$ and level $\Gamma(N)$. We follow the notation of Kato~\cite[\S 3]{Kato} to give a spanning set of this space (see also~\cite[\S 4]{Diamond_Shurman}). For $(\alpha,\beta)\in\frac1N\Z^2$, we define for $z = \alpha \tau + \beta$:
\[
E^{(k)}_{(\alpha,\beta)}
:=
(-1)^k(k-1)!(2\pi i)^{-k}
\lim_{s\to0}
\sum_{\substack{(m,n)\in\Z^2\\z+m\tau+n\ne0}}
(z+m\tau+n)^{-k}|z+m\tau+n|^{-s},
\]
where the limit is understood by analytic continuation. For $k \geq 1$ not equal to $2$, this is a modular form of weight $k$ and level $N$. When $k = 2$, one has to consider linear combinations of $E_{(\alpha, \beta)}^{(2)}$ to obtain modular forms: for $(\alpha, \beta) = (a/N, b/N) \not\in \Z^2$,
$$F_{\alpha, \beta}^{(2)} := N^{-2} \sum_{x, y \in \Z/N\Z} \zeta_N^{bx - ay} E_{x/N, y/N}^{(2)} \in M_2(N)_{\mathrm{Eis}}.$$

We write $D =  q \frac{d}{dq} = \frac{1}{2\pi i} \frac{d}{d\tau}$ and $\vartheta_k = D - \frac{k}{12} E_2$ for the Serre derivative, which takes modular forms of weight~$k$ to modular forms of weight $k+2$.
    
\begin{theorem}\label{thm:mu_N_explicit}
    We have the following explicit expression for $\mu_{a,b}$:
    \[
    \mu_{a,b} = (2\pi i)^2 N^2
    \left(
        \vartheta_1(\mathscr E_N^{(1)})
        - \mathscr E_N^{(1)} \mathscr E_N^{(2)}
    \right).
    \]
    where:
    \begin{align*}
        \mathscr E_N^{(1)} & := E^{(1)}_{\frac{b_2}N,\frac{b_1}N}-E^{(1)}_{\frac{a_2}N,\frac{a_1}N}\in M_1(N)_{\mathrm{Eis}}, \\
        \mathscr E_N^{(2)} & := F^{(2)}_{\frac{a_2}N,\frac{a_1}N} + F^{(2)}_{\frac{b_2}N,\frac{b_1}N}-F^{(2)}_{\frac{b_2-a_2}N,\frac{b_1-a_1}N} \in M_2(N)_{\mathrm{Eis}}.
    \end{align*}
\end{theorem}

Before we proceed with the proof of the theorem, we recall two classical lemmas relating values and logarithmic derivatives of elliptic functions to Eisenstein series.

Recall that the logarithmic derivative of $\sigma(\tau, z)$ is the Weierstrass zeta function $\zeta(\tau, z)$. It is quasi-periodic, $\zeta(\tau, z + \omega) = \eta(\omega) + \zeta(\tau, z)$, for the additive quasi-period map $\eta \colon L_\tau \to \C$, determined by $\eta_1 = \eta(1)$ and $\eta_\tau = \eta(\tau)$. We use the notation $\eta(\tau, -) \colon \C = \R \otimes_\Z L_\tau \to \C$ for its $\R$-linear extension:
$$\eta(\tau, x + y \tau) = x\eta_1 + y \eta_\tau.$$
Note that $\eta(\tau, z + \omega) = \eta(\tau, z) + \eta(\tau, \omega)$ for all $\omega \in L_\tau$.

Following Hecke~\cite[\S 6]{Hecke1927}, we define the modified Weierstrass $\zeta$-function by
$$Z(\tau, z) := \zeta(\tau, z) - \eta(\tau, z),$$
which now is $L_\tau$-periodic:
$$Z(\tau, z + \omega) = \zeta(\tau, z+\omega) - \eta(\tau, z + \omega) = \eta(\tau, \omega) + \zeta(\tau, z) - \eta(\tau, z) - \eta(\tau, \omega) = Z(\tau, z).$$

For $a = (a_1,a_2) \in (\Z/N\Z)^2$, Hecke related $Z(\tau, z_a)$ to the weight one Eisenstein series.

\begin{lemma}[{cf.\ \cite[\S6, pp.~233--235]{Hecke1927}}]\label{lem:weight1}
For $a \in (\Z/N\Z)^2$ non-zero, $Z(\tau,z_a) = -\,2\pi i\,E^{(1)}_{\frac{a_2}N,\frac{a_1}N}(\tau)$.
\end{lemma}

Let
\[
  \mathfrak k_a(\tau) := e^{-\eta(\tau, z_a)z_a/2}\,\sigma(\tau, z_a),
  \qquad g_a := \mathfrak k_a\,\eta_{\mathrm{D}}^2
\]
be the Klein form and Siegel unit of \cite[\S 19]{Lang_Elliptic_functions}, $\eta_{\mathrm D}$ denoting the Dedekind eta function. This agrees with Kato's units up to an explicit constant.

\begin{lemma}\label{lem:varphi_klein}
We have that: $\varphi(\tau, z_a) = q^{\,a_2/N(1-a_2/N)/2}\,e^{\pi i a_1/N(1-a_2/N)}\,\mathfrak k_a(\tau)$.
\end{lemma}
\begin{proof}
Legendre's relation gives $\eta(\tau, z_a) = \eta(\tau, 1) z_a - 2\pi i a_2/N$, so
$$\mathfrak k_a = e^{-\frac12\eta_1 z_a^2}e^{\pi i a_2/N z_a}\sigma(z_a),$$ 
whereas
$\varphi(\tau,z_a) = e^{-\frac12\eta_1z_a^2}e^{\pi i z_a}\sigma(z_a)$. Hence
$\varphi(\tau,z_a) = e^{\pi i z_a(1-a_2/N)}\mathfrak k_a$, and the result follows by noting that
$e^{\pi i(a_1/N+a_2\tau/N)(1-a_2/N)} = q^{a_2/N(1-a_2/N)/2}e^{\pi i a_1/N(1-a_2/N)}$.
\end{proof}

Kato~\cite[\S3]{Kato} related the logarithmic derivative of $g_a$ to weight two Eisenstein series.

\begin{lemma}[{\cite[Prop.\ 3.11]{Kato}}]\label{lem:weight2}
For $a \in (\Z/N\Z)^2$ non-zero, $D \log g_a = - F^{(2)}_{\frac{a_2}{N}, \frac{a_1}N}$.
\end{lemma}
 
With these results in hand, we are ready to prove Theorem~\ref{thm:mu_N_explicit}.

\begin{proof}[Proof of Theorem~\ref{thm:mu_N_explicit}]
Writing
$$f(\tau, z) = \frac{F_{a_1,a_2}(\tau, z)}{F_{a_1,a_2}(\tau, z_b)}, \qquad g(\tau, z) = \frac{F_{b_1,b_2}(\tau, z)}{F_{b_1,b_2}(\tau, z_a)},$$
our goal is to compute
$$\mu = \partial_\tau \log f \cdot \partial_z \log g - \partial_z \log f \cdot \partial_\tau \log g.$$
Since we know $\mu$ is independent of $z$, our strategy is to compute the Laurent expansion at $z = 0$ of the right-hand side, and compute its constant term.

We record a few properties of $\varphi$, which can easily be deduced from the product expression~\eqref{eqn:varphi_product}:
\begin{align}
    \varphi(\tau, z) & = z + O(z^2) \quad \text{as $z \to 0$}, \label{eqn:varphi_asymptotic} \\
    \log \varphi(\tau, z) & =  \log z + \pi i z - \frac{1}{2} \eta_1(\tau) z^2 + O(z^4) \label{eqn:varphi_log_asymptotic} \\
    \varphi(\tau, -z) & = -t^{-1} \varphi(\tau, z) \label{eqn:varphi_reflection}
\end{align}

Recall that both $f$ and $g$ have poles of order $N$ at $z = 0$, and hence we may write
\begin{align*}
    f(\tau, z) & = z^{-N} f_0(\tau) (1 + f_1(\tau) z + O(z^2)) \\
    g(\tau, z) & = z^{-N} g_0(\tau) (1 + g_1(\tau) z + O(z^2))
\end{align*}
Therefore,
\begin{align*}
    \partial_z \log f & = \frac{-N}{z} + f_1(\tau) + O(z) \\
    \partial_\tau \log f & = \dlog f_0(\tau) + f_1'(\tau) z + O(z^2)
\end{align*}
and similarly for $g$. Multiplying them together gives:
\begin{align*}
    \partial_z \log f \cdot \partial_\tau \log g & = -\frac{N}{z} \dlog g_0(\tau) - N g_1'(\tau) + f_1(\tau) \dlog g_0(\tau) + O(z) \\
    \partial_\tau \log f \cdot \partial_z \log g & = -\frac{N}{z} \dlog f_0(\tau) - N f_1'(\tau) + g_1(\tau) \dlog f_0(\tau) + O(z),
\end{align*}
and hence
\begin{align*}
    \mu(\tau)
    & = N \frac{\dlog g_0(\tau)-\dlog f_0(\tau)}{z}
        + N\left(g_1'(\tau)-f_1'(\tau)\right) 
        + g_1(\tau)\dlog f_0(\tau)
        - f_1(\tau)\dlog g_0(\tau)
        + O(z).
\end{align*}
We already know $\mu$ cannot have a pole at $z=0$, so
$\dlog f_0(\tau)=\dlog g_0(\tau)$
(this also follows independently from the computations below).
As $\mu$ is independent of $z$, taking the limit as $z\to0$ gives
\begin{align}
    \mu(\tau)
    & = N\left(g_1'(\tau)-f_1'(\tau)\right)
        + g_1(\tau)\dlog f_0(\tau)
        - f_1(\tau)\dlog g_0(\tau).
    \label{eqn:mu_formal}
\end{align}

To obtain the explicit expression for $\mu(\tau)$, we now compute $f_0, g_0, f_1, g_1$. Letting
$$\psi(\tau) := q^{-a_2/N+a_2b_2/N^2}
\frac{\varphi(\tau,z_a)\varphi(\tau,z_b)}{\varphi(\tau,z_b-z_a)},$$
we first claim that
\begin{align}
    f_0(\tau) & = (-1)^N \zeta_N^{a_2b_1}\psi(\tau)^N, \label{eqn:f_0} \\
    g_0(\tau) & = \zeta_N^{a_1b_2}\psi(\tau)^N. \label{eqn:g_0}
\end{align}
Indeed, equations~\eqref{eqn:varphi_asymptotic} and~\eqref{eqn:varphi_reflection} give
\begin{align*}
    \lim_{z\to0}z^NF_{a_1,a_2}(\tau,z)
    & = (-1)^Nq^{-a_2}\varphi(\tau,z_a)^N, \\
    F_{a_1,a_2}(\tau,z_b)
    & = q^{-a_2b_2/N}\zeta_N^{-a_2b_1}
    \left(\frac{\varphi(\tau,z_b-z_a)}{\varphi(\tau,z_b)}\right)^N,
\end{align*}
and hence~\eqref{eqn:f_0}. Similarly,
\begin{align*}
    \lim_{z\to0}z^NF_{b_1,b_2}(\tau,z)
    & = (-1)^Nq^{-b_2}\varphi(\tau,z_b)^N, \\
    F_{b_1,b_2}(\tau,z_a)
    & = (-1)^Nq^{-b_2+a_2-a_2b_2/N}\zeta_N^{-a_1b_2}
    \left(\frac{\varphi(\tau,z_b-z_a)}{\varphi(\tau,z_a)}\right)^N,
\end{align*}
which gives~\eqref{eqn:g_0}. Note that $\dlog f_0(\tau) = \dlog g_0(\tau) = N \dlog \psi(\tau)$. 

Plugging in~\eqref{eqn:f_0} and~\eqref{eqn:g_0} into~\eqref{eqn:mu_formal} and setting $h(\tau) = f_1(\tau) - g_1(\tau)$ now gives:
\begin{equation}
    \mu(\tau) = -N h' - N h\,\dlog\psi. \label{eqn:mu_h_psi}
\end{equation}

There is also a simple expression for $f_1$, $g_1$ and hence $h$ in terms of the logarithmic-derivative $\phi(\tau, z) := \partial_z \log \varphi(\tau, z)$:
\begin{align*}
    f_1(\tau) & = -2\pi i a_2+N\left(\phi(\tau,-z_a)-\pi i\right),\\
    g_1(\tau) & = -2\pi i b_2+N\left(\phi(\tau,-z_b)-\pi i\right),\\
    h(\tau) & = 2\pi i(b_2-a_2)+N\left(\phi(\tau,-z_a)-\phi(\tau,-z_b)\right).
\end{align*}
This is because $\phi(\tau, z) = \frac{1}{z} +  \pi i + O(z)$ by~\eqref{eqn:varphi_log_asymptotic}, and hence:
$$\partial_z \log f = \partial_z \log F_{a_1,a_2} = -2\pi i a_2+N\left(\phi(\tau,z-z_a)-\phi(\tau,z)\right).$$
The computation of $g_1(\tau)$ is analogous. Using the reflection formula~\eqref{eqn:varphi_reflection} gives the simplified expression
\begin{align}
    h(\tau) & = 2\pi i(b_2-a_2)+N\left(\phi(\tau,z_b)-\phi(\tau,z_a)\right).
\end{align}

It remains to identify $h(\tau)$ and $\dlog\psi(\tau)$ in terms
of Eisenstein series. Write
$D:=q\frac{d}{dq}=\frac{1}{2\pi i}\partial_\tau$, so that
$h'=2\pi i\,Dh$ and
$\dlog\psi=2\pi i\,D\log\psi$.
Equation~\eqref{eqn:mu_h_psi} becomes
\[
    \mu=-2\pi i N\left(Dh+h\,D\log\psi\right).
\]
Since $D=\vartheta_1+\tfrac1{12}E_2$ on forms of weight $1$,
\begin{equation}
    \mu=-2\pi i N
    \left(\vartheta_1(h) + h\left(D\log\psi+\tfrac1{12}E_2\right) \right).
    \label{eqn:mu_serre}
\end{equation}

The reflection formula~\eqref{eqn:varphi_reflection} gives $\phi(\tau,-z) = 2\pi i - \phi(\tau,z)$, so
\[
  h(\tau) = 2\pi i(b_2-a_2)+N\left[\phi(\tau,z_b)-\phi(\tau,z_a)\right]
    = N\left[Z(\tau,z_b)-Z(\tau,z_a)\right],
\]
since $Z(\tau,z_a)=\phi(\tau,z_a)-\pi i+2\pi i a_2/N$. Lemma~\ref{lem:weight1} immediately gives:
\begin{equation}
h = -2\pi i N\left(E^{(1)}_{\frac{b_2}N,\frac{b_1}N}-E^{(1)}_{\frac{a_2}N,\frac{a_1}N}\right)
=-2\pi iN\mathscr E_N^{(1)}. \label{eqn:h_in_proof}
\end{equation}

Lemma~\ref{lem:varphi_klein} gives
\[
  \psi=e^{\pi i(2Na_1-a_2b_1-a_1b_2)/N^2}
  \frac{\mathfrak k_a\mathfrak k_b}{\mathfrak k_{b-a}}.
\]
In particular, 
$$\psi\eta_{\mathrm D}^2=e^{\pi i(2Na_1-a_2b_1-a_1b_2)/N^2}
  \frac{g_ag_b}{g_{b-a}}.$$

Since $D\log\eta_{\mathrm D}^2 = \frac1{12}E_2$ and $\dlog$ annihilates constants,
Lemma~\ref{lem:weight2} gives
\[
  D\log\psi + \tfrac1{12}E_2
  = D\log\!\left(\psi\,\eta_{\mathrm D}^2\right)
  = -F^{(2)}_{\frac{a_2}N,\frac{a_1}N}-F^{(2)}_{\frac{b_2}N,\frac{b_1}N}
  +F^{(2)}_{\frac{b_2-a_2}N,\frac{b_1-a_1}N}.
\]

Thus
\[
    h=-2\pi i N\mathscr E_N^{(1)},
    \qquad
    D\log\psi+\tfrac1{12}E_2=-\mathscr E_N^{(2)}.
\]
Substituting into~\eqref{eqn:mu_serre} gives
\begin{align*}
    \mu
    &=-2\pi i N
    \left(
        -2\pi i N\vartheta_1(\mathscr E_N^{(1)})
        +2\pi i N\mathscr E_N^{(1)}\mathscr E_N^{(2)}
    \right) \\
    &=(2\pi i)^2N^2
    \left(
        \vartheta_1(\mathscr E_N^{(1)})
        -\mathscr E_N^{(1)}\mathscr E_N^{(2)}
    \right),
\end{align*}
as required.
\end{proof}

\begin{proposition}\label{prop:mu_N_eisenstein}
We have
\begin{align}
\mu_{a, b}
&=-\frac{(2\pi i)^2}{2N}
\sum_{\substack{r,s\in\Z/N\Z\\(r,s)\ne(0,0)}}
\zeta_N^{-((a_1-b_1)r+(b_2-a_2)s)}
\left(1-\zeta_N^{a_1r-a_2s}\right)
\left(1-\zeta_N^{b_2s-b_1r}\right) \notag\\
&\hspace{37mm}\cdot
\left(1-\zeta_N^{(a_1-b_1)r+(b_2-a_2)s}\right)
E^{(3)}_{\frac rN,\frac sN}.
\label{eqn:mu_N_eisenstein}
\end{align}
\end{proposition}

\begin{proof}
By Theorem~\ref{thm:mu_N_explicit}, it is enough to prove the same identity after
dividing both sides by $(2\pi i)^2N^2$. The standard Fourier expansions of
$E^{(1)}$ and $F^{(2)}$ give the following non-constant part of the left-hand side:
\begin{align}
-\frac1{N^2}\sum_{m,n\geq1}m^2q^{mn/N}
\Big(&\zeta_N^{-(a_1-b_1)n}\mathbf1_{m\equiv b_2-a_2\bmod N}
-\zeta_N^{b_1n}\mathbf1_{m\equiv b_2\bmod N} \notag\\
&-\zeta_N^{-a_1n}\mathbf1_{m\equiv-a_2\bmod N}
+\zeta_N^{a_1n}\mathbf1_{m\equiv a_2\bmod N} \notag\\
&+\zeta_N^{-b_1n}\mathbf1_{m\equiv-b_2\bmod N}
-\zeta_N^{(a_1-b_1)n}\mathbf1_{m\equiv a_2-b_2\bmod N}\Big).
\label{eqn:eisenstein_cubic_lambert}
\end{align}

We compare this with the right-hand side. The identity
\[
(xy)^{-1}(1-x)(1-y)(1-xy)
=x^{-1}y^{-1}-x^{-1}-y^{-1}+x+y-xy
\]
with $x=\zeta_N^{a_1r-a_2s}$ and $y=\zeta_N^{b_2s-b_1r}$, followed by
orthogonality of roots of unity, gives
\begin{align*}
&\sum_{s\in\Z/N\Z}
\zeta_N^{-((a_1-b_1)n+(b_2-a_2)s)}
\left(1-\zeta_N^{a_1n-a_2s}\right)
\left(1-\zeta_N^{b_2s-b_1n}\right)\\
&\hspace{30mm}\cdot
\left(1-\zeta_N^{(a_1-b_1)n+(b_2-a_2)s}\right)\zeta_N^{ms}\\
&=N\Big(\zeta_N^{-(a_1-b_1)n}\mathbf1_{m\equiv b_2-a_2\bmod N}
-\zeta_N^{b_1n}\mathbf1_{m\equiv b_2\bmod N}
-\zeta_N^{-a_1n}\mathbf1_{m\equiv-a_2\bmod N}\\
&\hspace{19mm}
+\zeta_N^{a_1n}\mathbf1_{m\equiv a_2\bmod N}
+\zeta_N^{-b_1n}\mathbf1_{m\equiv-b_2\bmod N}
-\zeta_N^{(a_1-b_1)n}\mathbf1_{m\equiv a_2-b_2\bmod N}\Big).
\end{align*}
Substituting the Fourier expansion of $E^{(3)}_{r/N,s/N}$ therefore gives
exactly~\eqref{eqn:eisenstein_cubic_lambert}. The constant terms on both sides are
\[
-\frac1{2N^3}\sum_{s=1}^{N-1}
\zeta_N^{-(b_2-a_2)s}
\left(1-\zeta_N^{-a_2s}\right)
\left(1-\zeta_N^{b_2s}\right)
\left(1-\zeta_N^{(b_2-a_2)s}\right)
\frac{\zeta_N^s(1+\zeta_N^s)}{(1-\zeta_N^s)^3}.
\]
This proves the result.
\end{proof}

\subsection{Constant of integration}

We compute both basic periods as $\tau=iy$ tends to the cusp.
The vertical period has the same limit as before; the horizontal
period can have a linear term.

\begin{proposition}\label{prop:constant_of_integration}
Put
\[
 D_{a,b}
 :=\mathbf1_{a_2=0}D(\zeta_N^{a_1})
   -\mathbf1_{b_2=0}D(\zeta_N^{b_1})
   -\mathbf1_{a_2=b_2}D(\zeta_N^{a_1-b_1}),
\]
with the indicator conditions interpreted modulo $N$.
With $a_0(\mu_{a,b})$ as in Theorem~\ref{thm:regulator_with_mu},
one has
\[
 \lim_{y\to\infty}\mu_{a,b}(iy)=a_0(\mu_{a,b})\in\R,
\]
and
\[
 R^{1,0}_{a,b}(iy)
 =\frac{a_0(\mu_{a,b})}{2\pi}y+o(1),
 \qquad
 R^{0,1}_{a,b}(iy)=\frac{N^2}{2\pi}D_{a,b}+o(1).
\]
Consequently,
\[
 \lim_{y\to\infty}
 \left(R^{n,m}_{a,b}(iy)
       -\frac{na_0(\mu_{a,b})}{2\pi}y\right)
 =m\frac{N^2}{2\pi}D_{a,b}.
\]
\end{proposition}
\begin{proof}
For $|\zeta|=1$, $0\leq u<1$, and $q=e^{-2\pi y}$,
\[
 D_q([\zeta q^u])
 =\sum_{k=0}^{\infty}D(\zeta q^{k+u})
  -\sum_{k=1}^{\infty}D(\zeta^{-1}q^{k-u}).
\]
Since $D(z)=O(|z|\log(1/|z|))$ as $z\to0$,
\[
 \lim_{q\to0^+}D_q([\zeta q^u])
 =\begin{cases}D(\zeta),&u=0,\\0,&0<u<1.\end{cases}
\]
This is the existing vertical-period calculation.
The displayed $J_q$ series similarly gives, at the $N$-torsion points,
\[
 J_q([\zeta q^u])
 =\frac{4\pi^2y^2}{3}\mbf B_3(u)
   +O\bigl(ye^{-2\pi y/N}\bigr).
\]
For $u=0$, the initial term is $J(\zeta)=0$.
Taking the combination defining $\mathcal J_{a,b}$ and using the
Bernoulli expression in Theorem~\ref{thm:regulator_with_mu} gives
\[
 \mathcal J_{a,b}(q)
 =-\frac{y^2}{N^2}a_0(\mu_{a,b})
   +O\bigl(ye^{-2\pi y/N}\bigr).
\]
Corollary~\ref{cor:Bloch_regulator} now gives the horizontal
asymptotic. Differentiating these convergent $q$-expansions and using
$dR^{1,0}_{a,b}(iy)/dy=\Re\mu_{a,b}(iy)/(2\pi)$ identifies
$a_0(\mu_{a,b})$. Equivalently, its value follows by expanding the
normalized product functions at the identity component.
Linearity in $(n,m)$ gives the final assertion.
\end{proof}

Finally, the values of the Bloch--Wigner dilogarithm at roots of unity are known to be related to Dirichlet $L$-values as follows, cf.~\cite{BoydRodriguezVillegas2002}.

\begin{proposition}\label{prop:dilog_L_values}
    For any integer $r$, we have
    \[
        D(\zeta_N^r)
        =
        \frac{1}{iN^2}
        \sum_{d\mid N}\frac{d^2}{\varphi(d)}
        \sum_{\substack{\chi\bmod d\\ \chi(-1)=-1}}
        G_d(\overline{\chi};r)L(2,\chi).
    \]
\end{proposition}
\begin{proof}
    For $(n,d)=1$, character orthogonality gives
    \[
        \sum_{\substack{\chi\bmod d\\ \chi(-1)=-1}}
        G_d(\overline{\chi};r)\chi(n)
        =
        \frac{\varphi(d)}{2}
        \left(e^{2\pi irn/d}-e^{-2\pi irn/d}\right)
        =
        i\varphi(d)\sin(2\pi rn/d).
    \]
    On the other hand, grouping terms according to
    $\gcd(m,N)=N/d$ gives
    \[
        D(\zeta_N^r)
        =
        \sum_{m\geq1}\frac{\sin(2\pi rm/N)}{m^2}
        =
        \frac{1}{N^2}
        \sum_{d\mid N}d^2
        \sum_{\substack{n\geq1\\(n,d)=1}}
        \frac{\sin(2\pi rn/d)}{n^2}.
    \]
    Substitution of the character identity proves the result.
\end{proof}

\begin{corollary}
With the notation of Theorem~\ref{thm:regulator_with_mu},
\[
 \lim_{y\to\infty}
 \left(R^{n,m}_{a,b}(iy)
       -\frac{na_0(\mu_{a,b})}{2\pi}y\right)
 =m\frac{N^2}{2\pi}D_{a,b}=mC_{a,b}.
\]
\end{corollary}
\begin{proof}
Combine Proposition~\ref{prop:constant_of_integration} with
Proposition~\ref{prop:dilog_L_values}. The Dirichlet-$L$ evaluation
of $C_{a,b}$ is unchanged.
\end{proof}

\subsection{Completing the proof}

\begin{proof}[Proof of Theorem~\ref{thm:regulator_with_mu}]
Corollary~\ref{cor:real_regulator_integral} gives
\[
 R^{n,m}_{a,b}(\tau)
 =R^{n,m}_{a,b}(iy)
  -\frac1{2\pi}\Im\int_\tau^{iy}(n+mt)\mu_{a,b}(t)\,dt.
\]
Subtract $na_0(\mu_{a,b})y/(2\pi)$ from the first term and
$na_0(\mu_{a,b})y$ inside the imaginary-part expression, then
let $y\to\infty$. The preceding corollary gives the regularized
formula and its finite constant $mC_{a,b}$.
Separate $\mu_{a,b}(t)$ into its constant term $a_0(\mu_{a,b})$
and the difference $\mu_{a,b}(t)-a_0(\mu_{a,b})$. The constant part gives
\[
 \int_\tau^{iy}(n+mt)a_0(\mu_{a,b})\,dt
 =a_0(\mu_{a,b})\left(n(iy-\tau)
                 +\frac m2(-y^2-\tau^2)\right).
\]
Since $a_0(\mu_{a,b})$ is real, this yields the stated convergent formula.
The remaining integrand decays exponentially up to a linear factor.
The expression for $\mu_{a,b}$ is
Proposition~\ref{prop:mu_N_eisenstein}.
\end{proof}

\section{Integrality of the classes}\label{sec:integrality}

In this section, we study the integrality of the classes $\alpha_{a,b}$ for an elliptic curve $E$. The first result allows us to focus on the case of split multiplicative reduction. For an elliptic curve $E$ over a number field $K$, let~$\mathcal{E}$ be a proper flat regular minimal model of $E$ over $\O_K$. We have a localization exact sequence:
\[
K_2(\mathcal{E})_{\mbb{Q}} \to K_2(E)_{\mbb{Q}} \xrightarrow{\partial}
\bigoplus\limits_{v \text{ finite}} K^{\prime}_1(\mathcal{E}_{k_v})_\Q.
\]
where $K'$ is the algebraic $K$-group of coherent sheaves. We recall that it is enough to consider the case of split multiplicative reduction.

\begin{proposition}[{\cite[Section 3]{Scholl}}]\label{prop:int_only_split}
     The $K$-group $K^{\prime}_1(\mathcal{E}_{v})_\Q$ is non-zero if and only if $\mathcal{E}$ has split multiplicative reduction at $v$, in which case it is 1-dimensional. Moreover, the coordinate function of the identity component of $\mathcal{E}_{k_v}$ defines a basis $\Phi_1^1$ of the $1$-dimensional space $K_1'(\mathcal{E}_{k_v})_{\mbb{Q}}$.
\end{proposition}

We hence focus on the split multiplicative reduction case for the rest of this section. Thus, let us specialize to a finite extension $K/\mbb{Q}_p$ with ring of integers $\mathcal{O}_K$ and residue field $k$. Let $v \colon K^{\times} \to \mbb{Z}$ be the corresponding normalized valuation. Let $E$ be an elliptic curve over $K$ which has split multiplicative reduction; in particular, one has an isomorphism $E \cong \mbb{G}_m/q^{\mbb{Z}}$ where $q \in K^{\times}$ has valuation $n := v(q) > 0$. The minimal regular model $\mathcal{E}$ of $E$ over $\mathcal{O}_K$ has special fiber isomorphic to the standard $n$-gon.

Let $N \geq 3$ be an integer, and let $P,Q\in E(K)$ be $N$-torsion points. Via the isomorphism $E \cong \mbb{G}_m/q^{\mbb{Z}}$, the points $P,Q$ are represented by elements $u,w\in K^{\times}/q^{\mbb{Z}}$. We let
\[
d:=v(u),\qquad e:=v(w)\qquad\text{in }\mbb{Z}/n\mbb{Z}.
\]
Note that the orders of $d$ and $e$ divide $N$.

For $a=(a_1,a_2),b=(b_1,b_2)\in(\mbb{Z}/N\mbb{Z})^2$, assume that
$a_1P+a_2Q$, $b_1P+b_2Q$, and $(a_1-b_1)P+(a_2-b_2)Q$ are non-zero. Recall the class $\alpha_{a,b}\in K_2(E)_{\mbb{Q}}$ defined by the symbol
\[
\alpha_{a,b}
=\left\{\frac{f}{f(b_1P+b_2Q)},\frac{g}{g(a_1P+a_2Q)}\right\},
\]
where
\[
\opn{div}f=N(a_1P+a_2Q)-N(O),
\qquad
\opn{div}g=N(b_1P+b_2Q)-N(O).
\]

\begin{definition}
    We say $\alpha_{a,b}$ is integral if it is in the image of the first map, or equivalently, if $\partial(\alpha_{a,b})=0$.
\end{definition}

The following proposition gives a formula for $\partial(\alpha_{a,b})$.

\begin{proposition}\label{Prop:IntegralityOfXiab}
    Up to a sign $\pm$ which is independent of $P,Q,a,b$, one has
    \begin{align*}
    \partial(\alpha_{a,b})
    =\pm\frac{N^2}{3n}\Bigg(&
    \mbf{B}_3\left(\left\langle\frac{(a_1-b_1)d+(a_2-b_2)e}{n}\right\rangle\right)
    -\mbf{B}_3\left(\left\langle\frac{a_1d+a_2e}{n}\right\rangle\right)\\
    &-\mbf{B}_3\left(\left\langle\frac{-b_1d-b_2e}{n}\right\rangle\right)
    \Bigg)\cdot\Phi_1^1,
    \end{align*}
    where $\mbf{B}_3(X)=X^3-\tfrac32X^2+\tfrac12X$ is the third Bernoulli polynomial and $\langle y\rangle$ is the unique rational number $0\leq\langle y\rangle<1$ representing $y\in\mbb{Q}/\mbb{Z}$.
\end{proposition}

\begin{proof}
    Let $D$ and $D'$ denote the flat extensions of $\opn{div}f$ and $\opn{div}g$ to $\mathcal{E}$. They do not intersect the singular points of $\mathcal{E}_k$, since points in $E(K)$ extend uniquely to $\mathcal{E}^{\opn{sm}}(\mathcal{O}_K)$. 
    First note that Proposition~3.2 of \cite{schappacher1990boundary} applies. Indeed,
    the closures of the supports of $\opn{div}f$ and $\opn{div}g$ are contained in
    $\mathcal{E}^{\opn{sm}}$, since every $K$-point extends uniquely to the N\'{e}ron
    model. Moreover, $\alpha_{a,b} \in K_2(E)$ means that it is in the kernel of the tame symbol, as required. Although the proposition is stated globally, its boundary calculation is local and applies over $\mathcal{O}_K$. We use its corrected form from the erratum.

    Write for simplicity:
    \[
    A=a_1d+a_2e,\qquad B=b_1d+b_2e
    \qquad\text{in }\mbb{Z}/n\mbb{Z}.
    \]
    Identifying
    $\mathcal{E}_k^{\opn{sm}}=\mbb{G}_{m,k}\times\mbb{Z}/n\mbb{Z}$, we have
    \begin{align*}
        D_k &=N(*,A)-N(*,0),\\
        D_k' &=N(*,B)-N(*,0),
    \end{align*}
    where $*$ denotes coordinates in $\mbb{G}_m(k)$ which are irrelevant below.

    Let $\delta(\nu)=\opn{deg}(D\cap C_\nu)$ and $\delta'(\nu)=\opn{deg}(D'\cap C_\nu)$, where $C_\nu$ denotes the irreducible component indexed by $\nu\in\mbb{Z}/n\mbb{Z}$. Then
    \begin{align*}
        \delta(\nu)&=N\left(\mathbf 1_{\nu=A}-\mathbf 1_{\nu=0}\right),\\
        \delta'(\nu)&=N\left(\mathbf 1_{\nu=B}-\mathbf 1_{\nu=0}\right).
    \end{align*}
    The corrected formula of \cite[Proposition 3.2 and Erratum]{schappacher1990boundary}
    gives, up to a sign independent of $P,Q,a,b$,
    \[
    \partial(\alpha_{a,b})
    =\pm\frac1{3n}\sum_{\mu,\nu\in\mbb{Z}/n\mbb{Z}}
    \delta(\mu)\delta'(\mu+\nu)
    \mbf{B}_3\left(\left\langle\frac{\nu}{n}\right\rangle\right)\cdot\Phi_1^1.
    \]
    The four terms obtained by expanding $\delta(\mu)\delta'(\mu+\nu)$ correspond to
    \[
    (\mu,\mu+\nu)=(A,B),(A,0),(0,B),(0,0).
    \]
    Their values of $\nu$ are $B-A,-A,B,0$, and their coefficients are
    $N^2,-N^2,-N^2,N^2$, respectively. Consequently, the sum is
    \begin{align*}
    N^2\Bigg(&
    \mbf{B}_3\left(\left\langle\frac{B-A}{n}\right\rangle\right)
    -\mbf{B}_3\left(\left\langle\frac{-A}{n}\right\rangle\right)
    -\mbf{B}_3\left(\left\langle\frac{B}{n}\right\rangle\right)
    \Bigg)
    \end{align*}
    and the formula follows using
    \[
    \mbf{B}_3(\langle-x\rangle)=-\mbf{B}_3(\langle x\rangle)
    \quad\text{and}\quad
    \mbf{B}_3(0)=0.
    \]
    (The minus sign is absorbed into the sign $\pm$.)
\end{proof}

\begin{example}
    Suppose $(N,n)=1$. Then $d=e=0$ in $\mbb{Z}/n\mbb{Z}$, and hence $\alpha_{a,b}$ is integral for every choice of $a,b$.
\end{example}

We can simplify the formula slightly.

\begin{corollary}
    With notation as in Proposition~\ref{Prop:IntegralityOfXiab}, set
    \[
    x=\left\langle\frac{a_1d+a_2e}{n}\right\rangle,
    \qquad
    y=\left\langle\frac{b_1d+b_2e}{n}\right\rangle.
    \]
    Then
    \[
    \partial(\alpha_{a,b})
    =\pm\frac{N^2}{n}(x-y)
    \begin{cases}
        y(1-x)\cdot\Phi_1^1&\text{if }x\geq y,\\
        x(1-y)\cdot\Phi_1^1&\text{if }y>x.
    \end{cases}
    \]
    In particular, $\alpha_{a,b}$ is integral if and only if $x=0$, $y=0$, or $x=y$.
\end{corollary}

\begin{proof}
    This follows from the identities
    \begin{align*}
    \mbf{B}_3(x-y)-\mbf{B}_3(x)+\mbf{B}_3(y)&=3y(1-x)(x-y),\\
    \mbf{B}_3(1+x-y)-\mbf{B}_3(x)+\mbf{B}_3(y)&=3x(1-y)(x-y).\qedhere
    \end{align*}
\end{proof}

\begin{example}
    Suppose $n\mid N$ and
    \[
    a_1d+a_2e\not\equiv0,\quad
    b_1d+b_2e\not\equiv0,\quad
    a_1d+a_2e\not\equiv b_1d+b_2e\pmod n.
    \]
    Then $\alpha_{a,b}$ is not integral.
\end{example}

Interestingly, the integrality criterion matches exactly the constant terms of the function $\mu_{a,b}$ as follows.

\begin{proposition}\label{prop:integrality_constant_terms}
In the notation of Proposition~\ref{Prop:IntegralityOfXiab},
assume that $P,Q$ form a basis of $E[N]$. There exists $\gamma=\begin{pmatrix}A&B\\C&D\end{pmatrix}\in\SL_2(\Z)$ such that $C\equiv\frac{Nd}{n} \pmod N$ and $A\equiv\frac{Ne}{n}\pmod N$. For any such $\gamma$, up to the sign in
Proposition~\ref{Prop:IntegralityOfXiab},
$$
 \partial_v(\alpha_{a,b}) = \pm\frac{a_0(\mu_{a,b}|_3\gamma)}{4\pi^2n}\,\Phi_1^1,
$$
where $a_0(\mu_{a,b}|_3\gamma)$ is the constant term of
$\mu_{a,b}|_3\gamma$ at infinity, or equivalently the constant
term of $\mu_{a,b}$ at the cusp $\gamma\infty$ with this choice
of representative. In particular, $\alpha_{a,b}$ is integral at $v$ if and only if $a_0(\mu_{a,b}|_3\gamma)=0$, 
\end{proposition}

\begin{proof}
The Tate component map $E[N]\longrightarrow \frac1N\Z/\Z$ is surjective and sends $P,Q$ to $d/n,e/n$, respectively. Since $P,Q$ form a basis, the integers $Nd/n$ and $Ne/n$ generate $\Z/N\Z$. Thus $(Ne/n,Nd/n)$ is a primitive column modulo $N$, and it lifts to the first column of a matrix $\gamma\in\SL_2(\Z)$.

The isomorphism $E_{\gamma\tau}\to E_\tau$ given by
$z\mapsto(C\tau+D)z$ sends the section with index $a$ to
\[
 (C\tau+D)\frac{a_1+a_2\gamma\tau}{N}
 =
 \frac{Da_1+Ba_2+(Ca_1+Aa_2)\tau}{N},
\]
and the analogous formula holds for $b$. Functoriality of the infinitesimal invariant therefore identifies
$\mu_{a,b}|_3\gamma$ with the modular form associated with these
transformed indices. Applying the constant-term formula in
Theorem~\ref{thm:regulator_with_mu}, and using the congruences
defining $\gamma$, shows that $a_0(\mu_{a,b}|_3\gamma)$ is equal to
\begin{align*}
\frac{4\pi^2N^2}{3}\Bigg(&
 \mbf B_3\left(
 \left\langle
 \frac{(a_1-b_1)d+(a_2-b_2)e}{n}
 \right\rangle\right) -\mbf B_3\left(
 \left\langle\frac{a_1d+a_2e}{n}\right\rangle\right)
 +\mbf B_3\left(
 \left\langle\frac{b_1d+b_2e}{n}\right\rangle\right)
 \Bigg).
\end{align*}
Comparison with Proposition~\ref{Prop:IntegralityOfXiab},
using
$\mbf B_3(\langle-x\rangle)=-\mbf B_3(\langle x\rangle)$,
proves the boundary identity and the local criterion.
\end{proof}

\section{On Beilinson's conjecture}

Theorem~\ref{thm:regulator_with_mu} gives an explicit form of the
regulator appearing in (weak) Beilinson's conjecture.
Suppose we work with $\mathcal E\to Y_1(N)$ over $\Q$. At a rational smooth fiber $t$, choose $\gamma_{n,m}$ whose projection
to $H_1(\mathcal E_t(\C),\Q)^-$ is non-zero. If $\alpha_{(a_1,0), (b_1,0)}$ is integral for non-zero $a_1, b_1 \in \Z/N\Z$,
the prediction is
\[
 R^{n,m}_{(a_1,0),(b_1,0)}(t)
 =q\frac{L(\mathcal E_t,2)}{\pi^2},
 \qquad q\in\Q.
\]
One can also take linear combinations of the general classes
$\alpha_{a,b}$ for distinct $a, b \in (\Z/N\Z)^2$ that descend to $\Q$, giving the prediction:
\begin{equation}\label{eqn:Beilinson_with_R_ab_prediction}
 \sum_{a,b}\lambda_{a,b}R^{n,m}_{a,b}(t)
 =q\frac{L(\mathcal E_t,2)}{\pi^2},
 \qquad q\in\Q.
\end{equation}
In this section, we prove such formulas theoretically at CM points and give numerical evidence for it when $N = 3$ and $N = 4$.

It will be convenient to compare elements in motivic cohomology groups based on the divisors of their defining functions.

\begin{lemma}[{\cite[Theorem 3.9]{GoncharovLevin1998}}]\label{lem:B_3group}
    Let $E$ be an elliptic curve over a number field $K$. Two classes $\{f_1, g_1\}, \{f_2, g_2\} \in K_2(E)_\Q$ are equal if and only if
    $\div(f_1) \diamond \div(g_1)$ equals $\div(f_2) \diamond \div(g_2)$ as elements of the quotient
    $$B_3(E)_\Q = \left(
    \frac{\mathbb Q[E(\overline{K})]}
    {\left\langle
    [P]+[-P],\;
    \operatorname{div}(h)\diamond\operatorname{div}(1-h)
    \right\rangle_{\mathbb Q}}
    \right)^{\operatorname{Gal}(\overline{K}/K)},$$
    where the relations range over $P\in E(\overline{K})$ and $h\in\overline{K}(E)\setminus\{0,1\}$.
\end{lemma}

We gave use this description to give relations between the classes $\alpha_{a,b}$. For example, we have the following result for $N = 3$. 

\begin{corollary}\label{cor:relations}
For $N=3$ and every distinct non-zero $a,b$,
\begin{equation*}
\qquad
 \alpha_{a,b}=\frac13\bigl(
 \alpha_{a,-a}-\alpha_{b,-b}-\alpha_{a-b,b-a}\bigr).
 \qquad
\end{equation*}
\end{corollary}
\begin{proof}
This follows from Lemma~\ref{lem:B_3group} because for any fiber $E$ the image of $\alpha_{a,b}$ in $B_3(E)_\Q$ is $9([z_{a-b}]-[z_a]+[z_b])$, while the image of $\alpha_{c,-c}$ is $-27[z_c]$.
\end{proof}

\subsection{Formula at CM points}

We prove a formula of the form~\eqref{eqn:Beilinson_with_R_ab_prediction} for CM points, using a formula of Bloch. Note that CM elliptic curves do not have split multiplicative reduction, and hence the classes are automatically integral by Proposition~\ref{prop:int_only_split}.
\begin{theorem}\label{thm:CM}
Let $E/\Q$ have complex multiplication by $\mathcal O_K$, and choose
a uniformization $E(\C)\iso\C/(\Z+\Z\tau)$ with $\Re\tau\in\{0,\tfrac12\}$ and complex conjugation acting as
$z\mapsto\bar z$. Let $h\in\mathcal O_K$ satisfy $\Z+\Z\tau = h^{-1}\mathcal O_K$, and $\psi$ be the Hecke character
of $E$, with conductor $\mathfrak f$ and finite character
$\varepsilon$, normalized by
\[
    L(E,s)=L(\psi,s),
    \qquad
    \psi((u))=u\varepsilon(u).
\]
Write $f=\Nm(\mathfrak f)$ and consider $\tau$ as a point on
$Y(N)$ for $N=f\cdot\Nm(h)$. Then
\[
    L(E,2)
    =
    -\frac{8\pi^2w_E}{|d_K|f^2N^2}
    \sum_{\substack{
        a,b\in(\Z/N\Z)^2\\
        a,b,a-b\ne0\\
        a_1+a_2\tau,\ b_1+b_2\tau\in\mathcal O_K\\
        \varepsilon(b_1+b_2\tau)=1
    }}
    R_{a,b}^{0,1}(\tau),
\]
where $d_K$ is the discriminant of $K$ and $w_E\in\{\pm1\}$ the root number of $E$. 
\end{theorem}

\begin{proof}
The conductor of $E$ is $N_E=|d_K|f$. Using the functional equation for the $L$-function of $E$, we have:
\[
    L'(E,0) = \frac{w_EN_E}{4\pi^2}L(E,2) =\frac{w_E|d_K|f}{4\pi^2}L(E,2).
\]
Therefore, the CM $L$-series calculation of Bloch, presented
in~\cite[(4.3)--(4.8)]{DeningerWingberg} and translated into the
elliptic dilogarithm normalization
of~\cite[Prop.~6]{Brunault-On_Zagiers_conj}, gives
\[
    \sum_{\substack{
        u\in\mathcal O_K/(f\overline h)\\
        \varepsilon(u)=1
    }}
    D_q([u/N])
    =
    \frac{w_E|d_K|f}{4\pi N}L(E,2),
    \qquad q=e^{2\pi i\tau},
\]
where $[u/N]$ denotes the corresponding point of $E_\tau(\C)$.

Consider the indexing set of $a,b \in (\Z/N\Z)^2$ in the statement. The points indexed by $a$, including $a=0$, are the elements of
$E[f\overline h]$, which has cardinality $\Nm(f\overline h)=f^2\Nm(h)=fN$. Translation by each point indexed by $b$ permutes this subgroup. Consequently,
\[
    \frac1{N^2}
    \sum_{a,b}
    \bigl(N([P_a]-[O])\bigr)
    \diamond
    \bigl(N([P_b]-[O])\bigr)
    =
    fN
    \sum_{\substack{
        u\in\mathcal O_K/(f\overline h)\\
        \varepsilon(u)=1
    }}
    [u/N]
\]
modulo the relation $[P]+[-P]=0$, which makes the diagonal terms
$a=b$ vanish. This allows us to identify the classes using
Lemma~\ref{lem:B_3group}.

The summed class is invariant under complex conjugation, so its
regulator on $\gamma_1$ vanishes. Bloch's regulator formula
\cite[Lemma~7]{Brunault-On_Zagiers_conj}, with our normalization,
thus yields
\[
    \frac1{N^2}\sum_{a,b}R_{a,b}(\tau)
    =
    -\frac{fN}{2\pi}
    \sum_{\substack{
        u\in\mathcal O_K/(f\overline h)\\
        \varepsilon(u)=1
    }}
    D_q([u/N])
    =
    -\frac{w_E|d_K|f^2}{8\pi^2}L(E,2).
\]
Rearranging and using $w_E^2=1$ proves the assertion.
\end{proof}

\begin{remark}
This theorem generalizes to elliptic curves $E$ with CM by a non-maximal order. Indeed, for such $E$, we can choose a $\Q$-isogeny $\phi:E\to E_0$ to $E_0$ with $\operatorname{End}_{\overline\Q}(E_0)=\mathcal O_K$. Then $L(E, s) = L(E_0, s)$ and we can apply Theorem~\ref{thm:CM} to $E_0$, together with regulator functoriality~\cite[\S3]{Brunault-On_Zagiers_conj} which shows that
$$R_{a,b}(\tau_0) = \frac{\#(\ker\phi\cap E(\R)^0)}{\deg\phi}
    \left\langle
        r_{\mathcal D}\bigl(\phi^*\alpha_{a,b}\bigr),
        \gamma_{\tau}
    \right\rangle.$$
where $\tau_0$ corresponds to $E_0$ and $\tau$ corresponds to $E$.
\end{remark}

\subsection{The universal family over $Y(3)$}\label{subsec:Y(3)}

Our next goal is to study the example of the universal family over $Y(3)$ in detail. In this case, the family can be explicitly identified with the Hesse pencil of cubics. Since Beilinson's conjecture for the Hesse pencil of cubics was explicitly studied by Nemoto~\cite{Nemoto}, the goal of this section is to explicitly relate his classes to our $\alpha_{a,b}$ and apply his results. In particular, this lets us express $R_{a,b}$ in terms of hypergeometric functions.

\subsubsection{The modular curve \texorpdfstring{$Y(3)$}{Y(3)} and the Hesse pencil}
Fix $\zeta=e^{2\pi i/3} \in \mu_3$ and put $K=\Q(\zeta_3)$. The Hesse family $f:E\to\mathbb P^1$ has fibers
\begin{equation}\label{eq:hesse}
 E_t:\ x_0^3+y_0^3+z_0^3=3t x_0y_0z_0,\qquad O=[-1:1:0],
\end{equation}
and is smooth over $S=\mathbb A^1\setminus\mu_3$; put $U=f^{-1}(S)$.
The connected full level-three modular curve with the chosen Weil pairing
is
\[
 Y(3)_K\simeq S_K
 =\mathbb P^1_K\setminus\{\infty,1,\zeta,\zeta^2\}
 =\operatorname{Spec}K[t,(t^3-1)^{-1}],
\]
and its universal elliptic curve is $U_K\to S_K$ with the level structure
specified below. The four omitted fibers are triangles of lines.

Note that $S_3$ acts by permutation of $x_0,y_0,z_0$ and $\mu_3$
acts by
\[
 \zeta[x_0:y_0:z_0]=[\zeta x_0:\zeta^2y_0:z_0].
\]
Together these give an action of $\mu_3\rtimes S_3$, where a permutation
acts on $\mu_3$ by raising to its sign. In particular,
\[
 \rho=(1\ 2\ 3),\qquad
 \rho[x_0:y_0:z_0]=[y_0:z_0:x_0].
\]
The actions of $\zeta$ and $\rho$ commute on the projective cubic and
are translations by $\zeta(O)$ and $\rho(O)$, respectively. Our marking is
\begin{equation}\label{eq:marking}
 z_a=\frac{a_1+a_2\tau}{3}
 \longleftrightarrow\rho^{a_2}\zeta^{a_1}(O),
 \qquad a=(a_1,a_2)\in(\Z/3\Z)^2.
\end{equation}
Thus the nine flexes, which are exactly the three-torsion points, have
coordinates
\begin{equation}\label{eqn:torsion_in_Hesse_vs_H}
\begin{array}{c|ccc}
 &a_2=0&a_2=1&a_2=2\\ \hline
 a_1=i&[-1:\zeta^i:0]&[\zeta^i:0:-1]&[0:-1:\zeta^i]
\end{array}
\qquad(i=0,1,2).
\end{equation}
In particular $z_{(1,0)}$ corresponds to $\zeta(O)$ and $z_{(0,1)}$ to
$\rho(O)$. Inversion interchanges $x_0,y_0$.

With this marking, the origin-preserving isomorphism
\begin{equation}\label{eq:uniformization}
 \C/(\Z+\Z\tau)\xrightarrow{\sim} E_{t(\tau)}
\end{equation}
sends translation by $1/3$ to the action of $\zeta$ and translation by
$\tau/3$ to the action of $\rho$. Explicitly,
\begin{equation}\label{eq:t}
 t(\tau)=1+\frac{\eta_{\mathrm D}(\tau/3)^3}{3\eta_{\mathrm D}(3\tau)^3},
\end{equation}
where $\eta_{\mathrm D}$ is the Dedekind eta function (as above). An inverse of this map is given explicitly in Proposition~\ref{prop:hesse_inverse_period_map} below. The cusp correspondence is
\[
\begin{array}{c|cccc}
 \text{cusp in }X(3)&i\infty&0&1&-1\\ \hline
 t&\infty&1&\zeta^2&\zeta
\end{array}
\]
One can also check that:
\begin{equation}\label{eq:basepoint}
 \tau=\frac12+\frac{i}{2\sqrt3} \longleftrightarrow t = t(\tau) =0.
\end{equation}

\subsubsection{Nemoto's classes and our classes $\alpha_{a,b}$}

Write $x=x_0/z_0$, $y=y_0/z_0$ for the affine coordinates. Nemoto considers the following classes in $H_{\mathcal M}(E_t,\Q(2))$ in \cite[Definition~3.4]{Nemoto}:
\begin{align}
 \xi(\zeta)_t
 &=\left\{-\frac{t+x+y}{x+\zeta^2y+\zeta t},
           -\frac{\zeta^2t+x+\zeta y}{t+x+y}\right\},\label{eq:xi-zeta}\\
 \xi(\rho z)_t
 &=\left\{-\frac{t+x+y}{z+x+z^2ty},
           -\frac{z^2+tx+zy}{t+x+y}\right\},
 \qquad z\in\mu_3.\label{eq:xi-rho}
\end{align}
He also considers
\begin{equation}\label{eq:derived}
 \xi_{\mathrm{Hes},t}=\frac13\sum_{z\in\mu_3}\xi(\rho z)_t,
\end{equation}
which agrees with the simplest class $\{x, y\}$ for $t \in S(\overline \Q)$.

For $a,b,a-b\ne0$ in $(\Z/3\Z)^2$, recall our normalized symbol
\begin{equation}\label{eq:alpha}
 \alpha_{a,b}=\{f,g\},\qquad
 \div f=3([z_a]-[O]),\quad \div g=3([z_b]-[O]),\quad
 f(z_b)=g(z_a)=1,
\end{equation}
where we identify $z_a$ with $\rho^{a_2}\zeta^{a_1}(O)$ by~\eqref{eq:marking}.

\begin{proposition}\label{prop:dictionary}
We have:
\[
\begin{array}{c|c}
 \text{Nemoto's class}&\text{expression in }\alpha_{a,b}\\ \hline
 \xi(\zeta) & -\alpha_{(1,0),(2,0)}\\
 \xi(\rho) & -\alpha_{(0,1),(0,2)}\\
 \xi(\rho\zeta) & -\alpha_{(1,1),(2,2)}\\
 \xi(\rho\zeta^2) & -\alpha_{(2,1),(1,2)}.
\end{array}
\]
In particular,
$$\xi_{\mathrm{Hes}} =-\tfrac13\bigl(\alpha_{(0,1),(0,2)}
           +\alpha_{(1,1),(2,2)}+\alpha_{(2,1),(1,2)}\bigr) = \{x,y\}.$$
\end{proposition}
\begin{proof}
This is a simple calculation using Lemma~\ref{lem:B_3group}, together with the identification~\eqref{eqn:torsion_in_Hesse_vs_H}.
\end{proof}

\subsubsection{Regulators in terms of hypergeometric functions}

We recall Nemoto's notation for the hypergeometric functions used
below. Write $B_s=B(s,s)$ for Euler's beta function and $_{3}F_2$ for the hypergeometric series. The Kamp\'e de F\'eriet function is
\[
 F^{1;2;1}_{1;1;0}
 \left[\begin{matrix}a\\c\end{matrix};
       \begin{matrix}b_1,b_2\\d\end{matrix};
       \begin{matrix}b'\\-\end{matrix}\middle|x,y\right]
 =\sum_{m,n\geq0}
 \frac{(a)_{m+n}(b_1)_m(b_2)_m(b')_n}
      {(c)_{m+n}(d)_m}\frac{x^my^n}{m!\,n!},
\]
where $(a)_n$ is the Pochhammer symbol. Using this, Nemoto considers the functions:
\begin{align}
 H_1(t)&=B_{1/3}t\,{}_3F_2
   \left[\begin{matrix}1/3,1/3,1/3\\4/3,2/3\end{matrix}\middle|t^3\right],
 \label{eq:H1}\\
 H_2(t)&=\frac12B_{2/3}t^2\,{}_3F_2
   \left[\begin{matrix}2/3,2/3,2/3\\5/3,4/3\end{matrix}\middle|t^3\right],
 \label{eq:H2}\\
 K_{1,z}(t)
 &=-\frac32zB_{1/3}t^2F^{1;2;1}_{1;1;0}
 \left[\begin{matrix}2/3\\5/3\end{matrix};
       \begin{matrix}1/3,1/3\\2/3\end{matrix};
       \begin{matrix}1\\-\end{matrix}\middle|t^3,t^3\right] +z^2B_{1/3}t^3F^{1;2;1}_{1;1;0}
 \left[\begin{matrix}1\\2\end{matrix};
       \begin{matrix}1/3,1/3\\2/3\end{matrix};
       \begin{matrix}1\\-\end{matrix}\middle|t^3,t^3\right],
 \label{eq:K1}\\
 K_{2,z}(t)
 &=-zB_{2/3}t^3F^{1;2;1}_{1;1;0}
 \left[\begin{matrix}1\\2\end{matrix};
       \begin{matrix}2/3,2/3\\4/3\end{matrix};
       \begin{matrix}1\\-\end{matrix}\middle|t^3,t^3\right] +\frac34z^2B_{2/3}t^4F^{1;2;1}_{1;1;0}
 \left[\begin{matrix}4/3\\7/3\end{matrix};
       \begin{matrix}2/3,2/3\\4/3\end{matrix};
       \begin{matrix}1\\-\end{matrix}\middle|t^3,t^3\right],
 \label{eq:K2}
\end{align}
for $z\in\mu_3$, and the constants:
\begin{align}
 C_1&=3B_{1/3}\,{}_3F_2
   \left[\begin{matrix}1/3,1/3,1\\4/3,2/3\end{matrix}\middle|1\right],
 \label{eq:C1}\\
 C_2&=\frac32B_{2/3}\,{}_3F_2
   \left[\begin{matrix}2/3,2/3,1\\5/3,4/3\end{matrix}\middle|1\right].
 \label{eq:C2}
\end{align}

\begin{theorem}\label{thm:R}
Put $t=t(\tau)$ as in~\eqref{eq:t}, and let $n,m\in\Z$.
Continue all functions from $t=0$ along the paths induced by $\tau$,
starting at~\eqref{eq:basepoint}; the cube root below has value $1$
at $t=0$. Then
\begin{align}
 R^{n,m}_{(1,0),(2,0)}(\tau) & =\frac{3}{2\pi}\Im\big(
 (3n\zeta^2-mi\sqrt3)
 H_1(-t(1-t^3)^{-1/3}) \notag \\ 
 & \hspace{2cm}
 -(3n\zeta+mi\sqrt3)
 H_2(-t(1-t^3)^{-1/3})
 \big),
 \label{eq:R-zeta}\\
 R^{n,m}_{(j,1),(-j,2)}(\tau)
 &=\frac1{2\pi}\Im\big(
 (m+n(1-\zeta))
 \bigl(H_1(t)+K_{1,\zeta^{2j}}(t)+\zeta^jC_1\bigr) \notag \\
 & \hspace{2cm} -(m+n(1-\zeta^2))
 \bigl(H_2(t)+K_{2,\zeta^{2j}}(t)-\zeta^{2j}C_2\bigr)
 \big),
 \label{eq:R-rho}
\end{align}
where $j\in\Z/3\Z$.
For every $a,b,a-b\ne0$, one has
\begin{equation}\label{eq:R-main}
 R^{n,m}_{a,b}(\tau)
 =\frac13\bigl(
 R^{n,m}_{a,-a}(\tau)-R^{n,m}_{b,-b}(\tau)
 -R^{n,m}_{a-b,b-a}(\tau)\bigr),
\end{equation}
together with $R^{n,m}_{-a,a}=-R^{n,m}_{a,-a}$.
\end{theorem}
\begin{proof}
Under~\eqref{eq:uniformization}, the cycle identification is
\begin{equation}\label{eq:cycles}
 \gamma_{n,m}\longleftrightarrow nA-mB.
\end{equation}
By Proposition~\ref{prop:dictionary},
\[
 R^{n,m}_{(1,0),(2,0)}(\tau)
 =\frac1{2\pi}\Im\left(
 m\,r_{\mathcal D}(\xi(\zeta)_t)(B)
 -n\,r_{\mathcal D}(\xi(\zeta)_t)(A)\right),
\]
and the analogous identity holds for
$R^{n,m}_{(j,1),(-j,2)}$ with $\xi(\rho\zeta^j)_t$.
Substituting Nemoto's formulas~\cite[Theorem~1.1]{Nemoto} and using
$\zeta(1-\zeta)=i\sqrt3$ gives
\eqref{eq:R-zeta} and \eqref{eq:R-rho}.
Finally, \eqref{eq:R-main} follows by linearity from
Corollary~\ref{cor:relations}.
\end{proof}

\subsubsection{Numerical evidence for Beilinson's conjecture}

We can now give the analogue of Nemoto's numerical comparison \cite[Theorem~1.2]{Nemoto}. We use the cycle $\gamma_{1,0}$ throughout. For real $t<1$, choose the lift $\tau$ of $t=t(\tau)$ by continuation from~\eqref{eq:basepoint} along the real interval. For $t>1$, continue below $t=1$. These lifts satisfy
\[
 \left|\tau-\frac13\right|=\frac13\quad(t<1),
 \qquad
 \Re\tau=0\quad(t>1).
\]
Their numerical values are included in Table~\ref{tab:nemoto_explicit}, and a graph is given in Figure~\ref{fig:hesse-tau-portrait}. 

With these chosen branches, we give a formula for the period $\tau$ in terms of $t$. Note that this could be obtained purely numerically below, but we decided to use the formula, since it is known.

\begin{proposition}\label{prop:hesse_inverse_period_map}
We have the following explicit formula for the periods of $E_t$:
$$  
\tau(t) = \begin{cases}
     \frac{
 B_{1/3}\,{}_2F_1(\tfrac13,\tfrac13;\tfrac23;t^3)
 -tB_{2/3}\,{}_2F_1(\tfrac23,\tfrac23;\tfrac43;t^3)
 }{
 (1-\zeta)B_{1/3}\,{}_2F_1(\tfrac13,\tfrac13;\tfrac23;t^3)
 -(1-\zeta^2)tB_{2/3}\,{}_2F_1(\tfrac23,\tfrac23;\tfrac43;t^3)
 } & t<1 \\
 \frac{i}{\sqrt3}\,
 \frac{{}_2F_1(\tfrac13,\tfrac23;1;1-t^{-3})}
      {{}_2F_1(\tfrac13,\tfrac23;1;t^{-3})} & t > 1.
\end{cases}
$$
\end{proposition}

\begin{proof}
By~\eqref{eq:cycles} above, the cycles $\gamma_1,\gamma_\tau$
correspond to $A,-B$, respectively. Therefore,
\begin{equation}\label{eq:hesse_tau_period_ratio}
 \tau=-\frac{\displaystyle\int_B\omega_t}
              {\displaystyle\int_A\omega_t},
\end{equation}
where $\omega_t$ is the N\'eron differential on $E_t$.

The period formulas of Matsumoto--Terasoma--Yamazaki~\cite{matsumoto2010jacobi}, are
\begin{align*}
 \int_A\omega_t
 &=
 -(1-\zeta)B_{1/3}\,
 {}_2F_1(\tfrac13,\tfrac13;\tfrac23;t^3)
 +(1-\zeta^2)tB_{2/3}\,
 {}_2F_1(\tfrac23,\tfrac23;\tfrac43;t^3),\\
 \int_B\omega_t
 &=
 B_{1/3}\,{}_2F_1(\tfrac13,\tfrac13;\tfrac23;t^3)
 -tB_{2/3}\,{}_2F_1(\tfrac23,\tfrac23;\tfrac43;t^3).
\end{align*}
Their quotient gives the formula for $t < 0$; one can check that branch agrees by setting $t = 0$. For the continuation to $t>1$, apply the connection formulas
for Gauss's hypergeometric function and Pfaff's transformation;
see
\href{https://dlmf.nist.gov/15.8.i}
{DLMF, formulas (15.8.1), (15.8.2), and (15.8.4)}. These give:
\begin{align*}
 \int_A\omega_t
 &=\frac{2\pi i}{t}\,
 {}_2F_1(\tfrac13,\tfrac23;1;t^{-3}),\\
 \int_B\omega_t
 &=\frac{2\pi}{\sqrt3}\,
 {}_2F_1(\tfrac13,\tfrac13;1;1-t^3) =\frac{2\pi}{\sqrt3\,t}\,
 {}_2F_1(\tfrac13,\tfrac23;1;1-t^{-3}).
\end{align*}
Substituting these periods into
\eqref{eq:hesse_tau_period_ratio} proves the result.
\end{proof}

Nemoto checked when the classes $\xi_{\mathrm{Hes}}$ are integral. The proof amounts to a case-by-case analysis, using Proposition~\ref{Prop:IntegralityOfXiab}.

\begin{lemma}[{\cite[Theorem 4.11]{Nemoto}}]
    The class $\xi_{\mathrm{Hes}}|_{E_t}$ is integral if and only if $3t \in \Z$.
\end{lemma}

\begin{lemma}\label{lemma:mu_Hes}
    The modular form $\mu_{\mathrm{Hes}}$ corresponding to $\xi_{\mathrm{Hes}}$ is explicitly given by:
    $$\mu_{\mathrm{Hes}}(\tau) = \frac{4\pi^2}{3} E_{3}^{1, \chi_{-3}}(\tau)
= \frac{4\pi^2}{3}
-12\pi^2\sum_{n=1}^{\infty}
\left(\sum_{d\mid n}\chi_{-3}(d)d^2\right)q^n.$$
    As an $\eta$-quotient, this is $\frac{4\pi^2}{3}\frac{\eta_{\mathrm D}(\tau)^9}{\eta_{\mathrm D}(3\tau)^3}$. 
\end{lemma}
\begin{proof}
    Proposition~\ref{prop:dictionary} identifies
    $-\tfrac13\sum_{j=0}^2\alpha_{(j,1),(-j,2)}$
    with $\xi_{\mathrm{Hes}}=\{x,y\}$.
    Proposition~\ref{prop:mu_N_eisenstein} then gives
    \begin{align*}
        -\frac13\sum_{j=0}^2\mu_{(j,1),(-j,2)}(\tau) & = \frac{4\pi^2}{3}
     E_3^{1, \chi_{-3}},
    \end{align*}
    which can be checked explicitly on $q$-expansions.
\end{proof}

\begin{theorem}\label{thm:nemoto_explicit}
For every $\tau\in\H$, we have:
\begin{align}
 \sum_{j=0}^2R^{1,0}_{(j,1),(-j,2)}(\tau)
 & =-2\pi\Im\int_{\frac12+\frac{i}{2\sqrt3}}^\tau
 E_3^{1, \chi_{-3}}(z) \,dz 
 \label{eq:nemoto_explicit_integral} \\
 & = -2\pi\Im\tau - 9\Re\sum_{k=1}^{\infty} \left(\sum_{\substack{d\mid k}} \chi_{-3}(d) d^2\right) \frac{e^{2\pi i k\tau}}{k}.
 \label{eq:nemoto_computational}
\end{align}
where the integral is taken along any path in $\H$. For the values of $t$ and rational constants $q$ listed in Table~\ref{tab:nemoto_explicit}, the identity
\begin{equation}\label{eq:nemoto_explicit_ratio}
 2\pi\Im\int_{\frac12+\frac{i}{2\sqrt3}}^\tau
 E_3^{1, \chi_{-3}}(z)\,dz = q \cdot \frac{L(\mathcal E_\tau,2)}{\pi^2}  
\end{equation}
holds (up to 45 digits). Moreover, this equality is true theoretically for
$$t = -2, -1, -2/3, -1/3, 2/3, 5/3.$$
\end{theorem}

\begin{proof}
Recall from Lemma~\ref{lemma:mu_Hes} that \(\mu_{\mathrm{Hes}}  = \frac{4\pi^2}{3} E_{3}^{1, \chi_{-3}}(\tau),\)
whose constant term is $4\pi^2/3$. Moreover, $C_{(j,1),(-j,2)}=0$ for every $j$, since the second torsion coordinates are distinct and non-zero. Therefore, Theorem~\ref{thm:regulator_with_mu} with $(n,m)=(1,0)$ gives
\[
 \sum_{j=0}^2R^{1,0}_{(j,1),(-j,2)}(\tau)
 =-2\pi\Im\left[
 \tau-\int_\tau^{i\infty}
 (E_{3}^{1, \chi_{-3}}(z) - 1)
 \,dz\right],
\]
with zero finite integration constant. At the Fermat point $t = 0$~\eqref{eq:basepoint}, one can check the motivic cohomology class is trivial, and hence the regulator vanishes (one can also see this from~\eqref{eq:R-rho}), which proves~\eqref{eq:nemoto_explicit_integral}. Then equation~\eqref{eq:nemoto_computational} is obtained using the Fourier expansion of the Eisenstein series.

For $3t \in \{-20, -19, \ldots, 20\}$, we evaluated the period $\tau$ corresponding to $t$ using Proposition~\ref{prop:hesse_inverse_period_map}. We then evaluated formula~\eqref{eq:nemoto_computational} at $\tau$ and the corresponding $L$-value in the Pari/GP implementation, using a Weierstrass model of $E_t$. This allowed us to compute the rational values $q$ in the table.

Finally, the theoretical values are known by the work of Mellit, Brunault, and Rodriguez--Villegas, as discussed by Nemoto~\cite[pp.\ 837]{Nemoto}.
\end{proof}

\begin{remark}\label{rem:comp_to_Nemoto}
The cycle convention and the normalization of the class account for
the changes from the printed table in~\cite[Theorem~1.2]{Nemoto}.
Recall that
\[
 \sum_{j=0}^2\alpha_{(j,1),(-j,2)}=-3\xi_{\mathrm{Hes}},
\]
so our numerical ratio is three times the normalized regulator of
the Hesse class evaluated on $A$.

For $t<1$, one has $F_\infty(A)=-A-3B$, so evaluation on
$A-F_\infty(A)=2A+3B$ is twice evaluation on $A$ for the Hesse class.
Our entries are therefore $3/2$ times the corresponding values in
Nemoto's normalization.
For $t>1$, the printed numerical entries are reproduced on the
Deninger cycle $-A$, whereas we use $A$; our entries are therefore
$-3$ times those printed values.
On this branch $A-F_\infty(A)=2A$, so that literal cycle should not
be identified with $-A$.

At $t=-3$, the independent numerical calculation gives $-189/4$
for~\eqref{eq:nemoto_explicit_ratio}, corresponding to $-63/2$
for the Hesse class on $2A+3B$ in Nemoto's normalization.
Nemoto's paper has $-73/2$ instead; we assume this is a typo.
\end{remark}

\subsection{The universal family over $Y_1(4)$}\label{subsec:Y_1(4)}

In this section, we study Beilinson's conjecture for elliptic curves with $4$-torsion, using the universal family over $Y_1(4)$. Note that $\mathcal E \to Y_1(4)$ is defined over $\Q$, and we always have the motivic cohomology class
\begin{equation}\label{eqn:alpha_in_our_model}
    \alpha := \alpha_{(1,0), (3,0)} \in H^2_{\mathcal M}(\mathcal E, \Q(2)).
\end{equation}
We will study its integrality, give a simplified formula for its regulator, and verify cases of Beilinson's conjecture numerically.

As for $Y(3)$, it is cleanest to express integrality in a specific model for $Y_1(4)$. The universal elliptic curve over $Y_1(4)$ in Tate canonical form is explicitly given by
\begin{center}
    \begin{tikzcd}
        E_t = V((x-y)^2(z-w)^2 + t xyzw) \text{ in }\P^1_{x:y} \times \P^1_{z:w}  \ar[d] & E \ar[d] & \mathcal E \ar[d] \ar[l, "\iso"] \ar[d] \\
        t & \mathbb A^1 \setminus \{0, -16\} & Y_1(4) \ar[l, swap, "t(-)"] \ar[l, "\iso"]
    \end{tikzcd}
\end{center}
with identity $O = ([1:1], [1:0])$, the $4$-torsion point $P = ([1:0], [1:1])$, and our choice of Hauptmodul given by:
\begin{equation}\label{eqn:t(tau)_Y_1(4)}
    t(\tau) = -16 - \left(\frac{2 \eta_D(4\tau)}{\eta_D(\tau)}\right)^8.
\end{equation}
Here, the cusps $(\infty, 0, \frac{1}{2})$ correspond to $t$ equal to $(-16, \infty, 0)$.

For the results below, it will be convenient to convert $E_t$ to Tate normal form.

\begin{lemma}\label{lem:Y_1_4_tate_normal_form}
    Consider the affine coordinates $u=x/y$ and $v=z/w$. Then the change of variables $X=\frac{1-v}{t}, Y=-\frac{v}{t(u-1)}$ puts $E_t$ in Tate normal form
    \begin{equation}\label{eq:Y_1_4_tate_normal_form}
        Y^2+XY-\frac1tY=X^3-\frac1tX^2,
    \end{equation}
    sending $O$ to the point at infinity, $P$ to $(0,0)$,
    and $2P$ to $(1/t,0)$.
\end{lemma}
\begin{proof}
    In the affine coordinates $u,v$, the equation of $E_t$ is
    \[
        (u-1)^2(v-1)^2+tuv=0.
    \]
    Substitution gives \eqref{eq:Y_1_4_tate_normal_form}, and the
    inverse on a dense open set is
    \[
        v=1-tX,
        \qquad
        u=1-\frac{1-tX}{tY}.
    \]
    The change of coordinates therefore extends to an isomorphism
    of the smooth projective models.
\end{proof}

To invert this formula~\eqref{eqn:t(tau)_Y_1(4)}, we need to compute the period $\tau$ of the elliptic curve $E_t$, respecting the chosen marking $(O, P)$. 

\begin{proposition}\label{prop:Y_1(4)_inverse_period_map}
For $0<m<1$, consider the elliptic integral:
$$
F(m)=\int_0^{\pi/2}\frac{d\theta}
{\sqrt{1-m\sin^2\theta}}
.$$
For $t\in\mathbb R\setminus\{0,-16\}$, put
\[
\tau(t)= \frac{i}{2}
\begin{cases}
\frac{F(-\frac{16}{t})}
{F(1+\frac{16}{t})},
& t<-16,\\[10pt]
-i +\frac{F(-\frac{t}{16})}
{F(1+\frac{t}{16})},
& -16<t<0,\\[10pt]
\frac{F(\frac{16}{t+16})}
{F(\frac{t}{t+16})
+iF(\frac{16}{t+16})},
& t>0.
\end{cases}
\]
Then $\tau(t) \in \H$ is the inverse to the function $t(\tau)$ above~\eqref{eqn:t(tau)_Y_1(4)} and it induces an isomorphism of marked complex elliptic curves:
\[
(E_t(\mathbb C),O,P)
\simeq
\left(
\mathbb C/(\mathbb Z+\tau(t)\mathbb Z),\,0,\,\tfrac14
\right).
\]
\end{proposition}
\begin{proof}
    The basic idea is to use the cover $Y(2) \twoheadrightarrow Y_1(4)$ and recall that the universal elliptic curve $Y(2)$ is the Legendre family whose periods are well-known. On moduli, the map $Y(2) \twoheadrightarrow Y_1(4)$ sends an elliptic curve
    with an ordered basis of its $2$-torsion to the quotient by
    the second basis point, marked by a lift of the first basis
    point under the dual isogeny. Explicitly, on the underlying tori, this is:
    $$(\mathbb C/(\mathbb Z+\tau\mathbb Z), 0, 1/2, \tau/2) \mapsto  \left(\mathbb C/(\mathbb Z+(\tau/2)\mathbb Z),\,0,\,\tfrac14\right),$$ 
    Thus the period ratio on $Y_1(4)$ is half the corresponding Legendre
    period ratio.

    Recall the Legendre model $y^2=x(x-1)(x-m)$ for $Y(2)$, where the ordered basis $(1/2,\tau/2)$ corresponds to $((1,0),(0,0))$, and 
    $$m = \lambda(\tau) = \frac{\theta_{10}(\tau)^4}{\theta_{00}(\tau)^4} = \frac{\theta_2(\tau)^4}{\theta_3(\tau)^4}.$$
    The standard $2$-isogeny formula gives the
    quotient by $(0,0)$ as
    \[
        y^2=x\bigl(x^2+2(1+m)x+(1-m)^2\bigr),
    \]
    with marked point $(1-m,2(1-m))$ above $(1,0)$ under the dual
    isogeny. To relate this to the Tate normal form~\eqref{eq:Y_1_4_tate_normal_form}, we set
    $m=1+16/t$, and use the substitution:
    \[
        x=16(X-\tfrac1t),
        \qquad
        y=64(Y+\tfrac12(X-\tfrac1t)).
    \]
    By Lemma~\ref{lem:Y_1_4_tate_normal_form},
    the image of the Legendre curve with parameter $1+16/t$ is
    therefore $(E_t,O,P)$.

    For $0<m<1$, the Legendre period formula and the transformation
    laws for $\lambda$ give
    \[
        \lambda\left(i\frac{F(1-m)}{F(m)}\right)=m,
        \qquad
        \lambda(z+1)=\frac{\lambda(z)}{\lambda(z)-1},
        \qquad
        \lambda\left(\frac{z}{1+z}\right)=\frac1{\lambda(z)}.
    \]
    The three branches of $2\tau(t)$ use the Legendre period ratio
    directly, after $z\mapsto z+1$, and after
    $z\mapsto z/(1+z)$, respectively. All three Legendre parameters
    lie in $(0,1)$, and both transformations preserve $\H$. Hence
    $\tau(t)\in\H$ and
    \[
        \lambda(2\tau(t))=
        \begin{cases}
            1+\dfrac{16}{t}, & t<-16,\\[6pt]
            \dfrac{1+t/16}{(1+t/16)-1}, & -16<t<0,\\[10pt]
            \dfrac{1}{t/(t+16)}, & t>0
        \end{cases}
    \]
    is equal to $1+\frac{16}{t}$ in all cases. The map $Y(2)\to Y_1(4)$ now gives the claimed marked
    isomorphism.

    Finally, the standard theta identity rewrites
    \eqref{eqn:t(tau)_Y_1(4)} as
    \[
        t(\tau)=-16-\frac{16\lambda(2\tau)}{1-\lambda(2\tau)}
               =-\frac{16}{1-\lambda(2\tau)}.
    \]
    Thus $t(\tau(t))=t$, and $\tau(t)$ represents the inverse
    period map on $Y_1(4)$.
\end{proof}

Figure~\ref{fig:Y_1(4)-tau-portrait} plots the real branches of $\tau(t)$
in the fundamental domain shown in Figure~\ref{fig:gamma-one-four-domain-portrait}.

We can express the class~\eqref{eqn:alpha_in_our_model} in the model $E_t$.

\begin{lemma}\label{lemma:alpha_and_Collino}
    In the model $E$, the class $\alpha := \alpha_{(1,0), (3,0)}$ is given by $-2\left\{\tfrac{x}{y} , \tfrac{z}{w} \right\}$.
\end{lemma}
\begin{proof}
    First, a simple computation shows that
    $$2P = ([1:1], [0:1]), \quad 3P = ([0:1], [1:1]),$$
    and hence
    \begin{align*}
        \div(\tfrac{x}{y}) & = 2[3P] - 2[P], \\
        \div(\tfrac{z}{w}) & = 2[2P] - 2[O].
    \end{align*}

    The conclusion hence follows by taking the image of the classes inside the Bloch group $B_3(E_t)_\Q$ via Lemma~\ref{lem:B_3group}.
\end{proof}

\begin{proposition}
    The class $\alpha$ is integral if and only if $t \in \Z$.
\end{proposition}
\begin{proof}
    Only primes of split multiplicative reduction can contribute to
    the rational integrality obstruction by Proposition~\ref{prop:int_only_split}. We use the notation from the integrality section: fix such a prime $p$ of split multiplicative reduction, put $K=\mathbb Q_p$, and write
    \[
        E_t(K)\cong K^\times/q^{\mathbb Z},
        \qquad n=v_p(q)>0.
    \]
    Let $d\in\mathbb Z/n\mathbb Z$ be the component containing $P$, and put
    \[
        s=\left\langle\tfrac dn\right\rangle
        \in\left\{0,\tfrac14,\tfrac12,\tfrac34\right\}.
    \]
    Applying Proposition~\ref{Prop:IntegralityOfXiab} with
    $N=4$, $a=(1,0)$, and $b=(3,0)$ gives 
    \[
        \partial_p(\alpha_t)
        =\pm\frac{16}{3n}
        \left(
            2\mathbf B_3(s)
            -\mathbf B_3(\langle2s\rangle)
        \right)\Phi_1^1 = \pm\frac{32}{3n}\mathbf B_3(s)\Phi_1^1,
    \]
    since $\langle2s\rangle\in\{0,\tfrac12\}$.
    Now
    \[
        \mathbf B_3(0)=\mathbf B_3\left(\tfrac12\right)=0,
        \qquad
        \mathbf B_3\left(\tfrac14\right)=\tfrac3{64},
        \qquad
        \mathbf B_3\left(\tfrac34\right)=-\tfrac3{64}.
    \]
    Consequently, writing $E_0(K)$ for the subgroup specializing
    to the identity component of the N\'eron model, we have
    \begin{equation}\label{eq:collino-component-criterion}
        \partial_p(\alpha_t)=0
        \quad\Longleftrightarrow\quad
        2d=0
        \quad\Longleftrightarrow\quad
        2P\in E_0(K).
    \end{equation}

    To relate this condition to $t$, we use the Tate normal form~\eqref{eq:Y_1_4_tate_normal_form}, in which $2P=(1/t,0)$. Suppose first that $v_p(t)=-m<0$. Then
    \[
        c_4=1+16(1/t)+16(1/t)^2\in\mathbb Z_p^\times,
        \qquad
        \Delta=(1/t)^4(1+16/t),
        \qquad v_p(\Delta)=4m.
    \]
    Thus this equation is minimal and has split multiplicative
    reduction of type $I_{4m}$. Its reduction is $Y^2+XY=X^3$, and hence the point $2P=(1/t,0)$ reduces to the node, so
    $2P\notin E_0(K)$. Hence $\partial_p(\alpha_t)\neq 0$
    by~\eqref{eq:collino-component-criterion}.

    Conversely, suppose that $v_p(t) \geq 0$. Letting $L = K(\sqrt{t})$, and using the substitution $X'=tX, Y'=\sqrt{t}^3Y$ gives the integral Weierstrass equation
    \[
        Y'^2+\sqrt{t} X'Y' - \sqrt{t} Y' = X'^3-X'^2,
    \]
    with $2P=(1,0)$ clearly specializing to a smooth point in every residue characteristic. Thus $2P\in E_0(L)$ (even if this equation is not minimal: its smooth locus maps to the N\'eron model
    by the N\'eron mapping property, and its connected smooth
    special fiber maps into the identity component). Since $E_t/K$ has split multiplicative reduction, the map on
    component groups under an extension of ramification index $e$ is $\mathbb Z/n\mathbb Z \overset{\cdot e}\to \mathbb Z/(en)\mathbb Z$. Therefore $2P\in E_0(K)$, and $\partial_p(\alpha_t)=0$ by~\eqref{eq:collino-component-criterion}.
\end{proof}

\begin{lemma}\label{lemma:explicit_mu_Y_1(4)}
    The modular form $\mu = \mu_{(1,0),(3,0)}$ corresponding to $\alpha_{(1,0),(3,0)}$ is explicitly given by:
    \[ \mu_{(1,0),(3,0)}(\tau) = 256 \pi^2 i E^{\chi_{-4},1}_3 (\tau) = 256 \pi^2 i \sum_{n=1}^\infty \left(\sum_{d | n} \chi_{-4}(n/d)d^2 \right) q^n. \]
\end{lemma}
\begin{proof}
    By Proposition \ref{prop:mu_N_eisenstein}, 
    $$\mu = 2\pi^2 i \left(\sum_{s=0}^3 E^{(3)}_{1/4,s/4} - E^{(3)}_{3/4,s/4} \right) = 4\pi^2 i \sum_{k=0}^3 E^{(3)}_{1/4,k/4},$$
    and the result follows by comparing $q$-expansions.
\end{proof}

\begin{remark}
    The class $\{\tfrac{x}{y}, \tfrac{z}{w}\}$ was considered by Collino~\cite[\S 7]{Collino}, and he also computed the associated modular form $\mu$ in terms of {\em theta-nulls of $2 \tau$}:
    $$\mu(\tau) = 2^3 \pi^2 i \theta_{10}(2\tau)^4 \theta_{00}(2\tau)^2.$$
    One can check using $q$-expansion that this agrees with our expression in~Lemma~\ref{lemma:explicit_mu_Y_1(4)} via Lemma~\ref{lemma:alpha_and_Collino}.
\end{remark}

For Beilinson's conjecture, we could find a linear combination $\gamma_{n,m} = n \gamma_{1} + m \gamma_{\tau}$ which generates the $(-1)$-part of the homology, with $n$ and $m$ depending on the intervals for $t$ in Proposition~\ref{prop:Y_1(4)_inverse_period_map}, similarly to~\eqref{eq:cycles}. However, in this case it turns out that $\gamma_{0,1}$ always projects to the $(-1)$-part of homology, so we can limit our computation to the cycle $\gamma_{0,1}$ throughout, and take imaginary parts.

\begin{theorem}\label{thm:Beilinson_Y_1(4)}
    For every $\tau \in \H$, we have:
    \begin{align}
        R_{(1,0),(3,0)}^{0,1}(\tau) &= \frac{16 G}{\pi} - 128 \pi \Re \int_\tau^{i \infty} E^{\chi_{-4}, 1}_3(z) dz \label{eq:Y_1(4)_explicit_integral} \\
        &= \frac{16 G}{\pi} + 128 \pi \Re \left[ \sum_{n=1}^\infty \chi_{-4}(n) \left( \frac{\tau}{2\pi i n} \frac{q^n}{(1 - q^n)^2} - \frac{1}{(2\pi i n)^2} \frac{q^n}{1 - q^n} \right) \right], \label{eq:Y_1(4)_lambert_series}
    \end{align}
    where $G = 1 - \frac{1}{3^2} + \frac{1}{5^2} - \frac{1}{7^2} + \dots$ is Catalan's constant.
    For the values of $t$ and rational constants~$q$ listed in Table \ref{tab:Y_1(4)_explicit}, the identity
    \begin{equation}\label{eq:Y_1(4)_explicit_ratio}
        R_{(1,0),(3,0)}^{0,1}(\tau) = q \frac{L(\E_\tau, 2)}{\pi^2} \end{equation}
    holds (up to 45 digits). Moreover, this equality is true theoretically for
    $$t = -8, 16.$$
\end{theorem}
\begin{proof}
    The modular form $\mu_{(1,0),(3,0)}$ was determined in Lemma \ref{lemma:explicit_mu_Y_1(4)}.
    Since $G = L(2, \chi_{-4})$, it follows that $C_{(1,0),(3,0)} = \frac{16 G}{\pi}$.
    Hence, Theorem \ref{thm:regulator_with_mu} with $(n,m)=(0,1)$ gives 
    \[ R_{(1,0),(3,0)}^{0,1}(\tau) = \frac{16 G}{\pi} + 128 \pi \Re \int_\tau^{i \infty} E^{\chi_{-4}, 1}_3(z) dz, \]
    which is (\ref{eq:Y_1(4)_explicit_integral}).
    Recalling the $q$-expansion of $E^{\chi_{-4},1}_3$, by Remark \ref{rmk:regulator_q_expansion}, the integral can be rewritten as
    \[  \sum_{n=1}^\infty \left( \sum_{d|n} \chi_{-4}(n/d) d^2 \right) \left( \frac{\tau}{2\pi i n} - \frac{1}{(2\pi i n)^2} \right) e^{2\pi i n \tau}, \]
    which rearranges to
    \begin{align*}
        &\sum_{n=1}^\infty \left( \sum_{d | n} \chi_{-4}(d) \left( \frac{\tau}{2\pi i d (n/d)} \left(\frac{n}{d} \right)^2 - \frac{1}{(2\pi i d)^2 (n/d)^2} \left( \frac{n}{d} \right)^2 \right) \right) q^n \\
        &= \sum_{d=1}^\infty \chi_{-4}(d) \left( \frac{\tau}{2\pi i d} \sum_{m=1}^\infty m q^{dm} - \frac{1}{(2\pi i d)^2} \sum_{m=1}^\infty q^{dm} \right) \\
        &= \sum_{n=1}^\infty \chi_{-4}(n) \left( \frac{\tau}{2\pi i n} \frac{q^n}{(1 - q^n)^2} - \frac{1}{(2\pi i n)^2} \frac{q^n}{1 - q^n} \right).
    \end{align*}
    This gives (\ref{eq:Y_1(4)_lambert_series}), which is used to evaluate $R^{0,1}_{(1,0),(3,0)}(\tau)$ in Sage once $\tau$ is computed using Proposition~\ref{prop:Y_1(4)_inverse_period_map}.
    Using a Weierstrass model of $\E_t$, the values $L(\E_t, 2)$ are evaluated in Pari/GP, and compared with $R^{0,1}_{(1,0),(3,0)}(\tau)$. Hence we obtain Table \ref{tab:Y_1(4)_explicit}.

    Finally, for $t = -8$ and $t = 16$, both the curves have CM, and we can apply Theorem~\ref{thm:CM} to obtain the equality theoretically.
\end{proof}

\providecommand{\bysame}{\leavevmode\hbox to3em{\hrulefill}\thinspace}
\providecommand{\MR}{\relax\ifhmode\unskip\space\fi MR }
\providecommand{\MRhref}[2]{%
  \href{http://www.ams.org/mathscinet-getitem?mr=#1}{#2}
}
\providecommand{\href}[2]{#2}

\clearpage
\renewcommand{\appendixname}{}
\appendix
\section{Numerical tables and figures}

\begin{table}[!ht]
\centering
\begingroup
\small
\setlength{\tabcolsep}{7pt}
\renewcommand{\arraystretch}{1.15}
\begin{tabular}{cccc}
\hline
$3t$ & $\Re\tau$ & $\Im\tau$ &
$q$ in~\eqref{eq:nemoto_explicit_ratio}\\
\hline
$-20$ & 0.657740147588 & 0.076624604249 & $-\frac{24081}{512}$ \\
$-19$ & 0.657431485028 & 0.077919825330 & $-\frac{313}{4}$ \\
$-18$ & 0.657088680849 & 0.079332125056 & $-\frac{5859}{152}$ \\
$-17$ & 0.656705378625 & 0.080880352588 & $-\frac{1235}{24}$ \\
$-16$ & 0.656273511885 & 0.082587845281 & $-\frac{4123}{64}$ \\
$-15$ & 0.655782686038 & 0.084483880424 & $-\frac{189}{4}$ \\
$-14$ & 0.655219272592 & 0.086605734329 & $-\frac{2771}{56}$ \\
$-13$ & 0.654565047835 & 0.089001666890 & $-\frac{417}{8}$ \\
$-12$ & 0.653795087746 & 0.091735353434 & $-\frac{351}{8}$ \\
$-11$ & 0.652874405738 & 0.094892645436 & $-\frac{679}{16}$ \\
$-10$ & 0.651752380725 & 0.098592197304 & $-\frac{3081}{64}$ \\
$-9$ & 0.650353126032 & 0.103002728840 & $-\frac{189}{4}$ \\
$-8$ & 0.648558023335 & 0.108372071699 & $-\frac{231}{8}$ \\
$-7$ & 0.646172290484 & 0.115077791080 & $-\frac{185}{4}$ \\
$-6^\dagger$ & 0.642857142857 & 0.123717914826 & $-\frac{243}{8}$ \\
$-5$ & 0.637984247443 & 0.135273543768 & $-\frac{57}{2}$ \\
$-4$ & 0.630314020887 & 0.151372330138 & $-\frac{273}{8}$ \\
$-3^\dagger$ & 0.617335235322 & 0.174510832838 & $-\frac{81}{4}$ \\
$-2^\dagger$ & 0.594446066619 & 0.207198580176 & $-\frac{105}{8}$ \\
$-1^\dagger$ & 0.556061554023 & 0.247998489551 & $-\frac{21}{2}$ \\
$1$ & 0.426737192048 & 0.319979421664 & $\frac{39}{4}$ \\
$2^\dagger$ & 0.329449232003 & 0.333310703200 & $\frac{171}{8}$ \\
$4$ & 0.000000000000 & 0.615815242143 & $\frac{333}{8}$ \\
$5^\dagger$ & 0.000000000000 & 0.747399113909 & $\frac{147}{2}$ \\
$6$ & 0.000000000000 & 0.843835557245 & $\frac{567}{8}$ \\
$7$ & 0.000000000000 & 0.921907152548 & $\frac{237}{4}$ \\
$8$ & 0.000000000000 & 0.988093086373 & $\frac{1455}{16}$ \\
$9$ & 0.000000000000 & 1.045771676205 & $\frac{351}{4}$ \\
$10$ & 0.000000000000 & 1.096989141997 & $\frac{2919}{40}$ \\
$11$ & 0.000000000000 & 1.143101884203 & $\frac{489}{4}$ \\
$12$ & 0.000000000000 & 1.185065018194 & $\frac{567}{8}$ \\
$13$ & 0.000000000000 & 1.223580947530 & $\frac{1085}{12}$ \\
$14$ & 0.000000000000 & 1.259183501165 & $\frac{2717}{24}$ \\
$15$ & 0.000000000000 & 1.292289034113 & $\frac{837}{8}$ \\
$16$ & 0.000000000000 & 1.323229172416 & $\frac{12207}{128}$ \\
$17$ & 0.000000000000 & 1.352272704347 & $\frac{2443}{20}$ \\
$18$ & 0.000000000000 & 1.379640727534 & $\frac{5805}{56}$ \\
$19$ & 0.000000000000 & 1.405517432743 & $\frac{427}{4}$ \\
$20$ & 0.000000000000 & 1.430057968147 & $\frac{7973}{64}$ \\
\hline
\end{tabular}
\endgroup

\caption{Numerical comparison, verifying~\eqref{eq:nemoto_explicit_ratio}. The decimal entries are rounded to twelve places, but the value of $q$ is correct until at least 45 digits. The theoretically verified values are marked with $\dagger$.}

\label{tab:nemoto_explicit}
\end{table}

\clearpage

\begin{figure}[p]
  \centering
  \begin{adjustbox}{max width=\linewidth,max totalheight=.83\textheight}
\begin{tikzpicture}[>=Stealth]
\useasboundingbox (-.05,-1.85) rectangle (15.5,16.7);
\tikzset{tau inset/.style={shift={(7.4cm,6.5cm)},scale=.88,
  transform shape,x=46cm,y=46cm}}
\begin{scope}[tau inset]
  \coordinate (tau-inset-sw) at (-.020,-.017);
  \coordinate (tau-inset-se) at (.167,-.017);
\end{scope}
\begin{scope}[shift={(2.8cm,0cm)},x=10cm,y=10cm]
  \fill[domaingreen!10] \hexagonpath;
  \foreach \yy in {0.3,0.6,0.9,1.2,1.5}{
    \draw[black!7,line width=.25pt] (-.25,\yy) -- (1.10,\yy);
    \node[anchor=east,font=\footnotesize,text=black!65] at (-.267,\yy) {\yy};
  }
  \draw[black!22,line width=.35pt] (-.25,0) rectangle (1.10,1.56);
  \hexagonboundary
  \node[anchor=west,font=\small] at (-.25,1.635) {\textbf{(a)}\quad The real branches and the 41 sampled parameters};
  \draw[->,black!55,line width=.45pt] (-.25,0) -- (1.125,0);
  \node[anchor=west,font=\small] at (1.13,0) {$\Re\tau$};
  \node[anchor=east,font=\small] at (-.27,1.56) {$\Im\tau$};
  \foreach \xx/\lab in {0/0,0.333333333333/{\frac13},0.5/{\frac12},0.666666666667/{\frac23},1/1}{
    \draw[black!50,line width=.4pt] (\xx,0) -- (\xx,-.009);
    \node[anchor=north,font=\small] at (\xx,-.014) {$\lab$};
  }
  \draw[branchblue,line width=1.05pt] (0,0)
    arc[start angle=180,end angle=0,radius=1/3];
  \draw[branchblue,->,line width=1.05pt]
    ({1/3+cos(98)/3},{sin(98)/3}) arc[start angle=98,end angle=119,radius=1/3];
  \draw[branchorange,line width=1.05pt,->] (0,.013) -- (0,1.557);
  \node[anchor=west,font=\footnotesize,text=branchorange,fill=white,inner sep=1pt] at (.06,1.515) {$t\to+\infty$};
  \draw[black!80,dashed,line width=.9pt] (.55,.07) rectangle (.675,.26);
  \draw[black!32,dashed,line width=.4pt,rounded corners=3pt]
    (.55,.26) -- (.55,.465) -- (tau-inset-sw);
  \draw[black!32,dashed,line width=.4pt,rounded corners=3pt]
    (.675,.26) -- (.675,.465) -- (tau-inset-se);
\fill[branchblue] (0.657740147587926,0.076624604248877) circle[radius=.55pt];
\fill[branchblue] (0.657431485027562,0.077919825330243) circle[radius=.55pt];
\fill[branchblue] (0.657088680849448,0.079332125055561) circle[radius=.55pt];
\fill[branchblue] (0.656705378625302,0.080880352588254) circle[radius=.55pt];
\fill[branchblue] (0.656273511884921,0.082587845281128) circle[radius=.55pt];
\fill[branchblue] (0.655782686037982,0.084483880423809) circle[radius=.55pt];
\fill[branchblue] (0.655219272592105,0.086605734328676) circle[radius=.55pt];
\fill[branchblue] (0.654565047835393,0.089001666889887) circle[radius=.55pt];
\fill[branchblue] (0.653795087746356,0.091735353433879) circle[radius=.55pt];
\fill[branchblue] (0.652874405737640,0.094892645435866) circle[radius=.55pt];
\fill[branchblue] (0.651752380725038,0.098592197304200) circle[radius=.55pt];
\fill[branchblue] (0.650353126031820,0.103002728840161) circle[radius=.55pt];
\fill[branchblue] (0.648558023335323,0.108372071698664) circle[radius=.55pt];
\fill[branchblue] (0.646172290484344,0.115077791079684) circle[radius=.55pt];
\fill[branchblue] (0.642857142857143,0.123717914826348) circle[radius=.55pt];
\fill[branchblue] (0.637984247442638,0.135273543767717) circle[radius=.55pt];
\fill[branchblue] (0.630314020886737,0.151372330138037) circle[radius=.55pt];
\fill[branchblue] (0.617335235322379,0.174510832837723) circle[radius=.55pt];
\fill[branchblue] (0.594446066619093,0.207198580176484) circle[radius=.55pt];
\fill[branchblue] (0.556061554023224,0.247998489550696) circle[radius=.55pt];
\fill[branchblue] (0.500000000000000,0.288675134594813) circle[radius=1.8pt];
\draw[branchblue!65,line width=.4pt] (.5,.288675134594813) -- (.73,.37);
\node[anchor=west,align=left,fill=white,inner sep=2pt,font=\small] at (.735,.38)
  {$t=0$\\[2pt]$\displaystyle\tau=\frac12+\frac{i}{2\sqrt3}$};
\fill[branchblue] (0.426737192048350,0.319979421663732) circle[radius=1.25pt];
\draw[branchblue!65,line width=.35pt] (0.426737192048350,0.319979421663732) -- (0.445000000000000,0.390000000000000);
\node[font=\small,fill=white,inner sep=1.4pt] at (0.445000000000000,0.405000000000000) {$t=\frac{1}{3}$};
\fill[branchblue] (0.329449232003293,0.333310703200436) circle[radius=1.25pt];
\draw[branchblue!65,line width=.35pt] (0.329449232003293,0.333310703200436) -- (0.225000000000000,0.393000000000000);
\node[font=\small,fill=white,inner sep=1.4pt] at (0.225000000000000,0.408000000000000) {$t=\frac{2}{3}^\dagger$};
\draw[draw=branchorange,fill=white,line width=.8pt] (0,0) circle[radius=1.8pt];
\node[anchor=west,font=\small,fill=white,inner sep=1.3pt] at (.045,.043) {$t=1:\ \tau\to0$};
\fill[branchorange] (0.000000000000000,0.615815242142806) circle[radius=1.25pt];
\draw[draw=branchorange!65,line width=.35pt] (0,0.615815242142806) -- (0.065000000000000,0.615815242142806);
\node[anchor=west,font=\small,inner sep=1.3pt,fill=white] at (0.065000000000000,0.615815242142806) {$t=\frac{4}{3}$};
\fill[branchorange] (0.000000000000000,0.747399113909460) circle[radius=1.25pt];
\draw[draw=branchorange!65,line width=.35pt] (0,0.747399113909460) -- (-0.065000000000000,0.747399113909460);
\node[anchor=east,font=\small,inner sep=1.3pt,fill=white] at (-0.065000000000000,0.747399113909460) {$t=\frac{5}{3}^\dagger$};
\fill[branchorange] (0.000000000000000,0.843835557245324) circle[radius=1.25pt];
\draw[draw=branchorange!65,line width=.35pt] (0,0.843835557245324) -- (0.065000000000000,0.843835557245324);
\node[anchor=west,font=\small,inner sep=1.3pt,fill=white] at (0.065000000000000,0.843835557245324) {$t=2$};
\fill[branchorange] (0.000000000000000,0.921907152547873) circle[radius=1.25pt];
\draw[draw=branchorange!65,line width=.35pt] (0,0.921907152547873) -- (-0.065000000000000,0.921907152547873);
\node[anchor=east,font=\small,inner sep=1.3pt,fill=white] at (-0.065000000000000,0.921907152547873) {$t=\frac{7}{3}$};
\fill[branchorange] (0.000000000000000,0.988093086372602) circle[radius=1.25pt];
\draw[draw=branchorange!65,line width=.35pt] (0,0.988093086372602) -- (0.065000000000000,0.988093086372602);
\node[anchor=west,font=\small,inner sep=1.3pt,fill=white] at (0.065000000000000,0.988093086372602) {$t=\frac{8}{3}$};
\fill[branchorange] (0.000000000000000,1.045771676204816) circle[radius=1.25pt];
\draw[draw=branchorange!65,line width=.35pt] (0,1.045771676204816) -- (-0.065000000000000,1.045771676204816);
\node[anchor=east,font=\small,inner sep=1.3pt,fill=white] at (-0.065000000000000,1.045771676204816) {$t=3$};
\fill[branchorange] (0.000000000000000,1.096989141997123) circle[radius=1.25pt];
\draw[draw=branchorange!65,line width=.35pt] (0,1.096989141997123) -- (0.065000000000000,1.096989141997123);
\node[anchor=west,font=\small,inner sep=1.3pt,fill=white] at (0.065000000000000,1.096989141997123) {$t=\frac{10}{3}$};
\fill[branchorange] (0.000000000000000,1.143101884203450) circle[radius=1.25pt];
\draw[draw=branchorange!65,line width=.35pt] (0,1.143101884203450) -- (-0.065000000000000,1.143101884203450);
\node[anchor=east,font=\small,inner sep=1.3pt,fill=white] at (-0.065000000000000,1.143101884203450) {$t=\frac{11}{3}$};
\fill[branchorange] (0.000000000000000,1.185065018194386) circle[radius=1.25pt];
\draw[draw=branchorange!65,line width=.35pt] (0,1.185065018194386) -- (0.065000000000000,1.185065018194386);
\node[anchor=west,font=\small,inner sep=1.3pt,fill=white] at (0.065000000000000,1.185065018194386) {$t=4$};
\fill[branchorange] (0.000000000000000,1.223580947530269) circle[radius=1.25pt];
\draw[draw=branchorange!65,line width=.35pt] (0,1.223580947530269) -- (-0.065000000000000,1.223580947530269);
\node[anchor=east,font=\small,inner sep=1.3pt,fill=white] at (-0.065000000000000,1.223580947530269) {$t=\frac{13}{3}$};
\fill[branchorange] (0.000000000000000,1.259183501164644) circle[radius=1.25pt];
\draw[draw=branchorange!65,line width=.35pt] (0,1.259183501164644) -- (0.065000000000000,1.259183501164644);
\node[anchor=west,font=\small,inner sep=1.3pt,fill=white] at (0.065000000000000,1.259183501164644) {$t=\frac{14}{3}$};
\fill[branchorange] (0.000000000000000,1.292289034112528) circle[radius=1.25pt];
\draw[draw=branchorange!65,line width=.35pt] (0,1.292289034112528) -- (-0.065000000000000,1.292289034112528);
\node[anchor=east,font=\small,inner sep=1.3pt,fill=white] at (-0.065000000000000,1.292289034112528) {$t=5$};
\fill[branchorange] (0.000000000000000,1.323229172415752) circle[radius=1.25pt];
\draw[draw=branchorange!65,line width=.35pt] (0,1.323229172415752) -- (0.065000000000000,1.323229172415752);
\node[anchor=west,font=\small,inner sep=1.3pt,fill=white] at (0.065000000000000,1.323229172415752) {$t=\frac{16}{3}$};
\fill[branchorange] (0.000000000000000,1.352272704346787) circle[radius=1.25pt];
\draw[draw=branchorange!65,line width=.35pt] (0,1.352272704346787) -- (-0.065000000000000,1.352272704346787);
\node[anchor=east,font=\small,inner sep=1.3pt,fill=white] at (-0.065000000000000,1.352272704346787) {$t=\frac{17}{3}$};
\fill[branchorange] (0.000000000000000,1.379640727534317) circle[radius=1.25pt];
\draw[draw=branchorange!65,line width=.35pt] (0,1.379640727534317) -- (0.065000000000000,1.379640727534317);
\node[anchor=west,font=\small,inner sep=1.3pt,fill=white] at (0.065000000000000,1.379640727534317) {$t=6$};
\fill[branchorange] (0.000000000000000,1.405517432742865) circle[radius=1.25pt];
\draw[draw=branchorange!65,line width=.35pt] (0,1.405517432742865) -- (-0.065000000000000,1.405517432742865);
\node[anchor=east,font=\small,inner sep=1.3pt,fill=white] at (-0.065000000000000,1.405517432742865) {$t=\frac{19}{3}$};
\fill[branchorange] (0.000000000000000,1.430057968146692) circle[radius=1.25pt];
\draw[draw=branchorange!65,line width=.35pt] (0,1.430057968146692) -- (0.065000000000000,1.430057968146692);
\node[anchor=west,font=\small,inner sep=1.3pt,fill=white] at (0.065000000000000,1.430057968146692) {$t=\frac{20}{3}$};

\end{scope}
\begin{scope}[tau inset]
  \fill[white] (-.020,-.017) rectangle (.167,.232);
  \draw[black!16,line width=.35pt] (-.020,-.017) rectangle (.167,.232);
  \node[anchor=west,font=\small] at (-.011,.222) {\textbf{(b)}\quad Enlarged negative-$t$ branch};
  \foreach \yy/\lab in {.01/0.08,.05/0.12,.09/0.16,.13/0.20,.17/0.24}{
    \draw[black!8,line width=.25pt] (0,\yy) -- (.125,\yy);
    \node[anchor=east,font=\footnotesize,text=black!65] at (-.002,\yy) {\lab};
  }
  \foreach \xx/\lab in {.01/0.56,.05/0.60,.09/0.64}{
    \draw[black!8,line width=.25pt] (\xx,0) -- (\xx,.190);
    \node[anchor=north,font=\footnotesize,text=black!65] at (\xx,-.002) {\lab};
  }
  \draw[black!35,line width=.4pt] (0,0) rectangle (.125,.190);
  \node[anchor=east,font=\small] at (-.001,.193) {$\Im\tau$};
  \node[anchor=north,font=\small] at (.13,-0.001) {$\Re\tau$};
  \begin{scope}
    \clip (0,0) rectangle (.125,.190);
    \draw[branchblue,line width=.8pt] ({1/3-.55},{-.07})
      ++({1/3},0) arc[start angle=0,end angle=180,radius=1/3];
  \end{scope}
\draw[draw=branchblue!48,line width=.27pt] (0.107740147587926,0.006624604248877) -- (.135,0.006000000000000);
\fill[branchblue!65!black] (0.107740147587926,0.006624604248877) circle[radius=.7pt];
\node[anchor=west,font=\small,inner sep=1.3pt,fill=white] at (.137,0.006000000000000) {$t=-\frac{20}{3}$};
\draw[draw=branchblue!48,line width=.27pt] (0.107431485027562,0.007919825330243) -- (.135,0.015473684210526);
\fill[branchblue!65!black] (0.107431485027562,0.007919825330243) circle[radius=.7pt];
\node[anchor=west,font=\small,inner sep=1.3pt,fill=white] at (.137,0.015473684210526) {$t=-\frac{19}{3}$};
\draw[draw=branchblue!48,line width=.27pt] (0.107088680849448,0.009332125055561) -- (.135,0.024947368421053);
\fill[branchblue!65!black] (0.107088680849448,0.009332125055561) circle[radius=.7pt];
\node[anchor=west,font=\small,inner sep=1.3pt,fill=white] at (.137,0.024947368421053) {$t=-6$};
\draw[draw=branchblue!48,line width=.27pt] (0.106705378625302,0.010880352588254) -- (.135,0.034421052631579);
\fill[branchblue!65!black] (0.106705378625302,0.010880352588254) circle[radius=.7pt];
\node[anchor=west,font=\small,inner sep=1.3pt,fill=white] at (.137,0.034421052631579) {$t=-\frac{17}{3}$};
\draw[draw=branchblue!48,line width=.27pt] (0.106273511884921,0.012587845281128) -- (.135,0.043894736842105);
\fill[branchblue!65!black] (0.106273511884921,0.012587845281128) circle[radius=.7pt];
\node[anchor=west,font=\small,inner sep=1.3pt,fill=white] at (.137,0.043894736842105) {$t=-\frac{16}{3}$};
\draw[draw=branchblue!48,line width=.27pt] (0.105782686037981,0.014483880423809) -- (.135,0.053368421052632);
\fill[branchblue!65!black] (0.105782686037981,0.014483880423809) circle[radius=.7pt];
\node[anchor=west,font=\small,inner sep=1.3pt,fill=white] at (.137,0.053368421052632) {$t=-5$};
\draw[draw=branchblue!48,line width=.27pt] (0.105219272592105,0.016605734328676) -- (.135,0.062842105263158);
\fill[branchblue!65!black] (0.105219272592105,0.016605734328676) circle[radius=.7pt];
\node[anchor=west,font=\small,inner sep=1.3pt,fill=white] at (.137,0.062842105263158) {$t=-\frac{14}{3}$};
\draw[draw=branchblue!48,line width=.27pt] (0.104565047835393,0.019001666889887) -- (.135,0.072315789473684);
\fill[branchblue!65!black] (0.104565047835393,0.019001666889887) circle[radius=.7pt];
\node[anchor=west,font=\small,inner sep=1.3pt,fill=white] at (.137,0.072315789473684) {$t=-\frac{13}{3}$};
\draw[draw=branchblue!48,line width=.27pt] (0.103795087746356,0.021735353433879) -- (.135,0.081789473684211);
\fill[branchblue!65!black] (0.103795087746356,0.021735353433879) circle[radius=.7pt];
\node[anchor=west,font=\small,inner sep=1.3pt,fill=white] at (.137,0.081789473684211) {$t=-4$};
\draw[draw=branchblue!48,line width=.27pt] (0.102874405737640,0.024892645435866) -- (.135,0.091263157894737);
\fill[branchblue!65!black] (0.102874405737640,0.024892645435866) circle[radius=.7pt];
\node[anchor=west,font=\small,inner sep=1.3pt,fill=white] at (.137,0.091263157894737) {$t=-\frac{11}{3}$};
\draw[draw=branchblue!48,line width=.27pt] (0.101752380725038,0.028592197304200) -- (.135,0.100736842105263);
\fill[branchblue!65!black] (0.101752380725038,0.028592197304200) circle[radius=.7pt];
\node[anchor=west,font=\small,inner sep=1.3pt,fill=white] at (.137,0.100736842105263) {$t=-\frac{10}{3}$};
\draw[draw=branchblue!48,line width=.27pt] (0.100353126031820,0.033002728840161) -- (.135,0.110210526315789);
\fill[branchblue!65!black] (0.100353126031820,0.033002728840161) circle[radius=.7pt];
\node[anchor=west,font=\small,inner sep=1.3pt,fill=white] at (.137,0.110210526315789) {$t=-3$};
\draw[draw=branchblue!48,line width=.27pt] (0.098558023335323,0.038372071698664) -- (.135,0.119684210526316);
\fill[branchblue!65!black] (0.098558023335323,0.038372071698664) circle[radius=.7pt];
\node[anchor=west,font=\small,inner sep=1.3pt,fill=white] at (.137,0.119684210526316) {$t=-\frac{8}{3}$};
\draw[draw=branchblue!48,line width=.27pt] (0.096172290484344,0.045077791079684) -- (.135,0.129157894736842);
\fill[branchblue!65!black] (0.096172290484344,0.045077791079684) circle[radius=.7pt];
\node[anchor=west,font=\small,inner sep=1.3pt,fill=white] at (.137,0.129157894736842) {$t=-\frac{7}{3}$};
\draw[draw=branchblue!48,line width=.27pt] (0.092857142857143,0.053717914826348) -- (.135,0.138631578947368);
\fill[branchblue!65!black] (0.092857142857143,0.053717914826348) circle[radius=.7pt];
\node[anchor=west,font=\small,inner sep=1.3pt,fill=white] at (.137,0.138631578947368) {$t=-2^\dagger$};
\draw[draw=branchblue!48,line width=.27pt] (0.087984247442638,0.065273543767717) -- (.135,0.148105263157895);
\fill[branchblue!65!black] (0.087984247442638,0.065273543767717) circle[radius=.7pt];
\node[anchor=west,font=\small,inner sep=1.3pt,fill=white] at (.137,0.148105263157895) {$t=-\frac{5}{3}$};
\draw[draw=branchblue!48,line width=.27pt] (0.080314020886737,0.081372330138037) -- (.135,0.157578947368421);
\fill[branchblue!65!black] (0.080314020886737,0.081372330138037) circle[radius=.7pt];
\node[anchor=west,font=\small,inner sep=1.3pt,fill=white] at (.137,0.157578947368421) {$t=-\frac{4}{3}$};
\draw[draw=branchblue!48,line width=.27pt] (0.067335235322379,0.104510832837723) -- (.135,0.167052631578947);
\fill[branchblue!65!black] (0.067335235322379,0.104510832837723) circle[radius=.7pt];
\node[anchor=west,font=\small,inner sep=1.3pt,fill=white] at (.137,0.167052631578947) {$t=-1^\dagger$};
\draw[draw=branchblue!48,line width=.27pt] (0.044446066619093,0.137198580176484) -- (.135,0.176526315789474);
\fill[branchblue!65!black] (0.044446066619093,0.137198580176484) circle[radius=.7pt];
\node[anchor=west,font=\small,inner sep=1.3pt,fill=white] at (.137,0.176526315789474) {$t=-\frac{2}{3}^\dagger$};
\draw[draw=branchblue!48,line width=.27pt] (0.006061554023224,0.177998489550696) -- (.135,0.186000000000000);
\fill[branchblue!65!black] (0.006061554023224,0.177998489550696) circle[radius=.7pt];
\node[anchor=west,font=\small,inner sep=1.3pt,fill=white] at (.137,0.186000000000000) {$t=-\frac{1}{3}^\dagger$};

\end{scope}
\begin{scope}[shift={(2.8cm,-.95cm)}]
  \draw[branchblue,line width=1.1pt] (0,0) -- (.55,0);
  \node[anchor=west,font=\small] at (.72,0)
    {$\displaystyle\left|\tau-\frac13\right|=\frac13\quad(t<1)$};
  \draw[branchorange,line width=1.1pt] (6.25,0) -- (6.80,0);
  \node[anchor=west,font=\small] at (6.97,0) {$\Re\tau=0\quad(t>1)$};
  \fill[domaingreen!10] (0,-.73) rectangle (.55,-.43);
  \draw[domaingreen,line width=.6pt] (0,-.73) rectangle (.55,-.43);
  \node[anchor=west,font=\small] at (.72,-.58) {$\mathcal D$: a fundamental domain of $\Gamma(3)$};
\end{scope}
\end{tikzpicture}

  \end{adjustbox}
  \caption{The lifts $\tau(t)$ for $t=n/3$, $n=-20,\ldots,20$.
    The labels give $t$. The point $t=0$ has
    $\tau=\frac12+\frac{i}{2\sqrt3}$, and $t=1$ is the limiting cusp
    $\tau\to0$, indicated by an open circle.
    The arrows follow increasing $t$; the negative parameters are labeled
    in the enlarged inset. The lift is continued from $t=0$ along $t<1$
    and below $t=1$ for $t>1$. Figure~\ref{fig:gamma-three-domain-portrait} gives details about the chosen fundamental domain $\mathcal D$ for $\Gamma(3)$.}
  \label{fig:hesse-tau-portrait}
\end{figure}
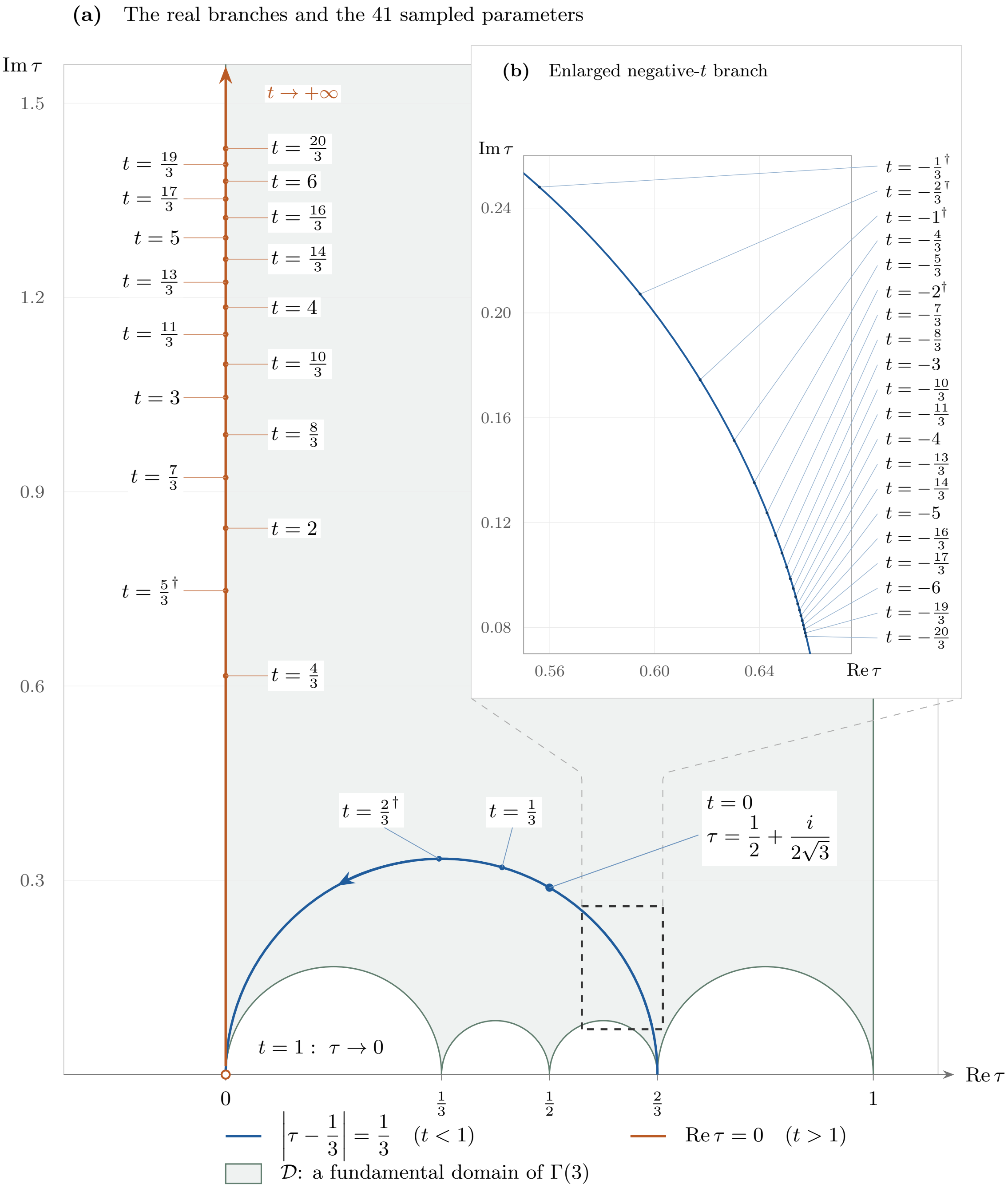

\clearpage

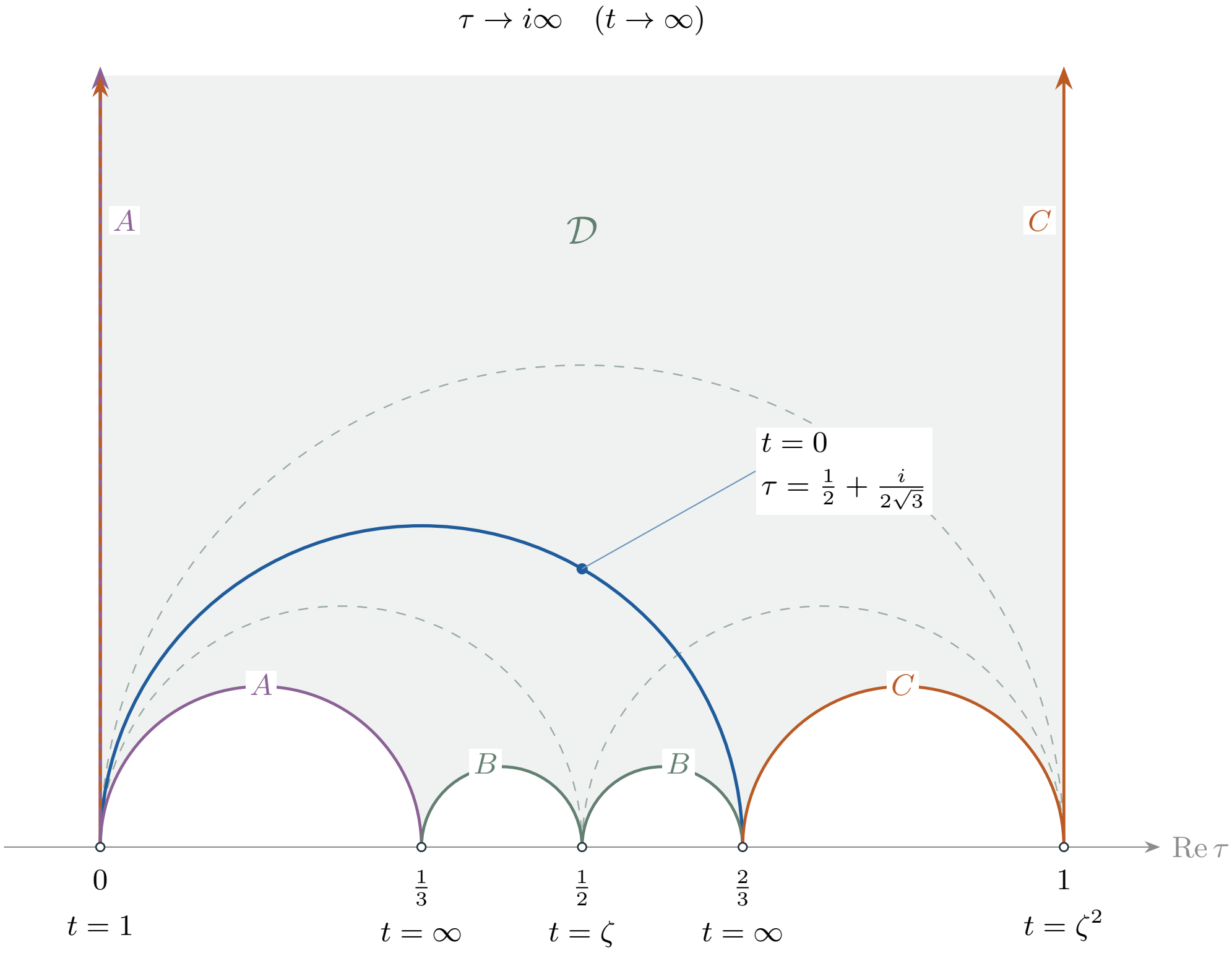
\begin{figure}[p]
  \centering
  \begin{adjustbox}{max width=.96\linewidth,max totalheight=.43\textheight}
\begin{tikzpicture}[x=10.3cm,y=10.3cm,>=Stealth]
\useasboundingbox (-.12,-.12) rectangle (1.13,.89);
\begin{scope}
  \clip (-.10,-.01) rectangle (1.10,.80);
  \fill[domaingreen!10] \hexagonpath;
  \draw[domaingreen!65,dashed,line width=.45pt] (0,0) arc[start angle=180,end angle=0,radius=.5];
  \draw[domaingreen!65,dashed,line width=.45pt] (0,0) arc[start angle=180,end angle=0,radius=.25];
  \draw[domaingreen!65,dashed,line width=.45pt] (.5,0) arc[start angle=180,end angle=0,radius=.25];
  \draw[branchblue,line width=1pt] (0,0) arc[start angle=180,end angle=0,radius=1/3];
  \draw[branchorange,line width=1pt] (0,0) -- (0,.81);
\end{scope}
\draw[black!45,line width=.4pt,->] (-.10,0) -- (1.10,0) node[right,font=\small] {$\Re\tau$};
\draw[pairpurple,line width=.9pt,->] (0,0) -- (0,.81);
\draw[pairpurple,line width=.9pt] (0,0) arc[start angle=180,end angle=0,radius=1/6];
\draw[domaingreen,line width=.9pt] (1/3,0) arc[start angle=180,end angle=0,radius=1/12];
\draw[domaingreen,line width=.9pt] (.5,0) arc[start angle=180,end angle=0,radius=1/12];
\draw[branchorange,line width=.9pt] (2/3,0) arc[start angle=180,end angle=0,radius=1/6];
\draw[branchorange,line width=.9pt,->] (1,0) -- (1,.81);
\draw[branchorange,densely dashed,line width=.75pt,->] (0,.04) -- (0,.80);
\node[font=\small,anchor=south] at (.5,.83) {$\tau\to i\infty\quad(t\to\infty)$};
\node[font=\small,text=pairpurple,fill=white,inner sep=1.2pt] at (.025,.65) {$A$};
\node[font=\small,text=pairpurple,fill=white,inner sep=1.2pt] at (.167,.168) {$A$};
\node[font=\small,text=domaingreen,fill=white,inner sep=1.2pt] at (.400,.087) {$B$};
\node[font=\small,text=domaingreen,fill=white,inner sep=1.2pt] at (.600,.087) {$B$};
\node[font=\small,text=branchorange,fill=white,inner sep=1.2pt] at (.833,.168) {$C$};
\node[font=\small,text=branchorange,fill=white,inner sep=1.2pt] at (.975,.65) {$C$};
\node[font=\Large,text=domaingreen] at (.5,.64) {$\mathcal D$};
\fill[branchblue] (.5,.288675134594813) circle[radius=1.7pt];
\draw[branchblue!65,line width=.4pt] (.5,.288675134594813) -- (.68,.39);
\node[anchor=west,align=left,font=\small,fill=white,inner sep=1.5pt] at (.68,.39)
  {$t=0$\\[2pt]$\tau=\frac12+\frac{i}{2\sqrt3}$};
\foreach \xx/\lab/\tt in {0/0/1,0.333333333333/{\frac13}/\infty,0.5/{\frac12}/\zeta,0.666666666667/{\frac23}/\infty,1/1/{\zeta^2}}{
  \draw[fill=white,draw=ink,line width=.5pt] (\xx,0) circle[radius=1.3pt];
  \node[anchor=north,font=\small,align=center] at (\xx,-.012) {$\lab$\\[3pt]$t=\tt$};
}
\end{tikzpicture}

  \end{adjustbox}
  \caption[The fundamental domain for $\Gamma(3)$]{A fundamental domain adapted to the real branches. The ideal hexagon has cyclic vertices $\infty,0,\frac13,\frac12,\frac23,1$. Its top continues to $i\infty$. Equal letters on the boundary are paired by the following matrices
    in $\Gamma(3)$, acting by fractional linear transformations:
    \[
      A=\begin{pmatrix}1&0\\3&1\end{pmatrix},\quad
      B=\begin{pmatrix}7&-3\\12&-5\end{pmatrix},\quad
      C=\begin{pmatrix}4&-3\\3&-2\end{pmatrix}.
    \]
    The vertices $\infty,\frac13,\frac23$ represent one cusp. The four
    cusp classes have $t$-values $\infty,1,\zeta,\zeta^2$, where
    $\zeta=e^{2\pi i/3}$. The semicircle lies in the domain's interior,
    and the imaginary branch lies on its left boundary. The dashed edges partition the hexagon into the four Farey triangles
    \[
      (0,1,\infty),\quad(0,\tfrac12,1),\quad
      (0,\tfrac13,\tfrac12),\quad(\tfrac12,\tfrac23,1).
    \]
    They represent the four $\Gamma(3)$-orbits of Farey triangles and
    have total hyperbolic area $4\pi$, the covolume of the image of
    $\Gamma(3)$ in $\mathrm{PSL}_2(\mathbb Z)$.}
  \label{fig:gamma-three-domain-portrait}
\end{figure}

\clearpage

\begin{table}[p]
\centering
\begingroup
\small
\setlength{\tabcolsep}{7pt}
\renewcommand{\arraystretch}{1.15}
\begin{tabular}{cccc}
\hline
$t$ & $\Re\tau$ & $\Im\tau$ &
$q$ in~\eqref{eq:Y_1(4)_explicit_ratio}\\
\hline
  $-20$ & $0.000000000000$ & $0.680035319066$ & $50$ \\
  $-19$ & $0.000000000000$ & $0.721588502202$ & $\frac{361}{4}$ \\
  $-18$ & $0.000000000000$ & $0.781700961348$ & $60$ \\
  $-17$ & $0.000000000000$ & $0.887394173373$ & $\frac{289}{4}$ \\
  $-15$ & $0.500000000000$ & $0.877437661348$ & $\frac{225}{4}$ \\
  $-14$ & $0.500000000000$ & $0.761731513307$ & $49$ \\
  $-13$ & $0.500000000000$ & $0.691490939352$ & $\frac{507}{8}$ \\
  $-12$ & $0.500000000000$ & $0.639630785586$ & $36$ \\
  $-11$ & $0.500000000000$ & $0.597621404625$ & $\frac{605}{12}$ \\
  $-10$ & $0.500000000000$ & $0.561618278426$ & $\frac{75}{2}$ \\
  $-9$ & $0.500000000000$ & $0.529517989722$ & $42$ \\
  $-8$ & $0.500000000000$ & $0.500000000000$ & $32$ \\
  $-7$ & $0.500000000000$ & $0.472127491138$ & $\frac{147}{4}$ \\
  $-6$ & $0.500000000000$ & $0.445142207089$ & $\frac{45}{2}$ \\
  $-5$ & $0.500000000000$ & $0.418325043356$ & $\frac{275}{8}$ \\
  $-4$ & $0.500000000000$ & $0.390850480674$ & $24$ \\
  $-3$ & $0.500000000000$ & $0.361537636682$ & $\frac{117}{4}$ \\
  $-2$ & $0.500000000000$ & $0.328199628915$ & $14$ \\
  $-1$ & $0.500000000000$ & $0.284920525996$ & $15$ \\
  $1$ & $0.379514404758$ & $0.213836430386$ & $34$ \\
  $2$ & $0.354829485014$ & $0.226959862248$ & $36$ \\
  $3$ & $0.337807671785$ & $0.234072238370$ & $\frac{171}{4}$ \\
  $4$ & $0.324548607297$ & $0.238626287634$ & $40$ \\
  $5$ & $0.313616604532$ & $0.241770402712$ & $\frac{525}{8}$ \\
  $6$ & $0.304295541975$ & $0.244032772638$ & $\frac{99}{2}$ \\
  $7$ & $0.296167748500$ & $0.245700099712$ & $\frac{1127}{16}$ \\
  $8$ & $0.288964797771$ & $0.246944820830$ & $48$ \\
  $9$ & $0.282502339120$ & $0.247878191763$ & $75$ \\
  $10$ & $0.276647494333$ & $0.248575765202$ & $\frac{325}{6}$ \\
  $11$ & $0.271300898264$ & $0.249090890506$ & $\frac{363}{4}$ \\
  $12$ & $0.266386065600$ & $0.249462415715$ & $63$ \\
  $13$ & $0.261842731090$ & $0.249719341903$ & $\frac{4901}{72}$ \\
  $14$ & $0.257622486082$ & $0.249883768392$ & $\frac{245}{4}$ \\
  $15$ & $0.253685811944$ & $0.249972828104$ & $\frac{2325}{32}$ \\
  $16$ & $0.250000000000$ & $0.250000000000$ & $64$ \\
  $17$ & $0.246537654427$ & $0.249976023176$ & $\frac{3179}{32}$ \\
  $18$ & $0.243275590296$ & $0.249909548265$ & $51$ \\
  $19$ & $0.240194006538$ & $0.249807610957$ & $\frac{12635}{144}$ \\
  $20$ & $0.237275854574$ & $0.249675982271$ & $75$ \\
\hline
\end{tabular}
\endgroup

\caption{Numerical comparison for $Y_1(4)$, verifying (\ref{eq:Y_1(4)_explicit_ratio}). The decimal entries are rounded
to twelve places, but the value of $q$ is correct until at least 45 digits. None of the values are theoretically verified.}
\label{tab:Y_1(4)_explicit}
\end{table}

\clearpage

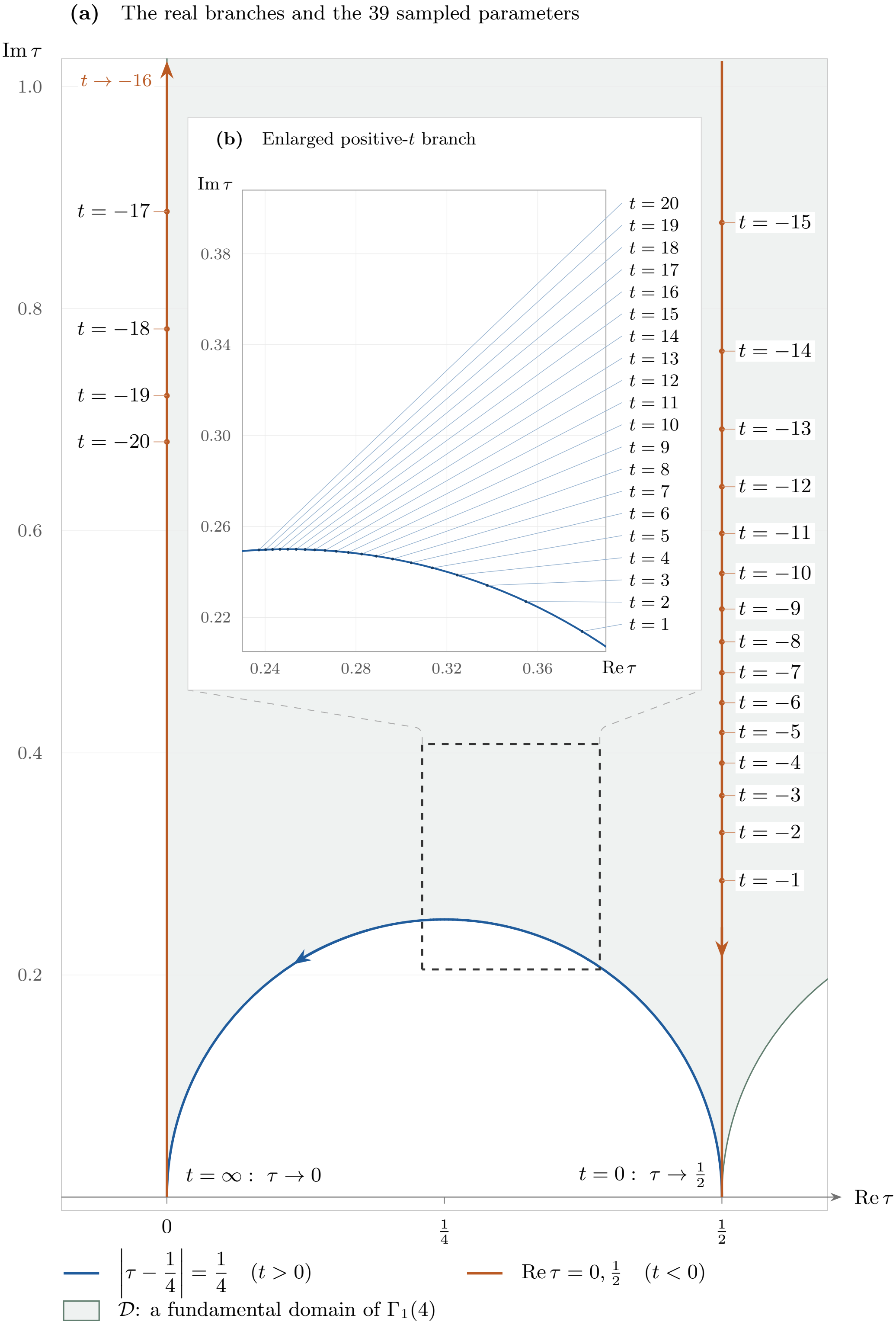
\begin{figure}[p]
  \centering
  \begin{adjustbox}{max width=\linewidth,max totalheight=.83\textheight}
\begin{tikzpicture}[>=Stealth]
\useasboundingbox (-.05,-2.12) rectangle (13.7,18.65);
\tikzset{tau inset/.style={shift={(3.77cm,8.45cm)},scale=.88,
  transform shape,x=40cm,y=40cm}}
\begin{scope}[tau inset]
  \coordinate (tau-inset-sw) at (-.024,-.017);
  \coordinate (tau-inset-se) at (.202,-.017);
\end{scope}
\begin{scope}[shift={(2.6cm,0cm)},x=17.2cm,y=17.2cm]
  \begin{scope}
    \clip (-.095,-.012) rectangle (.595,1.025);
    \fill[domaingreen!10] \levelFourDomain{1.56} -- cycle;
  \end{scope}
  \foreach \yy in {0.2,0.4,0.6,0.8,1.0}{
    \draw[black!7,line width=.25pt] (-.095,\yy) -- (.595,\yy);
    \node[anchor=east,font=\footnotesize,text=black!65] at (-.105,\yy) {\yy};
  }
  \draw[black!22,line width=.35pt] (-.095,-.012) rectangle (.595,1.025);
  \begin{scope}
    \clip (-.095,-.012) rectangle (.595,1.025);
    \draw[domaingreen,line width=.6pt] \levelFourDomain{1.56};
  \end{scope}
  \node[anchor=west,font=\small] at (-.095,1.065)
    {\textbf{(a)}\quad The real branches and the 39 sampled parameters};
  \draw[->,black!55,line width=.45pt] (-.095,0) -- (.608,0);
  \node[anchor=west,font=\small] at (.612,0) {$\Re\tau$};
  \node[anchor=east,font=\small] at (-.105,1.033) {$\Im\tau$};
  \foreach \xx/\lab in {0/0,0.25/{\frac14},0.5/{\frac12}}{
    \draw[black!50,line width=.4pt] (\xx,0) -- (\xx,-.006);
    \node[anchor=north,font=\small] at (\xx,-.013) {$\lab$};
  }
  \draw[branchblue,line width=1.05pt] (0,0)
    arc[start angle=180,end angle=0,radius=1/4];
  \draw[branchblue,->,line width=1.05pt]
    ({1/4+cos(106)/4},{sin(106)/4}) arc[start angle=106,end angle=123,radius=1/4];
  \node[anchor=west,font=\small,fill=white,inner sep=1.3pt] at (.014,.02) {$t=\infty:\ \tau \to 0$};
  \draw[branchorange,line width=1.05pt,->] (0,0) -- (0,1.023);
  \draw[branchorange,line width=1.05pt] (.5,0) -- (.5,1.023);
  \draw[branchorange,line width=1.05pt,->] (.5,.243) -- (.5,.215);
  \draw[black!80,dashed,line width=.9pt] (.230,.205) rectangle (.390,.408);
  \draw[black!32,dashed,line width=.4pt,rounded corners=3pt]
    (.230,.408) -- (.230,.422) -- (tau-inset-sw);
  \draw[black!32,dashed,line width=.4pt,rounded corners=3pt]
    (.390,.408) -- (.390,.422) -- (tau-inset-se);
\fill[branchorange] (0.000000000000000,0.680035319066000) circle[radius=1.25pt];
\draw[draw=branchorange!65,line width=.35pt] (0.000000000000000,0.680035319066000) -- (-0.012000000000000,0.680035319066000);
\node[anchor=east,font=\small,inner sep=1.3pt,fill=white] at (-0.012000000000000,0.680035319066000) {$t=-20$};
\fill[branchorange] (0.000000000000000,0.721588502202000) circle[radius=1.25pt];
\draw[draw=branchorange!65,line width=.35pt] (0.000000000000000,0.721588502202000) -- (-0.012000000000000,0.721588502202000);
\node[anchor=east,font=\small,inner sep=1.3pt,fill=white] at (-0.012000000000000,0.721588502202000) {$t=-19$};
\fill[branchorange] (0.000000000000000,0.781700961348000) circle[radius=1.25pt];
\draw[draw=branchorange!65,line width=.35pt] (0.000000000000000,0.781700961348000) -- (-0.012000000000000,0.781700961348000);
\node[anchor=east,font=\small,inner sep=1.3pt,fill=white] at (-0.012000000000000,0.781700961348000) {$t=-18$};
\fill[branchorange] (0.000000000000000,0.887394173373000) circle[radius=1.25pt];
\draw[draw=branchorange!65,line width=.35pt] (0.000000000000000,0.887394173373000) -- (-0.012000000000000,0.887394173373000);
\node[anchor=east,font=\small,inner sep=1.3pt,fill=white] at (-0.012000000000000,0.887394173373000) {$t=-17$};
\node[anchor=west,font=\footnotesize,text=branchorange,fill=white,inner sep=1pt] at (-.08,1.005) {$t \to -16$};
\fill[branchorange] (0.500000000000000,0.877437661348000) circle[radius=1.25pt];
\draw[draw=branchorange!65,line width=.35pt] (0.500000000000000,0.877437661348000) -- (0.512000000000000,0.877437661348000);
\node[anchor=west,font=\small,inner sep=1.3pt,fill=white] at (0.512000000000000,0.877437661348000) {$t=-15$};
\fill[branchorange] (0.500000000000000,0.761731513307000) circle[radius=1.25pt];
\draw[draw=branchorange!65,line width=.35pt] (0.500000000000000,0.761731513307000) -- (0.512000000000000,0.761731513307000);
\node[anchor=west,font=\small,inner sep=1.3pt,fill=white] at (0.512000000000000,0.761731513307000) {$t=-14$};
\fill[branchorange] (0.500000000000000,0.691490939352000) circle[radius=1.25pt];
\draw[draw=branchorange!65,line width=.35pt] (0.500000000000000,0.691490939352000) -- (0.512000000000000,0.691490939352000);
\node[anchor=west,font=\small,inner sep=1.3pt,fill=white] at (0.512000000000000,0.691490939352000) {$t=-13$};
\fill[branchorange] (0.500000000000000,0.639630785586000) circle[radius=1.25pt];
\draw[draw=branchorange!65,line width=.35pt] (0.500000000000000,0.639630785586000) -- (0.512000000000000,0.639630785586000);
\node[anchor=west,font=\small,inner sep=1.3pt,fill=white] at (0.512000000000000,0.639630785586000) {$t=-12$};
\fill[branchorange] (0.500000000000000,0.597621404625000) circle[radius=1.25pt];
\draw[draw=branchorange!65,line width=.35pt] (0.500000000000000,0.597621404625000) -- (0.512000000000000,0.597621404625000);
\node[anchor=west,font=\small,inner sep=1.3pt,fill=white] at (0.512000000000000,0.597621404625000) {$t=-11$};
\fill[branchorange] (0.500000000000000,0.561618278426000) circle[radius=1.25pt];
\draw[draw=branchorange!65,line width=.35pt] (0.500000000000000,0.561618278426000) -- (0.512000000000000,0.561618278426000);
\node[anchor=west,font=\small,inner sep=1.3pt,fill=white] at (0.512000000000000,0.561618278426000) {$t=-10$};
\fill[branchorange] (0.500000000000000,0.529517989722000) circle[radius=1.25pt];
\draw[draw=branchorange!65,line width=.35pt] (0.500000000000000,0.529517989722000) -- (0.512000000000000,0.529517989722000);
\node[anchor=west,font=\small,inner sep=1.3pt,fill=white] at (0.512000000000000,0.529517989722000) {$t=-9$};
\fill[branchorange] (0.500000000000000,0.500000000000000) circle[radius=1.25pt];
\draw[draw=branchorange!65,line width=.35pt] (0.500000000000000,0.500000000000000) -- (0.512000000000000,0.500000000000000);
\node[anchor=west,font=\small,inner sep=1.3pt,fill=white] at (0.512000000000000,0.500000000000000) {$t=-8$};
\fill[branchorange] (0.500000000000000,0.472127491138000) circle[radius=1.25pt];
\draw[draw=branchorange!65,line width=.35pt] (0.500000000000000,0.472127491138000) -- (0.512000000000000,0.472127491138000);
\node[anchor=west,font=\small,inner sep=1.3pt,fill=white] at (0.512000000000000,0.472127491138000) {$t=-7$};
\fill[branchorange] (0.500000000000000,0.445142207089000) circle[radius=1.25pt];
\draw[draw=branchorange!65,line width=.35pt] (0.500000000000000,0.445142207089000) -- (0.512000000000000,0.445142207089000);
\node[anchor=west,font=\small,inner sep=1.3pt,fill=white] at (0.512000000000000,0.445142207089000) {$t=-6$};
\fill[branchorange] (0.500000000000000,0.418325043356000) circle[radius=1.25pt];
\draw[draw=branchorange!65,line width=.35pt] (0.500000000000000,0.418325043356000) -- (0.512000000000000,0.418325043356000);
\node[anchor=west,font=\small,inner sep=1.3pt,fill=white] at (0.512000000000000,0.418325043356000) {$t=-5$};
\fill[branchorange] (0.500000000000000,0.390850480674000) circle[radius=1.25pt];
\draw[draw=branchorange!65,line width=.35pt] (0.500000000000000,0.390850480674000) -- (0.512000000000000,0.390850480674000);
\node[anchor=west,font=\small,inner sep=1.3pt,fill=white] at (0.512000000000000,0.390850480674000) {$t=-4$};
\fill[branchorange] (0.500000000000000,0.361537636682000) circle[radius=1.25pt];
\draw[draw=branchorange!65,line width=.35pt] (0.500000000000000,0.361537636682000) -- (0.512000000000000,0.361537636682000);
\node[anchor=west,font=\small,inner sep=1.3pt,fill=white] at (0.512000000000000,0.361537636682000) {$t=-3$};
\fill[branchorange] (0.500000000000000,0.328199628915000) circle[radius=1.25pt];
\draw[draw=branchorange!65,line width=.35pt] (0.500000000000000,0.328199628915000) -- (0.512000000000000,0.328199628915000);
\node[anchor=west,font=\small,inner sep=1.3pt,fill=white] at (0.512000000000000,0.328199628915000) {$t=-2$};
\fill[branchorange] (0.500000000000000,0.284920525996000) circle[radius=1.25pt];
\draw[draw=branchorange!65,line width=.35pt] (0.500000000000000,0.284920525996000) -- (0.512000000000000,0.284920525996000);
\node[anchor=west,font=\small,inner sep=1.3pt,fill=white] at (0.512000000000000,0.284920525996000) {$t=-1$};
\node[anchor=east,font=\small,fill=white,inner sep=1.3pt] at (.49,.02) {$t=0:\ \tau \to \frac12$};
\fill[branchblue] (0.379514404758000,0.213836430386000) circle[radius=.55pt];
\fill[branchblue] (0.354829485014000,0.226959862248000) circle[radius=.55pt];
\fill[branchblue] (0.337807671785000,0.234072238370000) circle[radius=.55pt];
\fill[branchblue] (0.324548607297000,0.238626287634000) circle[radius=.55pt];
\fill[branchblue] (0.313616604532000,0.241770402712000) circle[radius=.55pt];
\fill[branchblue] (0.304295541975000,0.244032772638000) circle[radius=.55pt];
\fill[branchblue] (0.296167748500000,0.245700099712000) circle[radius=.55pt];
\fill[branchblue] (0.288964797771000,0.246944820830000) circle[radius=.55pt];
\fill[branchblue] (0.282502339120000,0.247878191763000) circle[radius=.55pt];
\fill[branchblue] (0.276647494333000,0.248575765202000) circle[radius=.55pt];
\fill[branchblue] (0.271300898264000,0.249090890506000) circle[radius=.55pt];
\fill[branchblue] (0.266386065600000,0.249462415715000) circle[radius=.55pt];
\fill[branchblue] (0.261842731090000,0.249719341903000) circle[radius=.55pt];
\fill[branchblue] (0.257622486082000,0.249883768392000) circle[radius=.55pt];
\fill[branchblue] (0.253685811944000,0.249972828104000) circle[radius=.55pt];
\fill[branchblue] (0.250000000000000,0.250000000000000) circle[radius=.55pt];
\fill[branchblue] (0.246537654427000,0.249976023176000) circle[radius=.55pt];
\fill[branchblue] (0.243275590296000,0.249909548265000) circle[radius=.55pt];
\fill[branchblue] (0.240194006538000,0.249807610957000) circle[radius=.55pt];
\fill[branchblue] (0.237275854574000,0.249675982271000) circle[radius=.55pt];

\end{scope}
\begin{scope}[tau inset]
  \fill[white] (-.024,-.017) rectangle (.202,.235);
  \draw[black!16,line width=.35pt] (-.024,-.017) rectangle (.202,.235);
  \node[anchor=west,font=\small] at (-.015,.225)
    {\textbf{(b)}\quad Enlarged positive-$t$ branch};
  \foreach \yy/\lab in {.015/0.22,.055/0.26,.095/0.30,.135/0.34,.175/0.38}{
    \draw[black!8,line width=.25pt] (0,\yy) -- (.160,\yy);
    \node[anchor=east,font=\footnotesize,text=black!65] at (-.002,\yy) {\lab};
  }
  \foreach \xx/\lab in {.01/0.24,.05/0.28,.09/0.32,.13/0.36}{
    \draw[black!8,line width=.25pt] (\xx,0) -- (\xx,.203);
    \node[anchor=north,font=\footnotesize,text=black!65] at (\xx,-.002) {\lab};
  }
  \draw[black!35,line width=.4pt] (0,0) rectangle (.160,.203);
  \node[anchor=east,font=\small] at (-.001,.206) {$\Im\tau$};
  \node[anchor=north,font=\small] at (.166,-.001) {$\Re\tau$};
  \begin{scope}
    \clip (0,0) rectangle (.160,.203);
    \draw[branchblue,line width=.8pt] ({1/4-.230},{-.205})
      ++({1/4},0) arc[start angle=0,end angle=180,radius=1/4];
  \end{scope}
\draw[draw=branchblue!48,line width=.27pt] (0.149514404758000,0.008836430386000) -- (.167,0.012000000000000);
\fill[branchblue!65!black] (0.149514404758000,0.008836430386000) circle[radius=.7pt];
\node[anchor=west,font=\small,inner sep=1.3pt,fill=white] at (.169,0.012000000000000) {$t=1$};
\draw[draw=branchblue!48,line width=.27pt] (0.124829485014000,0.021959862248000) -- (.167,0.021750000000000);
\fill[branchblue!65!black] (0.124829485014000,0.021959862248000) circle[radius=.7pt];
\node[anchor=west,font=\small,inner sep=1.3pt,fill=white] at (.169,0.021750000000000) {$t=2$};
\draw[draw=branchblue!48,line width=.27pt] (0.107807671785000,0.029072238370000) -- (.167,0.031500000000000);
\fill[branchblue!65!black] (0.107807671785000,0.029072238370000) circle[radius=.7pt];
\node[anchor=west,font=\small,inner sep=1.3pt,fill=white] at (.169,0.031500000000000) {$t=3$};
\draw[draw=branchblue!48,line width=.27pt] (0.094548607297000,0.033626287634000) -- (.167,0.041250000000000);
\fill[branchblue!65!black] (0.094548607297000,0.033626287634000) circle[radius=.7pt];
\node[anchor=west,font=\small,inner sep=1.3pt,fill=white] at (.169,0.041250000000000) {$t=4$};
\draw[draw=branchblue!48,line width=.27pt] (0.083616604532000,0.036770402712000) -- (.167,0.051000000000000);
\fill[branchblue!65!black] (0.083616604532000,0.036770402712000) circle[radius=.7pt];
\node[anchor=west,font=\small,inner sep=1.3pt,fill=white] at (.169,0.051000000000000) {$t=5$};
\draw[draw=branchblue!48,line width=.27pt] (0.074295541975000,0.039032772638000) -- (.167,0.060750000000000);
\fill[branchblue!65!black] (0.074295541975000,0.039032772638000) circle[radius=.7pt];
\node[anchor=west,font=\small,inner sep=1.3pt,fill=white] at (.169,0.060750000000000) {$t=6$};
\draw[draw=branchblue!48,line width=.27pt] (0.066167748500000,0.040700099712000) -- (.167,0.070500000000000);
\fill[branchblue!65!black] (0.066167748500000,0.040700099712000) circle[radius=.7pt];
\node[anchor=west,font=\small,inner sep=1.3pt,fill=white] at (.169,0.070500000000000) {$t=7$};
\draw[draw=branchblue!48,line width=.27pt] (0.058964797771000,0.041944820830000) -- (.167,0.080250000000000);
\fill[branchblue!65!black] (0.058964797771000,0.041944820830000) circle[radius=.7pt];
\node[anchor=west,font=\small,inner sep=1.3pt,fill=white] at (.169,0.080250000000000) {$t=8$};
\draw[draw=branchblue!48,line width=.27pt] (0.052502339120000,0.042878191763000) -- (.167,0.090000000000000);
\fill[branchblue!65!black] (0.052502339120000,0.042878191763000) circle[radius=.7pt];
\node[anchor=west,font=\small,inner sep=1.3pt,fill=white] at (.169,0.090000000000000) {$t=9$};
\draw[draw=branchblue!48,line width=.27pt] (0.046647494333000,0.043575765202000) -- (.167,0.099750000000000);
\fill[branchblue!65!black] (0.046647494333000,0.043575765202000) circle[radius=.7pt];
\node[anchor=west,font=\small,inner sep=1.3pt,fill=white] at (.169,0.099750000000000) {$t=10$};
\draw[draw=branchblue!48,line width=.27pt] (0.041300898264000,0.044090890506000) -- (.167,0.109500000000000);
\fill[branchblue!65!black] (0.041300898264000,0.044090890506000) circle[radius=.7pt];
\node[anchor=west,font=\small,inner sep=1.3pt,fill=white] at (.169,0.109500000000000) {$t=11$};
\draw[draw=branchblue!48,line width=.27pt] (0.036386065600000,0.044462415715000) -- (.167,0.119250000000000);
\fill[branchblue!65!black] (0.036386065600000,0.044462415715000) circle[radius=.7pt];
\node[anchor=west,font=\small,inner sep=1.3pt,fill=white] at (.169,0.119250000000000) {$t=12$};
\draw[draw=branchblue!48,line width=.27pt] (0.031842731090000,0.044719341903000) -- (.167,0.129000000000000);
\fill[branchblue!65!black] (0.031842731090000,0.044719341903000) circle[radius=.7pt];
\node[anchor=west,font=\small,inner sep=1.3pt,fill=white] at (.169,0.129000000000000) {$t=13$};
\draw[draw=branchblue!48,line width=.27pt] (0.027622486082000,0.044883768392000) -- (.167,0.138750000000000);
\fill[branchblue!65!black] (0.027622486082000,0.044883768392000) circle[radius=.7pt];
\node[anchor=west,font=\small,inner sep=1.3pt,fill=white] at (.169,0.138750000000000) {$t=14$};
\draw[draw=branchblue!48,line width=.27pt] (0.023685811944000,0.044972828104000) -- (.167,0.148500000000000);
\fill[branchblue!65!black] (0.023685811944000,0.044972828104000) circle[radius=.7pt];
\node[anchor=west,font=\small,inner sep=1.3pt,fill=white] at (.169,0.148500000000000) {$t=15$};
\draw[draw=branchblue!48,line width=.27pt] (0.020000000000000,0.045000000000000) -- (.167,0.158250000000000);
\fill[branchblue!65!black] (0.020000000000000,0.045000000000000) circle[radius=.7pt];
\node[anchor=west,font=\small,inner sep=1.3pt,fill=white] at (.169,0.158250000000000) {$t=16$};
\draw[draw=branchblue!48,line width=.27pt] (0.016537654427000,0.044976023176000) -- (.167,0.168000000000000);
\fill[branchblue!65!black] (0.016537654427000,0.044976023176000) circle[radius=.7pt];
\node[anchor=west,font=\small,inner sep=1.3pt,fill=white] at (.169,0.168000000000000) {$t=17$};
\draw[draw=branchblue!48,line width=.27pt] (0.013275590296000,0.044909548265000) -- (.167,0.177750000000000);
\fill[branchblue!65!black] (0.013275590296000,0.044909548265000) circle[radius=.7pt];
\node[anchor=west,font=\small,inner sep=1.3pt,fill=white] at (.169,0.177750000000000) {$t=18$};
\draw[draw=branchblue!48,line width=.27pt] (0.010194006538000,0.044807610957000) -- (.167,0.187500000000000);
\fill[branchblue!65!black] (0.010194006538000,0.044807610957000) circle[radius=.7pt];
\node[anchor=west,font=\small,inner sep=1.3pt,fill=white] at (.169,0.187500000000000) {$t=19$};
\draw[draw=branchblue!48,line width=.27pt] (0.007275854574000,0.044675982271000) -- (.167,0.197250000000000);
\fill[branchblue!65!black] (0.007275854574000,0.044675982271000) circle[radius=.7pt];
\node[anchor=west,font=\small,inner sep=1.3pt,fill=white] at (.169,0.197250000000000) {$t=20$};

\end{scope}
\begin{scope}[shift={(1.0cm,-1.18cm)}]
  \draw[branchblue,line width=1.1pt] (0,0) -- (.55,0);
  \node[anchor=west,font=\small] at (.72,0)
    {$\displaystyle\left|\tau-\frac14\right|=\frac14\quad(t > 0)$};
  \draw[branchorange,line width=1.1pt] (6.25,0) -- (6.80,0);
  \node[anchor=west,font=\small] at (6.97,0) {$\Re\tau=0, \frac12\quad(t < 0)$};
  \fill[domaingreen!10] (0,-.73) rectangle (.55,-.43);
  \draw[domaingreen,line width=.6pt] (0,-.73) rectangle (.55,-.43);
  \node[anchor=west,font=\small] at (.72,-.58) {$\mathcal D$: a fundamental domain of $\Gamma_1(4)$};
\end{scope}
\end{tikzpicture}
  \end{adjustbox}
  \caption{The lifts $\tau(t)$ for $t=-20,\ldots,20$. The labels give $t$.
  The limiting cusps are $\tau\to\frac12$ as $t\to0$ and
  $\tau\to i\infty$ as $t\to-16$. The arrows follow increasing~$t$;
  the positive parameters are labeled in the enlarged inset.
  Figure~\ref{fig:gamma-one-four-domain-portrait} gives the side pairings
  of the shaded fundamental domain.}
  \label{fig:Y_1(4)-tau-portrait}
\end{figure}

\clearpage

\begin{figure}[p]
  \centering
  \begin{adjustbox}{max width=.96\linewidth,max totalheight=.43\textheight}
  \begin{tikzpicture}[x=10.3cm,y=10.3cm,>=Stealth]
    \fill[domaingreen!10] \levelFourDomain{.80} -- cycle;
    \draw[domaingreen!65,dashed,line width=.45pt] (0,0)
      arc[start angle=180,end angle=0,radius=1/2];
    \draw[black!45,line width=.4pt,->] (-.11,0) -- (1.10,0)
      node[right,font=\small] {$\Re\tau$};
    \draw[domaingreen,line width=.9pt] \levelFourDomain{.80};
    \draw[branchorange,line width=1pt,->] (0,0) -- (0,.81);
    \draw[domaingreen,line width=.9pt,->] (1,0) -- (1,.81);
    \draw[branchorange,line width=1pt] (.5,0) -- (.5,.80);
    \draw[branchorange,line width=1pt,->] (.5,.66) -- (.5,.54);
    \draw[branchblue,line width=1pt] (0,0)
      arc[start angle=180,end angle=0,radius=1/4];
    \draw[branchblue,line width=1pt,->]
      ({(1+cos(108))/4},{sin(108)/4})
      arc[start angle=108,end angle=127,radius=1/4];

    \node[anchor=south,font=\small] at (.5,.83)
      {$\tau\to i\infty\quad(t\to-16)$};
    \node[anchor=east,font=\small,text=branchorange] at (-.020,.48) {$t<-16$};
    \node[anchor=west,font=\small,text=branchorange] at (.520,.59) {$-16<t<0$};
    \node[font=\small,text=branchblue] at (.22,.296) {$t>0$};
    \node[font=\Large,text=domaingreen] at (.75,.69) {$\mathcal D$};

    \foreach \xx in {.026,.974}{
      \node[font=\small,text=pairpurple,fill=white,inner sep=1.2pt]
        at (\xx,.69) {$A$};
    }
    \foreach \xx in {.25,.75}{
      \node[font=\small,text=pairpurple,inner sep=1.2pt]
        at (\xx,.206) {$B$};
    }
    \foreach \xx/\lab/\tt in {0/0/\infty,.5/{\frac12}/0,1/1/\infty}{
      \draw[fill=white,draw=ink,line width=.5pt] (\xx,0) circle[radius=1.3pt];
      \node[anchor=north,font=\small,align=center] at (\xx,-.012)
        {$\lab$\\[3pt]$t=\tt$};
    }
  \end{tikzpicture}
  \end{adjustbox}
  \caption[The fundamental domain for $\Gamma_1(4)$]{The fundamental domain for $\Gamma_1(4)$ used in
    Figure~\ref{fig:Y_1(4)-tau-portrait}. The ideal quadrilateral has cyclic
    vertices $\infty,0,\frac12,1$. The vertices $0$ and $1$ represent the same
    cusp. The side pairings are
    \[
      A=\begin{pmatrix}1&1\\0&1\end{pmatrix},\qquad
      B=\begin{pmatrix}1&-1\\4&-3\end{pmatrix}.
    \]
    The map $A$ sends the left vertical side to the right, and $B$ sends
    the right semicircle to the left. Arrows on the blue and orange
    branches follow increasing $t$. The blue branch and the left orange
    branch lie on the boundary, and the orange branch at
    $\Re\tau=\frac12$ lies in the interior. The dashed diagonal divides
    the domain into the Farey triangles $(0,1,\infty)$ and
    $(0,\frac12,1)$. Their total hyperbolic area $2\pi$ is the covolume
    of the image of $\Gamma_1(4)$ in $\mathrm{PSL}_2(\mathbb Z)$.}
  \label{fig:gamma-one-four-domain-portrait}
\end{figure}
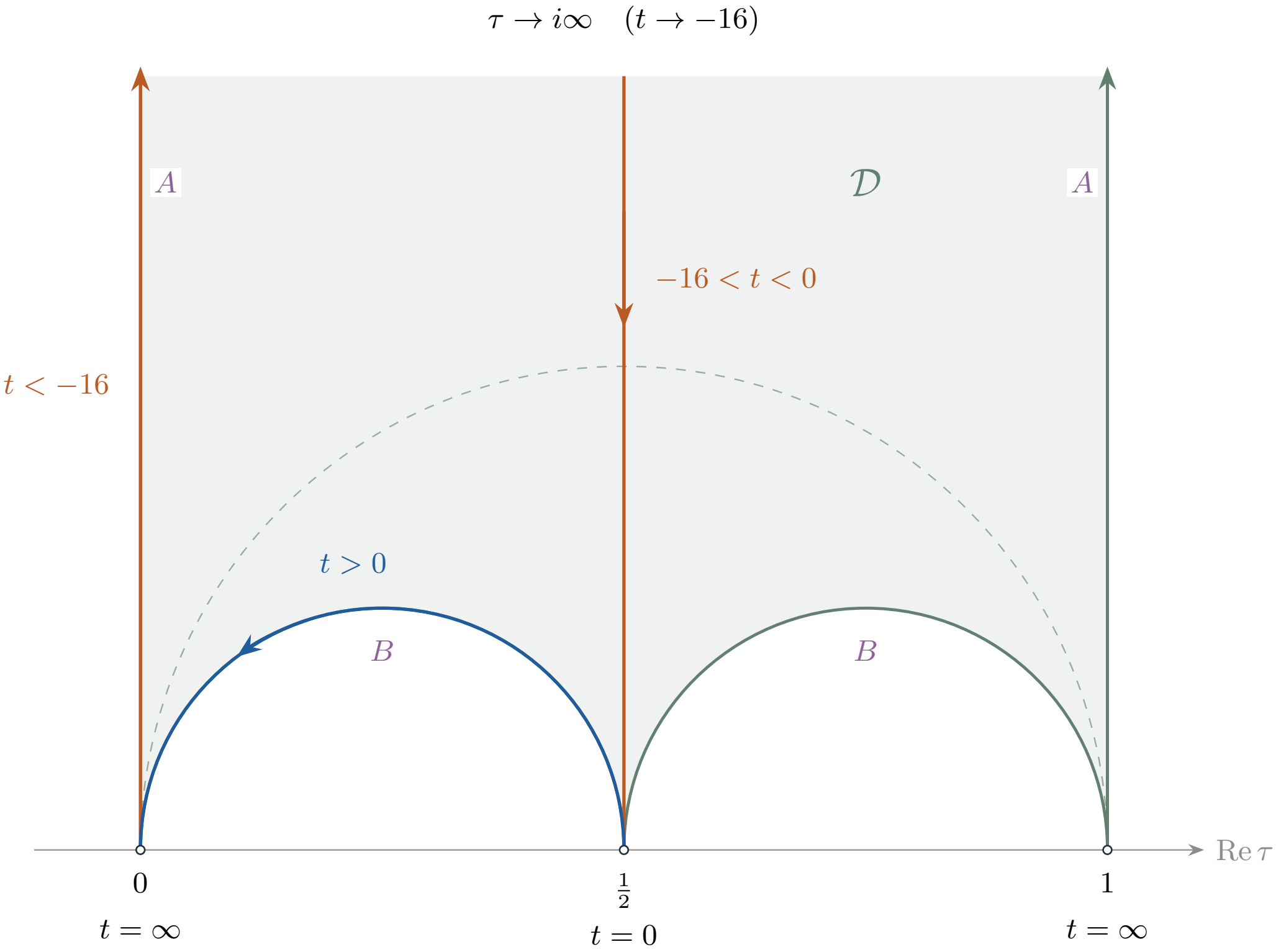

\end{document}